\documentclass[10pt,letterpaper]{article}

\usepackage[T1]{fontenc}
\usepackage{lmodern}
\IfFileExists{newtxtext.sty}{\usepackage{newtxtext}}{\usepackage{times}}
\usepackage{mathtools,amssymb,amsthm}

\usepackage[left=1.8cm,textwidth=15.4cm,top=2.6cm,textheight=22.4cm,
            headheight=14pt,headsep=0.55cm]{geometry}
\usepackage{etoolbox}
\usepackage{needspace}
\usepackage{titlesec}
\usepackage{fancyhdr}
\usepackage[font=small,labelsep=period,skip=6pt]{caption}
\usepackage{xcolor}
\usepackage{tikz}
\usetikzlibrary{arrows.meta}

\definecolor{brick}{RGB}{121,48,38}
\usepackage[hyperfootnotes=false,colorlinks,linkcolor=brick,citecolor=brick,urlcolor=brick]{hyperref}
\hypersetup{pdftitle={Vortex crystallization in rapidly rotating Bose--Einstein condensates. II. Elastic deformation of the ground-state lattice},
 pdfauthor={Giovanni Di Fratta and Valeriy V. Slastikov},bookmarksnumbered=true}

\titleformat{\section}{\normalfont\normalsize\bfseries}{\thesection.}{0.5em}{}
\titleformat{\subsection}{\normalfont\normalsize\itshape}{\thesubsection.}{0.5em}{}
\titlespacing*{\section}{0pt}
  {1.4\baselineskip plus .3\baselineskip minus .1\baselineskip}{0.6\baselineskip}
\titlespacing*{\subsection}{0pt}
  {1.0\baselineskip plus .2\baselineskip minus .1\baselineskip}{0.4\baselineskip}
\appto\appendix{%
  \titleformat{\section}{\normalfont\normalsize\bfseries}{Appendix \thesection.}{0.5em}{}}

\fancypagestyle{plain}{\fancyhf{}\fancyfoot[C]{\small\thepage}}

\numberwithin{equation}{section}

\newenvironment{paperabstract}
  {\par\vspace{1.1em}\small
   \list{}{\leftmargin=1.4cm\rightmargin=1.4cm\parsep=0pt\listparindent=1.5em}\item\relax}
  {\endlist\par\vspace{0.4em}}

\newtheorem{theorem}{Theorem}[section]
\newtheorem{lemma}[theorem]{Lemma}
\newtheorem{proposition}[theorem]{Proposition}
\newtheorem{corollary}[theorem]{Corollary}
\theoremstyle{remark}
\newtheorem{remark}[theorem]{Remark}

\definecolor{brick}{RGB}{121,48,38}
\definecolor{revisiongreen}{RGB}{0,119,60}
\definecolor{latestgreen}{RGB}{0,132,35}

\makeatletter
\newcommand{\inputlabel}[2]{\phantomsection\def\@currentlabel{#1}\label{#2}}
\makeatother

\newcommand{\estby}[2]{\overset{\text{\scriptsize #1}}{#2}}
\newcommand{\byeq}[2]{\estby{\eqref{#1}}{#2}}
\newcommand{\bytwo}[3]{\estby{\eqref{#1},\,\eqref{#2}}{#3}}
\newcommand{\bylemma}[2]{\estby{Lemma~\ref{#1}}{#2}}

\newcommand{\R}{\mathbb R}
\newcommand{\C}{\mathbb C}
\newcommand{\Z}{\mathbb Z}
\newcommand{\zz}{\Z}
\newcommand{\e}{\mathrm e}
\newcommand{\eps}{\varepsilon}
\newcommand{\dd}{\,\mathrm d}
\newcommand{\ddz}{\dd z}
\newcommand{\wh}{\widehat}
\renewcommand{\le}{\leqslant}
\renewcommand{\ge}{\geqslant}

\newcommand{\norm}[1]{\lVert #1\rVert}
\newcommand{\av}[1]{\langle #1\rangle}
\newcommand{\cell}[1]{\av{#1}_\triangle}

\DeclareMathOperator{\Ree}{Re}
\DeclareMathOperator{\Imm}{Im}
\DeclareMathOperator{\dist}{dist}
\DeclareMathOperator{\supp}{supp}
\DeclareMathOperator{\Div}{div}
\DeclareMathOperator{\curl}{curl}
\DeclareMathOperator{\dev}{dev}
\DeclareMathOperator{\sym}{sym}
\DeclareMathOperator{\adj}{adj}
\DeclareMathOperator{\tr}{tr}

\newcommand{\bt}{b_\triangle}
\newcommand{\ltri}{\Lambda_\triangle}
\newcommand{\utri}{U_\triangle}
\newcommand{\trig}{\mathcal T_\triangle}
\newcommand{\Imt}{\Imm\tau}
\newcommand{\Zs}{\mathcal Z}
\newcommand{\pos}{D_{\eta,\delta}}
\newcommand{\dep}{\mathsf d}
\newcommand{\HH}{H_\delta}
\newcommand{\Et}{\mathsf E}

\newcommand{\Egp}{\mathcal E_\Omega^{\mathrm{GP}}}
\newcommand{\G}{\mathcal G_\delta}
\newcommand{\dry}{\mathfrak D}
\newcommand{\bN}{\mathcal N}
\newcommand{\CD}{\mathcal D}
\newcommand{\rhotf}{\rho_*}
\newcommand{\rhoom}{\rho_{*,\Omega}}
\newcommand{\muTF}{\mu_\Omega}
\newcommand{\vtrap}{V_\Omega}
\newcommand{\Vt}{\vtrap}
\newcommand{\vout}{V_{\mathrm{out}}}

\begin{document}
\thispagestyle{plain}
\begin{center}
 {\Large Vortex crystallization in rapidly rotating Bose--Einstein condensates\par}
 \vspace{0.45em}
 {\large\itshape II. Elastic deformation of the ground-state lattice\par}
 \vspace{1.3em}
 {\normalsize Giovanni Di Fratta\textsuperscript{1}
  and Valeriy V. Slastikov\textsuperscript{2}\par}
 \vspace{0.7em}
 {\small\itshape
  \textsuperscript{1}Dipartimento di Matematica e Applicazioni
  R. Caccioppoli, Universit\`a degli Studi di Napoli Federico~II,\\
  Via Cintia, 80126 Napoli, Italy\\[2pt]
  \textsuperscript{2}School of Mathematics, University of Bristol,
  Bristol BS8 1TW, United Kingdom\par}
\end{center}
{\let\thefootnote\relax\footnotetext{Email\quad
 \href{mailto:giovanni.difratta@unina.it}{giovanni.difratta@unina.it},
 \href{mailto:valeriy.slastikov@bristol.ac.uk}{valeriy.slastikov@bristol.ac.uk}}}
\begin{paperabstract}
We determine the elastic deformation of the vortex lattice for mass-one
ground states of the two-dimensional Gross--Pitaevskii functional at unit
coupling in an isotropic harmonic trap, as the angular velocity approaches
unity (the rapidly rotating regime). In Part~I, we proved that the
lowest-Landau-level zeros of near-minimizers, as well as the physical
vortices of ground states, converge in mean square to a single triangular
lattice. At the next order, the inhomogeneous Thomas--Fermi density deforms
the crystal, yet near-minimality fixes only the divergence of the
first-order displacement; arbitrary divergence-free components, such as
area-preserving twists and shears, remain admissible. Here we prove that
ground states exhibit no nontrivial divergence-free deformation. After a
suitable rotation and translation of the uniform reference lattice, their
first-order displacement is the outward radial field determined by the
Thomas--Fermi density. Uniformly on every fixed interior disk, the vortices
follow this field, and the nearest-neighbor bonds deform according to its
gradient. Every bulk bond lengthens, and away from the center the radial
stretch exceeds the circumferential stretch.
In the bulk, the deformation obeys a shear-stress balance governed by the
shear modulus of the triangular Abrikosov lattice. At the edge, we show
that for every irrational orientation of a straight boundary relative to
the lattice, the last rows of vortices carry zero mean excess mass per unit
length relative to the Thomas--Fermi profile, yielding a traction-free
condition on the circular edge.

\vspace{0.7em}

\vspace{0.3em}
\end{paperabstract}
\raggedbottom

\section{Introduction and main results}\label{sec:intro}
In Part~I~\cite{crystal} we proved that the bulk vortices of a rapidly
rotating Gross--Pitaevskii ground state arrange themselves close to a
single uniform triangular Abrikosov lattice, whose rotation and translation may depend on the angular velocity~$\Omega$.
On every fixed interior disk, the distances of the vortices from their
reference sites, measured in units of the vortex spacing, tend to zero in
mean square as $\Omega\uparrow1$ (the rapidly rotating regime, in which 
the angular velocity approaches the trap frequency, here normalized to one).
This controls the average over the vortices in the disk, not each vortex
separately. Moreover, the number of these vortices grows without bound, and the sum of their squared distances, unlike the average, does not tend 
to zero: it stays above a positive constant that depends on the disk but not on $\Omega$. Small displacements from the uniform lattice thus accumulate into a measurable deformation of the crystal. In this paper we determine this deformation, vortex by vortex.

The origin of this deformation lies in the spatial variation of the
particle density across the condensate. In Part~I we studied its effect on
the distribution of vortices by comparing the sum of a smooth test function
over the vortex positions with its integral against the constant vortex
density of the uniform reference lattice. The first correction to this
weighted vortex count reveals a systematic outward displacement prescribed
by the Thomas--Fermi density~\cite[(1.14)--(1.15)]{crystal}. As we recall
in~\eqref{previous}, however, weighted counts measure local changes in
vortex density and therefore fix only the divergence of the first-order
displacement field. Any divergence-free, that is, infinitesimally
area-preserving, displacement remains invisible to them.

For example, imagine rotating each circle about the center of the trap
through a small angle that depends on its radius
(Figure~\ref{fig:twist}). To first order, this adds a displacement
$W(x)=\omega(|x|)Jx$, where $J$ denotes rotation through $\pi/2$. Since $W$
is divergence-free, the first correction to every weighted vortex count is
unchanged. A single rotation of the reference lattice can remove this twist
only when $\omega$ is constant. Part~I shows that such twists, and more
generally arbitrary divergence-free first-order displacements, occur in
near-minimizing configurations. Closeness to the minimal energy therefore
does not determine the deformation.

Our main result is that \emph{exact minimization selects the radial
displacement}. Once the overall rotation and translation of the
reference lattice have been fixed, we determine the leading
displacement of every vortex, uniformly on each fixed interior
fraction of the cloud. The resulting deformation is purely radial
and agrees with the prediction of the elastic theory of vortex
lattices.

The displacement varies slowly across the cloud, so neighboring
vortices undergo nearly the same motion. The change in the bond
joining them therefore occurs at a finer scale. By controlling the
strain from one cell to the next, we also determine the leading
change in the length and direction of every nearest-neighbor bond.
In particular, every bulk bond lengthens. At the center the
deformation is isotropic, while away from the center the radial
stretch exceeds the circumferential stretch, causing oblique bonds
to change direction as well.

Our second main result concerns the edge of the condensate. Although
our displacement law holds in the bulk, its selection depends on the
behavior of the last few rows of vortices. At the scale of a vortex
cell the boundary becomes straight and the Thomas--Fermi density
becomes linear in the inward distance. Under the hypotheses of
Theorem~\ref{th:halfplane}, the mean excess mass per unit length
relative to this linear profile vanishes whenever the edge has
irrational orientation with respect to the bulk lattice. For the
circular condensate this supplies the boundary condition that selects
the radial deformation. The straight-edge result is independent of
the circular geometry and may be of interest in its own right.

\subsection{The model and the reference lattice}\label{sec:crystal2elastic}

We take the trap frequency and the interaction coefficient equal to one.
For $y=(y_1,y_2)\in\R^2$ write $Jy=y^\perp=(-y_2,y_1)$.
At angular speed $0<\Omega<1$ the energy in the rotating frame is
\begin{equation}\label{eq:GP}
 \Egp(\Psi)=\int_{\R^2}
 \left(\big|(\nabla-i\Omega y^\perp)\Psi\big|^2
       +(1-\Omega^2)|y|^2|\Psi|^2+|\Psi|^4\right)\dd y.
\end{equation}
We minimize over $\Psi\in H^1(\R^2;\C)$ with $\|\Psi\|_2=1$ and
$|y|\Psi\in L^2$, and consider any choice of ground state as
$\Omega\uparrow1$.

We use the notation of~\cite{crystal}. The macroscopic coordinate $x$
keeps the cloud at a fixed scale, while in the cell coordinate $z$ the
reference lattice has area one per vortex. Thus
\begin{equation}\label{scales}
 \eps=\sqrt{1-\Omega},\qquad
 \ell_\Omega=\sqrt{\pi/\Omega},\qquad
 \delta=\sqrt\eps\,\ell_\Omega,\qquad
 z=y/\ell_\Omega,\qquad x=\delta z .
\end{equation}
Set
\begin{equation}
        \psi(x)=\eps^{-1/2}\Psi(x/\sqrt\eps),
        \qquad
        u(z)=\psi(\delta z).
\end{equation}
Identifying $\R^2$ with $\C$, we denote by $\ltri$ the triangular
lattice of unit covolume, by $d$ its nearest-neighbor distance and by
$\bt$ its Abrikosov constant. With $\ltri^*$ denoting the dual lattice,
we have
\begin{equation}\label{geometry}
 \tau=\tfrac12+i\tfrac{\sqrt3}2,\quad
 d=(\Imt)^{-1/2},\quad
 \ltri=d(\Z+\tau\Z),\qquad
 \bt=\sum_{\gamma\in\ltri^*}e^{-\pi|\gamma|^2},\qquad
 \ltri^*=J\ltri .
\end{equation}

The Thomas--Fermi density of~\cite{dfs}, its positivity set $D$ in
macroscopic coordinates and the bulk disks $\pos$ in cell coordinates
are given by
\begin{equation}\label{profile}
 s=\sqrt{2\bt/\pi},\qquad
 \rhotf(x)=\frac{(s-|x|^2)_+}{\bt},\qquad
 D=B_{\sqrt s},\qquad
 \pos=B_{\eta\sqrt s/\delta},\quad 0<\eta<1 .
\end{equation}

Fix $0<\eta<\eta'<1$ and construct the Delaunay triangulation using
the vortices in $D_{\eta',\delta}$. By~\cite[Theorem~1.1]{crystal},
for $\Omega$ close enough to $1$ each zero of $u$ in $\pos$ is simple
of degree $+1$ and has exactly six Delaunay neighbors, all in the larger
disk. The zeros can be labelled by sites of the triangular lattice,
compatibly on nested bulk disks, so that the Delaunay triangles are
mapped onto elementary triangles of $\ltri$ with orientation preserved. We write $z_\ell$ for
the zero with label $\ell\in\ltri$. Its six neighbors are the
$z_{\ell'}$ with $\ell'\sim\ell$, meaning $|\ell'-\ell|=d$.

For a rigid fit $Q_\Omega\in SO(2)$, $t_\Omega\in\R^2$, the
reference site of $z_\ell$ is $a_\ell=Q_\Omega\ell+t_\Omega$ and its
displacement is $z_\ell-a_\ell$.
We start with a fit as in~\cite[(1.10)--(1.13)]{crystal}.
It may depend on the state and on $\Omega$, and is common to all
fixed bulk disks.

\subsection{The freedom left by crystallization}\label{sec:freedom}

Part~I determines the first-order displacement when tested against
gradients. For every $\varphi\in C_c^\infty(D)$, the weighted vortex
count gives
\begin{equation}\label{previous}
 \delta^2\sum_\ell\frac{z_\ell-a_\ell}{\delta}\cdot\nabla\varphi(\delta a_\ell)
 \estby{\cite[(1.15)]{crystal}}{\longrightarrow}
 \int_D V\cdot\nabla\varphi\dd x,
 \qquad
 V(x)=-\frac1{4\pi}\nabla\log\rhotf(x)
 \byeq{profile}{=}
 \frac{x}{2\pi(s-|x|^2)} .
\end{equation}
We sum over $z_\ell\in\pos$ with $\eta$ chosen so that
$\supp\varphi\subset B_{\eta\sqrt s}$.

Thus~\eqref{previous} determines the divergence of the displacement.
To see what freedom remains, suppose that $\Div W=0$ in $D$. Then
\begin{equation}
        \int_D W\cdot\nabla\varphi\,\dd x=0,
\end{equation}
and hence~\eqref{previous} cannot distinguish $V$ from $V+W$.

Does the energy impose any further restriction on $W$? Part~I
shows that the full freedom persists for near-minimizers
with energy excess $o(1-\Omega)$~\cite[Theorem~1.6]{crystal}.
For general near-minimizers this result concerns the zeros
$\zeta_\ell$ of the orthogonal projection $p=Pu$ of $u$ onto the
lowest Landau level.

For these zeros choose a rigid fit satisfying the single-crystal
estimates of Part~I~\cite[(1.10), (1.12) and (1.13)]{crystal} on every
fixed bulk disk. We prescribe
\begin{equation}
        \HH(\delta\zeta_\ell)=\frac{\zeta_\ell-a_\ell}{\delta}
\end{equation}
and interpolate affinely on the rescaled Delaunay triangles.
As the mass-one near-minimizing family and the choice of such a fit
vary, the sets of possible strong and weak $L^2_{\rm loc}$ limits
of $\HH$ coincide and are given by

\begin{equation}
   \{V+W:\ W\in L^2_{\rm loc}(D;\R^2),\
                    \Div W=0\ \text{in }\mathcal D'(D)\}.
\end{equation}
Every field in this class can also be realized by a near-minimizing
family for which the physical vortices have the same limiting
displacement in the same fit.

Even after optimizing the rigid fit, the energy assumption alone gives
no local $L^2$ bound at this scale~\cite[Remark~5.5]{crystal}.
For ground states we will first identify the displacement on smooth
tests and then prove uniform control down to individual bonds.

\begin{figure}[!ht]
\centering
\includegraphics{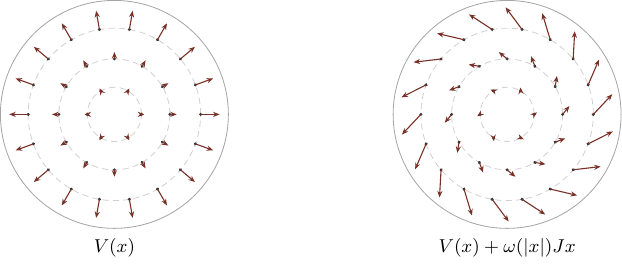}
\caption{Two displacements with the same divergence, sampled on three circles.
On the right, the angle of rotation varies with the radius.
No single rotation removes the twist on all three circles.
The arrows are magnified.}
\label{fig:twist}
\end{figure}

\Needspace{18\baselineskip}
\subsection{Main theorem on displacement and strain}

Among the divergence-free fields in Section~\ref{sec:freedom} are the
infinitesimal rigid motions. These arise even when we keep all the
vortices fixed and change only the reference lattice. A translation
of order $\delta$ in cell coordinates affects the displacement at
the scale of~\eqref{previous}. Since a fixed bulk disk has radius
of order $\delta^{-1}$ in these coordinates, a rotation through an
angle of order $\delta^2$ has the same effect on the scale of the disk.
More precisely, for $c\in\R^2$ and $\omega\in\R$, replacing $a_\ell$
by $a_\ell'=\exp(\delta^2\omega J)a_\ell+\delta c$ gives
\begin{equation}
 \frac{z_\ell-a_\ell'}{\delta}
 =
 \frac{z_\ell-a_\ell}{\delta}
 -c-\omega Jx+O(\delta^2),
 \qquad x=\delta a_\ell,
\end{equation}
uniformly on every fixed bulk disk. The fields $c+\omega Jx$ form
the three-dimensional space of infinitesimal rigid motions.

Our main theorem shows that for ground states this is the only freedom
that remains. A single choice of the reference lattice determines
the leading displacement of each vortex and the leading deformation
of each bond on every fixed bulk disk.

\begin{theorem}[Displacement and strain]\label{th:main}
Let $\Psi_\Omega$ be any family of mass-one ground states of~\eqref{eq:GP}
as $\Omega\uparrow1$, and let $z_\ell$ denote the bulk zeros of $u$,
labelled as in Section~\ref{sec:crystal2elastic}. Let $V$ be the radial
field in~\eqref{previous}. There are rotations $Q_\Omega\in SO(2)$ and
translations $t_\Omega\in\R^2$ such that the reference sites
\begin{equation}
    a_\ell=Q_\Omega\ell+t_\Omega,\qquad \ell\in\ltri,
\end{equation}
satisfy, for every fixed $0<\eta<1$,
\begin{equation}\label{goal}
 \max_{z_\ell\in\pos}
 \left|
 \frac{z_\ell-a_\ell}{\delta}-V(\delta a_\ell)
 \right|
 \longrightarrow0.
\end{equation}
For each oriented nearest-neighbor bond write
$b_{\ell\ell'}=a_{\ell'}-a_\ell$. In the same fit,
\begin{equation}\label{bondlaw}
 \max_{\substack{z_\ell\in\pos\\\ell'\sim\ell}}
 \left|
 \frac{z_{\ell'}-z_\ell-b_{\ell\ell'}}{\delta^2}
 -\nabla V(\delta a_\ell)b_{\ell\ell'}
 \right|
 \longrightarrow0 .
\end{equation}
\end{theorem}

Relation~\eqref{goal} determines the displacement of each individual
vortex. Relation~\eqref{bondlaw} determines how the regular hexagon
formed by its six nearest neighbors in the reference lattice deforms
around it.

The second statement requires considerably finer control of the
vortex positions. In cell units, the displacement of a vortex is
typically of order $\delta$, whereas the difference between the
displacements of neighboring vortices is of order $\delta^2$.
The error in~\eqref{goal} may therefore exceed the very quantity we
wish to determine. Relation~\eqref{bondlaw} resolves this finer scale
and identifies the local elastic deformation down to individual bonds.

\subsection{Geometry of the selected deformation}

\begin{figure}[!ht]
\centering
\includegraphics{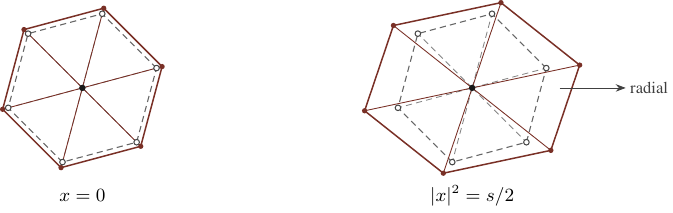}
\caption{Six bonds viewed from their common vortex. Open circles mark the
reference endpoints. Filled circles show the linear correction
in~\eqref{bondlaw}, magnified by replacing $\delta^2$ in both panels by
$0.075(2\pi s)$. In radial and tangential coordinates,
$2\pi s\nabla V$ equals $I$ on the left and
$\operatorname{diag}(6,2)$ on the right.}
\label{fig:bonds}
\end{figure}

To see how the hexagon changes shape, write $V(x)=f(r)x$, with
$r=|x|$ and $f(r)=1/[2\pi(s-r^2)]$. The radial strain is
$(rf(r))'=f(r)+rf'(r)$, while the circumferential strain is $f(r)$.
The radial stretch is therefore larger away from the center because
the displacement \emph{per unit radius} increases with $r$
(Figure~\ref{fig:bonds}).

Differentiating~\eqref{previous} gives
\begin{equation}\label{strain}
 \nabla V(x)
 \byeq{previous}{=}
 \frac{I}{2\pi(s-|x|^2)}
 +
 \frac{x\otimes x}{\pi(s-|x|^2)^2}.
\end{equation}
The matrix $\nabla V$ is symmetric, so once the overall rotation of
the lattice has been fixed there is no local infinitesimal rotation.

For a bond of direction $e=b_{\ell\ell'}/d$, relation~\eqref{bondlaw}
gives the relative change in length as
$\delta^2 e\cdot\nabla V(\delta a_\ell)e+o(\delta^2)$.
Since the smaller eigenvalue of~\eqref{strain} is at least
$1/(2\pi s)>0$, every nearest-neighbor bond in a fixed bulk disk
eventually exceeds its reference length.

At the center the two eigenvalues agree, and all six bonds stretch equally
to leading order. Away from the center the principal directions are radial
and circumferential. Their strain ratio is
\begin{equation}
        \frac{s+|x|^2}{s-|x|^2}.
\end{equation}
In particular, at $|x|^2=s/2$ the radial strain is three times the
circumferential strain. An oblique bond therefore changes direction even
though the antisymmetric part of~\eqref{strain} vanishes.

We can now return to the observation that motivated this work. Part~I
showed that the sum of the squared displacements stays bounded away
from zero. Theorem~\ref{th:main} allows us to compute its limit on
each centered bulk disk. Since $V$ uniquely minimizes the $L^2$ norm
on that disk among all attainable first-order displacement fields
restricted to it~\cite[Corollary~1.7]{crystal}, the limit is precisely
the lower bound obtained in Part~I.

\begin{corollary}[Total squared displacement]\label{cor:square}
For the sites in Theorem~\ref{th:main} and every fixed $0<\eta<1$,
\begin{equation}\label{total}
 \lim_{\Omega\uparrow1}\sum_{z_\ell\in\pos}|z_\ell-a_\ell|^2
 =
 \frac1{4\pi}
 \left(
   \frac1{1-\eta^2}
   +\log(1-\eta^2)-1
 \right).
\end{equation}
\end{corollary}

\begin{proof}

Write $x_\ell=\delta a_\ell$. By~\eqref{goal},
$\delta z_\ell=x_\ell+\delta^2V(x_\ell)+o(\delta^2)$ uniformly for
$z_\ell\in\pos$. Since $V$ points outward,
$|x_\ell|\le|\delta z_\ell|+o(\delta^2)$. Thus the scaled sites lie in
a slightly larger fixed bulk disk, where $V$ is bounded, and
$|\delta z_\ell-x_\ell|=O(\delta^2)$.

The labels are distinct, and the vortex count
in~\cite[(5.39)]{crystal} gives
$\delta^2\#\{z_\ell\in\pos\}\to\pi\eta^2s$.
The scaled lattice has cell area $\delta^2$. Since all the
selected sites lie in an $O(\delta^2)$ enlargement of $B_{\eta\sqrt s}$,
the count shows that at most $o(\delta^{-2})$ sites in this disk are
missing. The Riemann sum therefore gives
\begin{equation}
 \sum_{z_\ell\in\pos}|z_\ell-a_\ell|^2
 =\delta^2\sum_{z_\ell\in\pos}|V(\delta a_\ell)|^2+o(1)
 \longrightarrow\int_{B_{\eta\sqrt s}}|V(x)|^2\dd x .
\end{equation}
Polar integration gives~\eqref{total}.
\end{proof}

\subsection{Connection with the physical prediction}\label{sec:prediction}

The radial displacement in Theorem~\ref{th:main} agrees with the
deformation predicted in the physics literature. Watanabe, Baym and 
Pethick~\cite[(18)--(19)]{wbp} related the departure
from uniform vortex density to the Thomas--Fermi profile. Aftalion, Blanc
and Dalibard~\cite[Section~III]{abd} derived the distortion within a family
of radially deformed lattices. In the elastic description of Baym,
Pethick, Gifford and Watanabe~\cite[(31)--(34)]{bpgw}, the vortex
density determines the divergence of the displacement. Taking the
equilibrium displacement to be radial, the authors integrate this
relation to obtain the displacement field.

For the smoothed density $n_{\rm sm}(y)=\eps\rhotf(\sqrt\eps\,y)$,
put $x=\sqrt\eps\,y$. By~\eqref{scales} and~\eqref{previous}, the
predicted displacement in our units is
\begin{equation}
 -\frac{\nabla_y\log n_{\rm sm}(y)}{4\Omega}
 =-\frac{\sqrt\eps}{4\Omega}\nabla_x\log\rhotf(x)
 =\ell_\Omega\delta\,V(x),
 \qquad
 \ell_\Omega\delta=\frac{\pi\sqrt\eps}{\Omega}.
\end{equation}

Theorem~\ref{th:main} establishes this displacement
for the individual zeros of a Gross--Pitaevskii ground state without
assuming radial symmetry of the minimizer or prescribing the form
of the deformation.

The restriction to fixed bulk disks is essential at this scale. By
\eqref{previous}, the magnitude of $V(x)$ tends to infinity as
$|x|\uparrow\sqrt s$. Yet the behavior of the condensate near this
boundary enters the proof of the bulk displacement law.

\subsection{The edge of the vortex lattice}\label{sec:edgeintro}

How can the last few rows of vortices influence the displacement
in the bulk? Recall that~\eqref{previous} leaves the divergence-free
part of the displacement undetermined. Consider an area-preserving
flow with velocity $X=J\nabla g$, where $g\in C_c^\infty(\R^2)$.
The support of $X$ may cross $\partial D$. In the stress
identity of Proposition~\ref{prop:ward}, the first variation of the
trapping energy along this flow balances the work done by the shear
stress of the lattice. The flux of $X$ across every centered circle vanishes,
\begin{equation}\label{eq:edge-flux}
 \int_{\partial B_r} X\cdot n\,\dd S
 =\int_{B_r}\operatorname{div}X\,\dd x=0 .
\end{equation}
Since the trapping force is radial and has constant magnitude on each
circle, any radial density gives zero first variation of the trapping
energy. We may therefore subtract the Thomas--Fermi density.

A key step in the proof is to show that, at the order relevant to the
displacement, only the last few rows of cells contribute to this
variation. Across these rows the force and the normal velocity
$X\cdot n$ vary little. The quantity we need is thus the \emph{excess
mass per unit length} along the edge.

\medskip
\noindent\emph{Profiles at the edge.}
Near $\sqrt s\,n\in\partial D$ the circle looks straight on the scale
of a vortex cell. Measure inward depth $t$ along $-n$ and tangential
distance $y$ along $-Jn$, both in cell units. By~\eqref{profile},
\begin{equation}\label{eq:edge-tf-limit}
 \delta^{-1}\rhotf\big(\sqrt s\,n-\delta(tn+yJn)\big)
 \longrightarrow \lambda_0t_+,\qquad
 \lambda_0=\frac{2\sqrt s}{\bt},\qquad t_+=\max\{t,0\}.
\end{equation}
The condensate extends beyond $t=0$, while inside the cloud its
density oscillates from cell to cell. Is there a net gain or loss
of mass when we account for both sides of the edge?

To compare the two densities on the same scale, we center the
lowest Landau level (LLL) projection $p=Pu$ at $h_n=\sqrt s\,n/\delta$
and set
\begin{equation*}
 \tag{\theequation a}\label{eq:edge-profile}
 U_{\delta,n}(t,y)=\delta^{-1/2}(\tau_{h_n}p)\big(-(t+iy)n\big).
\end{equation*}
Here $\tau_a f(\zeta)=\e^{-i\pi Ja\cdot\zeta}f(\zeta+a)$ is the
magnetic translation. It preserves the class of LLL fields
$U(\zeta)=\e^{-\pi|\zeta|^2/2}F(\zeta)$ with $F$ entire.
We identify fields that differ by a constant phase.
By~\eqref{higher}, $u-p=O(\delta^2)$ near the edge, so the projection
error is negligible on this scale. A limiting profile $U$ on the whole
plane thus has \emph{local excess density} $|U(t,y)|^2-\lambda_0t_+$.

\medskip
\noindent\emph{Averaging along the edge.}
Two points one cell apart along the circle have normals differing
by only $O(\delta)$, yet they may sample quite different parts of the
vortex pattern. The \emph{edge Young measure}~\cite{am} records the
distribution of profiles at almost every limiting normal $n$.

More precisely, along a subsequence the maps $n\mapsto U_{\delta,n}$
generate a family of probability measures $\nu_n$. For every bounded
continuous function $G$ of the profile, the average of $G(U_{\delta,n})$
over any fixed arc of normals converges to the average of
$\nu_n(G)=\int G(U)\dd\nu_n(U)$ over that arc. Continuity here refers
to local smooth convergence modulo phase.

Shifting the observation point by a fixed tangential distance in cell
units changes the arc endpoints by only $O(\delta)$ in angle.
Section~\ref{sec:profiles} shows that for almost every $n$,
$\nu_n$ is invariant under all $\tau_{(0,k)}$, $k\in\R$.

Fix such an $n$ and write $\nu=\nu_n$. The mean density at depth $t$
is independent of $y$ and is given by
\begin{equation}\label{eq:edge-mean-density}
       \overline q(t)=\int |U(t,y)|^2\dd\nu(U).
\end{equation}

To find the excess mass per unit length, we integrate in the normal
direction. Since the integral need not converge absolutely, we set
\begin{equation}\label{eq:edge-mass-cutoff}
 m_R=\int_\R\chi_R(t)\bigl(\overline q(t)-\lambda_0t_+\bigr)\dd t ,
\end{equation}
where $\chi_R$ is smooth, equals one for $t<R$ and zero for $t>2R$,
and satisfies $|\chi_R^{(j)}|\le C_jR^{-j}$. As $R$ grows, we include
more of the interior while retaining all the exterior mass. We write
$m=\lim_{R\to\infty}m_R$ when the limit exists, and $m(n)$ when we
wish to indicate the normal.

\medskip
\noindent\emph{The energy of an edge profile.}
How does minimization determine $m$? At fixed mass we may subtract
the value of the trap potential at the edge. In the cell coordinates
of~\eqref{scales}, the remaining potential and the density are both
of order $\delta$. In units of $\delta^2$ the trapping and quartic
terms of the rescaled Gross--Pitaevskii energy give the excess energy density
\begin{equation}\label{eq:edge-density}
 D_t(v)=|v|^4-2\bt\lambda_0t|v|^2+\bt\lambda_0^2(t_+)^2,
 \qquad v=U(t,y).
\end{equation}
Here $-2\bt\lambda_0t=-4\sqrt s\,t$ is the linearized potential.
The last term makes the cell average vanish for a triangular state of
mean density $\lambda_0t_+$ at fixed $t$. Appendix~\ref{sec:edgevarproof}
derives the local minimality condition (H2) below for limiting profiles
of ground states.

\medskip

\noindent\emph{Triangular fits.}
Far inside the cloud we expect $U$ to resemble a triangular lattice
with slowly varying amplitude $\sqrt{\lambda_0t}$. Let $\trig$ denote
the triangular LLL fields of unit mean-square amplitude, allowing
arbitrary rotations, magnetic translations and constant phases.
For a fixed sufficiently large window radius $l$ and $t>0$, set
\begin{equation*}
 \tag{\theequation a}\label{eq:edge-fit}
 \epsilon_U(t,y)=
 \min_{\Phi\in\trig}
 \left\|
 \frac{1}{\sqrt{\lambda_0t}}
 \left(1-\frac{\zeta}{2t}\right)
 (\tau_{(t,y)}U)(\zeta)-\Phi(\zeta)
 \right\|_{C^0(\overline B_l)} .
\end{equation*}
Here $\zeta$ is the complex coordinate relative to the window center.
The factor $1-\zeta/(2t)$ removes the first-order variation of the
amplitude. We call a minimizing $\Phi$ a \emph{triangular fit}.

For the straight-edge problem, we call the edge \emph{irrational} with respect to a lattice $\Lambda$ if no
nonzero vector of $\Lambda$ is parallel to it.

\begin{theorem}[No excess mass at an irrational edge]\label{th:halfplane}
In coordinates $(t,y)\in\R^2$, let $\{t=0\}$ be the edge,
with $t$ measuring inward depth and $y$ tangential distance.
Let $\Lambda$ be a rotated copy of $\ltri$ and let $\nu$ be a
probability measure on LLL fields on $\R^2$ modulo constant phase,
invariant under all tangential magnetic translations $\tau_{(0,y)}$,
$y\in\R$. Fix a window radius $l\ge l_0$ in~\eqref{eq:edge-fit},
where $l_0$ is a sufficiently large absolute constant. Suppose the
following conditions hold.
\begin{enumerate}
\item[(H1)]\inputlabel{H1}{hyp:edge-growth} $\nu$-almost every field $U$ satisfies $|U(t,y)|^2\le C(1+|t|)$,
with a constant $C$ independent of $U$;
\item[(H2)]\inputlabel{H2}{hyp:edge-minimality} $\nu$-almost every field $U$ satisfies
$\int_{\R^2}\big[D_t(U+\varphi)-D_t(U)\big]\ge0$ for every
Schwartz LLL perturbation $\varphi$, also when $\varphi$
is chosen measurably as a function of $U$;
\item[(H3)]\inputlabel{H3}{hyp:edge-tails} on $\nu$-average, the local fitting error
is square integrable with weight $t^2$ far inside the cloud, and the
exterior density has a finite first moment. More precisely, for some $t_0>0$,
\begin{equation}\label{eq:edge-tails}
 \nu\Big(\int_{t_0}^\infty t^2\,\epsilon_U(t,0)^2\dd t\Big)
 +\nu\Big(\int_{-\infty}^0|t|\,|U(t,0)|^2\dd t\Big)<\infty ;
\end{equation}
\item[(H4)]\inputlabel{H4}{hyp:edge-orientation} for $\nu$-almost every field $U$, along almost every ray of fixed
$y$, the orientation of the triangular fit in~\eqref{eq:edge-fit}
converges to that of $\Lambda$ modulo $\pi/3$ as $t\to+\infty$,
for every choice of minimizer.
\end{enumerate}
Then the mean excess mass $m=\lim_{R\to\infty}m_R$ exists
and is independent of the choice of $\chi_R$. If the edge is irrational
with respect to $\Lambda$, then $m=0$.
\end{theorem}

\noindent\emph{Why irrationality matters.}
Translate the profile by a period $e=(h,k)$ of $\Lambda$. This
preserves the reference lattice deep inside the cloud. The translated
density is $|U(t+h,y+k)|^2$, so changing variables replaces $D_t$
by $D_{t-h}$. At fixed $v=U(t,y)$,
\begin{equation}\label{eq:edge-shift}
 \left.\frac{\mathrm d}{\mathrm dh}D_{t-h}(v)\right|_{h=0}
 =-\partial_t D_t(v)
 =4\sqrt s\,\bigl(|v|^2-\lambda_0t_+\bigr).
\end{equation}
The factor in parentheses is the local excess density. Averaging
along the edge and integrating in depth as in~\eqref{eq:edge-mass-cutoff}
suggests an energy change of $4\sqrt s\,h\,m$ per unit length to
first order.

Since $\tau_e U-U$ need not decay, we cannot apply (H2) directly.
Section~\ref{sec:join} corrects the amplitude and phase of the
translate and joins it to $U$ deep inside the cloud. The resulting
comparison gives, for small $|h|$,
\begin{equation}\label{eq:edge-force}
                   0\le 4\sqrt s\,h\,m+Ch^2 .
\end{equation}
Using both $e$ and $-e$ gives $4\sqrt s\,|m|\le C|h|$ for $h\ne0$.
At an irrational edge there are periods with arbitrarily small
nonzero $h$. Their tangential components $k$ may be very large,
but $C$ is independent of $k$. Hence $m=0$.

\medskip
For the circular cloud, Section~\ref{sec:profiles} verifies (H1)--(H4)
for almost every $n$, with the same bulk lattice expressed in each
local frame. Each nonzero lattice vector is parallel to the tangent
at just two points of the circle. Thus only countably many normals
give rational edges, and Theorem~\ref{th:halfplane} yields $m(n)=0$
almost everywhere. Thus the last rows of vortices make no contribution
to the first variation of the trapping energy at this order.

\subsection{Related work}\label{sec:related}

\noindent\emph{Vortex spacing and particle density.}
Experiments on rotating condensates revealed large triangular arrays
of vortices~\cite{abo}, with lattice order persisting into the
lowest-Landau-level regime~\cite{schweikhard}.
In one of the measurements of Coddington et al.~\cite[Fig.~2(e)]{codd},
the vortex spacing varied by less than $2\%$ across a region in which
the particle density varied by $35\%$. How can a nearly uniform lattice
produce such a nonuniform density?

In the lowest Landau level~\cite{cooper,fetter,ho}, each zero $a$
of the holomorphic part $F$ of the wave function can be factored out
as $F(z)=(z-a)G(z)$, with $G$ entire.
The effect of moving many zeros by small amounts can therefore be
substantial. Cooper, Komineas and Read~\cite{ckr} found numerically
that a slight distortion of the lattice produces a Thomas--Fermi
profile after averaging over many cells. For analytical treatments
of this effect see~\cite{abd,wbp}.
Aftalion and Blanc~\cite{ab} determined the optimal distortion within
a class of deformed triangular lattices. Nguyen and Rougerie~\cite{nr}
derived an effective Thomas--Fermi model in the fast rotation limit.
For further background on crystallization we refer to Part~I~\cite{crystal}.

\medskip
\noindent\emph{Radial and azimuthal distortions.}
Sheehy and Radzihovsky~\cite{sr} argued on symmetry grounds that
radial shear of the superfluid flow could induce an azimuthal
distortion of the vortex lattice. Their zero-temperature model~\cite{sr2}
yields a purely radial distortion. They leave open whether an
azimuthal component would arise in a two-fluid model incorporating
thermally excited quasiparticles.
For Gross--Pitaevskii ground states,
Theorem~\ref{th:main} shows that exact minimization selects the radial
displacement once the reference lattice is fixed by a single rigid
motion. It also determines the leading change in each bulk bond.

\medskip
\noindent\emph{Elasticity of the vortex lattice.}
Tkachenko studied the energy, oscillations and shear modulus of vortex
lattices in an incompressible fluid~\cite{tk66,tk66b,tk69}.
Baym and Chandler~\cite{baymchandler} incorporated lattice elasticity
into the hydrodynamics of rotating superfluids, reviewed
in~\cite{soninrmp}. In a compressible condensate the shear modulus
and the sound speed both enter the long-wavelength dispersion relation
for Tkachenko modes~\cite{baym03,cps04,sonin}. These oscillations were
observed by Coddington, Engels, Schweikhard and Cornell~\cite{codd03}.
For the linear stability of the Abrikosov lattice under the
lowest-Landau-level evolution we refer to Germain, Schwinte and
Thomann~\cite{gst}.

In the lowest Landau level one can compute the shear modulus
by uniformly shearing the period cell~\cite{kwc,sonin}. Proposition~\ref{prop:transfer} shows
that the same coefficient governs the response of the averaged stress
to the spatially varying strain of the ground state. Its relation to
the shear modulus of the Abrikosov lattice near $H_{c2}$ is given in
Remark~\ref{rem:c66}.

\medskip
\noindent\emph{From discrete to continuum elasticity.}
In atomistic models the particle positions are the variables in the
energy. Examples include the studies of the Cauchy--Born rule
in~\cite{em07,ft02} and the derivation of linear elasticity from pair
interactions in~\cite{bsv07}. For vortices, the positions must first
be recovered from a field. Sandier and Serfaty~\cite{ss} derived an
interaction energy for the rescaled vortex positions in the
Ginzburg--Landau model. Here Part~I matches each bulk zero to a site of a
single triangular lattice.

The fitting estimate in Section~\ref{sec:rate} uses the Fourier
weight~(\ref{in:weight}) obtained from the Gaussian minorant
of~\cite{gauss}. For the role of Fourier interpolation in universal
optimality see~\cite{ckmrv}. To control the variation of the fitted
rotations we use the geometric rigidity theorem of Friesecke, James
and M\"uller~\cite{fjm}.

\medskip
\noindent\emph{The edge of the condensate.}
Aftalion, Blanc and Nier~\cite{abn,abnpra} proved that a minimizer of
the lowest-Landau-level functional has infinitely many zeros and
studied the role of vortices outside the region of appreciable density.
A different difficulty at the edge arises in Sonin's continuum theory
of Tkachenko modes~\cite{soninbc}. Even where the equilibrium density
vanishes, a singular displacement can produce a finite, nonzero stress, so the
boundary condition requires a separate argument.
In the present problem, the boundary contribution to the shear equation
is determined by the mean excess mass of the microscopic edge profiles
introduced in Section~\ref{sec:edgeintro}.

\medskip
\noindent\emph{Organization of the paper.}
Section~\ref{sec:structure} presents the structure of the proof and
derives Theorem~\ref{th:main} from the main auxiliary results.
Section~\ref{sec:fields} describes the projected field, and
Section~\ref{sec:transfer} establishes the two bulk equations.
Sections~\ref{sec:rate} and~\ref{sec:middle} extend the quantitative
control of the lattice towards the edge. Section~\ref{sec:profiles}
identifies the boundary contribution to the shear equation, and
Section~\ref{sec:join} proves Theorem~\ref{th:halfplane}.
Appendices~\ref{sec:fieldproofs}--\ref{sec:halfproofs} contain the
detailed proofs associated with Sections~\ref{sec:fields}--\ref{sec:join},
respectively. Appendices~\ref{sec:skeletonproofs}--\ref{sec:meso}
develop the duality and interior rigidity arguments used in
Section~\ref{sec:structure}.

\section{Structure of the proof}\label{sec:structure}\label{sec:strategy}

We first identify the displacement up to a rigid motion by testing
against smooth vector fields. To pass from this macroscopic description
to individual vortices and nearest-neighbor bonds, we then control the
strain on each triangle.

We work with the zeros $\zeta_\ell$ of the lowest Landau level
projection $p=Pu$ until the final passage to the physical vortices. Recall the piecewise affine
interpolant $\HH$ of Section~\ref{sec:freedom} and write $W_\delta$
for its deviation from the radial field $V$,
\begin{equation}
 \HH(\delta\zeta_\ell)=\frac{\zeta_\ell-a_\ell}{\delta},
 \qquad W_\delta=\HH-V.
\end{equation}
All pairings on $D$ with compactly supported tests are understood
for $\delta$ small enough that the triangulation covers the support.

\subsection{The divergence equation and the role of shear}\label{sec:divoutline}

The weighted vortex count~\eqref{previous} tests the displacement
against gradients. Its analogue for $\HH$ reads
\begin{equation}
       \int_D W_\delta\cdot\nabla f\dd x\longrightarrow0
       \quad\text{for every }f\in C_c^\infty(D),
       \qquad\text{or equivalently}\qquad
       \Div W_\delta\longrightarrow0\quad\text{in }\mathcal D'(D).
\end{equation}
This is the interior part of Proposition~\ref{prop:A}. Our first goal
is to find $c_\delta\in\R^2$ and $\omega_\delta\in\R$ such that
\begin{equation}
       W_\delta-c_\delta-\omega_\delta Jx\longrightarrow0
       \qquad\text{in }\mathcal D'(D).
\end{equation}

To see what the divergence misses, return to the twist
$W(x)=\omega(r)Jx$ in Figure~\ref{fig:twist}, where $r=|x|$.
For $r>0$ we have $\Div W=\omega'(r)(x/r)\cdot Jx=0$, even when
neighboring circles rotate through different angles. To measure the
resulting shear we use the trace-free strain
\begin{equation}
 \Et U=\dev\!\left(\frac{\nabla U+(\nabla U)^t}{2}\right),
 \qquad\text{where}\qquad \dev C=C-\tfrac12(\tr C)I.
\end{equation}
For the twist, the shear vanishes precisely when all circles rotate
through the same angle. Indeed, in the orthonormal polar frame
$(e_r,e_\theta)$ we have
\begin{equation}
       \Et W=\frac{r\omega'(r)}2
              \begin{pmatrix}0&1\\1&0\end{pmatrix}.
\end{equation}

Suppose for a moment that $W_\delta$ has a limit $W$ smooth up to
the boundary. For $H=V+W$, linear elasticity suggests a local shear
energy density proportional to $w_0|\Et H|^2$, with $w_0=\rhotf^2$
since the interaction energy is quadratic in the particle density
(Remark~\ref{rem:c66}). The variation $H+tX$ with $\Div X=0$ preserves
the divergence and gives a first variation proportional to
$w_0\,\Et H:\Et X$. The contribution of $V$ integrates to zero on
every centered bulk disk. Indeed, by radial symmetry we may average
the polar components of $X$ around each circle. Since $\Div X=0$,
the flux through each circle vanishes, so the averaged field is a
twist. Its strain is off-diagonal in the polar frame and hence
orthogonal to the diagonal tensor $\Et V$. If the edge exerts no
traction, we expect the shear equation to take the form
\begin{equation}
      \int_D w_0\,\Et W:\Et X\dd x=0
      \qquad\text{for every smooth }X\text{ on }\overline D
      \text{ with }\Div X=0.
\end{equation}
The vortex count gives $\Div W=0$, so we may take $X=W$. Then
$\int_D w_0|\Et W|^2\dd x=0$, hence $\Et W=0$ since $w_0>0$ in $D$.
It follows that $\nabla W$ is skew-symmetric, say $\nabla W=\lambda(x)J$.
Commuting mixed derivatives gives
\begin{equation}
  (-\partial_1\lambda,0)=\partial_1\partial_2 W
  =\partial_2\partial_1 W=(0,\partial_2\lambda).
\end{equation}
Thus $\lambda$ is constant and $W(x)=c+\omega Jx$. Absorbing this
rigid motion into the reference lattice gives $W=0$.

Once $\HH\to V$ in distributions for the adjusted fit,
Proposition~\ref{th:interior} upgrades this to uniform convergence
on each fixed bulk disk, giving~\eqref{goal}. The stronger conclusion
$\nabla\HH\to\nabla V$ in $L^\infty$ on these disks gives the bond
law~\eqref{bondlaw}.

The elastic energy serves only as a local guide. Indeed,
by~\eqref{strain}, $w_0|\Et V|^2$ grows like $(\sqrt s-|x|)^{-2}$
near the edge and is therefore not integrable over $D$. We derive
the stress balance directly from the Gross--Pitaevskii
Euler--Lagrange equation.
The formal choice $X=W$ explains why the edge matters, since $W$
need not vanish near $\partial D$. We have no a priori local $L^2$
bound on $W_\delta$ to extract a weak limit, so we use fixed tests
(Section~\ref{sec:dualoutline}). These too can reach the edge.

We first control the error in the divergence equation on disks
approaching the edge. Set
\begin{equation}
 t_\delta=\delta^{2/5},\qquad
 D^*_\delta=\{|x|<\sqrt s-2t_\delta\},\qquad
 \dep_\delta=t_\delta/\delta=\delta^{-3/5}.
\end{equation}
The omitted strip has width $2t_\delta\to0$ on the scale of the cloud
and $2\dep_\delta\to\infty$ in cell units. The estimates in
Appendix~\ref{sec:mesoproofs} require $\delta/t_\delta^2\to0$ and
$t_\delta^3/\delta\to0$, so any $t_\delta=\delta^\alpha$ with
$1/3<\alpha<1/2$ would do.

We retain the normalization of Part~I~\cite[Section~5.3, Steps~3
and~5]{crystal}. In macroscopic coordinates, we choose the reference
rotation on the central disk $B_{\sqrt s/2}$ and fix the translation
so that $\HH$ has zero mean there. Keeping this fit fixed, we extend
the rescaled triangulation of projected zeros to cover the disk
$|x|\le\sqrt s-t_\delta$.

\begin{proposition}[Divergence equation]\label{prop:A}
The circles $\{|x|=\sqrt s-\tau\}$ with
$t_\delta\le\tau\le2t_\delta$, which include $\partial D^*_\delta$, satisfy
\begin{equation}\label{boundaryW}
 \sup_{t_\delta\le\tau\le2t_\delta}\ t_\delta^2\int_{\{|x|=\sqrt s-\tau\}}|W_\delta|\dd\sigma=o(1).
\end{equation}
For every smooth $f$ on $\overline D$ with $f=\nabla f=0$ on $\partial D$,
\begin{equation}\label{pressure}
 \int_{D^*_\delta}W_\delta\cdot\nabla f\dd x=o(1).
\end{equation}
\end{proposition}

Equation~\eqref{pressure} extends the interior identity to tests
that vanish together with their gradient on $\partial D$.
Since $w_0=O(t_\delta^2)$ on $\partial D^*_\delta$,
estimate~\eqref{boundaryW} controls the boundary term when we
integrate the shear equation by parts in Section~\ref{sec:mainproof}.
Appendix~\ref{sec:mesoproofs} justifies the extension of the
triangulation and proves Proposition~\ref{prop:A}.

\subsection{The shear equation and boundary traction}

We return to the balance of shear stress in Section~\ref{sec:divoutline}.
Since $D$ is a disk, every smooth divergence-free test field $X$ on
$\overline D$ admits a smooth stream function $g$. We write
\begin{equation}
             X=J\nabla g,\qquad
             \partial_\theta g=Jx\cdot\nabla g.
\end{equation}
The condition $\Div X=0$ allows $X$ to point outward on one arc of
$\partial D$ and inward on another. The next proposition, proved in
Section~\ref{sec:tractionproof}, expresses the contribution of the last
rows of vortices in terms of the mean excess mass per unit length
$m(n)$ introduced in Section~\ref{sec:edgeintro}. Here $K_\triangle>0$
denotes the shear modulus of the triangular lattice defined in~\eqref{K}.

The local bounds and Cauchy estimates place all profiles $U_{\delta,n}$
in a common compact set for local smooth convergence modulo phase,
so we can combine the Young measure theorem with compactness of $SO(2)$.

\begin{proposition}[Shear equation with boundary term]\label{prop:traction}
Let $\Omega_j\uparrow1$ and choose a mass-one ground state
$\Psi_{\Omega_j}$ for each $j$. Set $\delta_j=\delta(\Omega_j)$
as in~\eqref{scales}. There is a subsequence along which the fitted
rotations $Q_{\Omega_j}$ converge and the maps $n\mapsto U_{\delta_j,n}$
generate a Young measure $(\nu_n)_{n\in\mathbb S^1}$ in the sense of
Section~\ref{sec:edgeintro}.

Along every such subsequence, the mean excess mass $m(n)$ associated
with $\nu_n$ exists for almost every $n$, and $m\in L^1(\mathbb S^1,\mathrm d\sigma)$.
For $\delta=\delta_j$ and every $g$ smooth on a neighborhood of $\overline D$,
\begin{equation}\label{edgetraction}
 K_\triangle\int_{D^*_\delta}w_0\,\Et W_\delta:\Et(J\nabla g)\dd x
 =8\pi\sqrt s\int_{\mathbb S^1}(\partial_\theta g)(\sqrt s\,n)\,
   m(n)\dd\sigma(n)+o_g(1).
\end{equation}
\end{proposition}

To interpret the boundary term, put $R=\sqrt s$ and let $n(x)=x/R$
be the outward unit normal on $\partial D$. Since
$\partial_\theta g(Rn)=-R\,X(Rn)\cdot n$, we have
\begin{equation}
 8\pi R\int_{\mathbb S^1}m(n)\,\partial_\theta g(Rn)\dd\sigma(n)
 =-8\pi R\int_{\partial D}m(x/R)\,X(x)\cdot n(x)\dd S(x).
\end{equation}
Here $\dd\sigma$ and $\dd S$ denote arclength on $\mathbb S^1$ and
$\partial D$, respectively. Thus the excess mass couples to the normal
component of $X$.
Equivalently, in terms of the stream function $g$, the
boundary term is the distribution $-8\pi R\,\partial_\theta m$
acting on $g(R\,\cdot)$ on the unit circle.

Since $\Div X=0$, the total flux of $X$ through $\partial D$ vanishes.
To recover the homogeneous shear equation of Section~\ref{sec:divoutline},
it would therefore suffice to show that $m$ is constant almost everywhere.
Theorem~\ref{th:halfplane} gives a stronger conclusion. Exact minimization
at the edge forces the mean excess mass itself to vanish.

\begin{corollary}[Traction-free edge]\label{th:tractionfree}
Along every subsequence as in Proposition~\ref{prop:traction},
$m(n)=0$ for almost every $n$.
\end{corollary}

We prove Corollary~\ref{th:tractionfree} in Section~\ref{sec:halfplane}.
Although the limiting orientation and the Young measure may depend
on the subsequence, the boundary term in~\eqref{edgetraction} always
vanishes. The shear equation therefore holds for the full family of
ground states and every fixed smooth divergence-free test field $X$.

Two boundary terms enter the proof. The last rows of vortices may
contribute a traction at the physical edge $\partial D$. A second
term arises when we integrate by parts on the smaller disk $D^*_\delta$.
Corollary~\ref{th:tractionfree} eliminates the first contribution,
while~\eqref{boundaryW} controls the second.

\subsection{The dual problem}\label{sec:dualoutline}

With the boundary traction removed, we return to the formal argument
of Section~\ref{sec:divoutline}. We would like to test the shear equation
with the limiting displacement $W$, but we have yet to establish the
existence of such a limit. Nor can we take $X=W_\delta$, since
$W_\delta$ need not be divergence-free and we control the errors
in~\eqref{pressure} and~\eqref{edgetraction} only for fixed tests.

We therefore seek fixed tests $Y\in C_c^\infty(D;\R^2)$ for which
$\int_D W_\delta\cdot Y\dd x\to0$. The divergence equation~\eqref{pressure}
tests $W_\delta$ against gradients, while integration by parts in
the shear equation gives the second term in the decomposition
\begin{equation}
       Y=
       \underbrace{\qquad\nabla f\qquad}_{\text{divergence equation}}
       \;-\;
       \underbrace{\Div\bigl(w_0\Et(J\nabla g)\bigr)}_{\text{shear equation}}.
\end{equation}
Here $f,g$ are smooth on $\overline D$ and $f=\nabla f=0$ on
$\partial D$, as required in~\eqref{pressure}. Even when $Y$ is
supported well inside $D$, the two terms may reach the edge.

Which fields $Y$ admit this decomposition? Every infinitesimal rigid
motion $x\mapsto c+\omega Jx$ has zero divergence and zero strain.
Pairing the decomposition with this motion and integrating by parts
over $D$ therefore gives $\int_D Y\cdot(c+\omega Jx)\dd x=0$, since
$f$ and $w_0$ vanish on $\partial D$. Orthogonality to the two
translations and the infinitesimal rotation means that $Y$ has zero
total force and zero torque. The next proposition, proved in
Appendix~\ref{sec:duality}, shows that these three conditions are
also sufficient.

\Needspace{8\baselineskip}
\begin{proposition}[The dual problem]\label{prop:dual}
Let $Y\in C_c^\infty(D;\R^2)$ satisfy
\begin{equation}\label{rigidorth}
        \int_DY\dd x=0,
        \qquad
        \int_DJx\cdot Y\dd x=0.
\end{equation}
Then there are smooth functions $g,f$ on $\overline D$ such that
\begin{equation}\label{dual}
 Y=\nabla f-\Div\bigl(w_0\Et(J\nabla g)\bigr),
 \qquad
 f=\nabla f=0
 \quad\text{on }\partial D.
\end{equation}
\end{proposition}

Thus the two equations, together with the boundary
estimate~\eqref{boundaryW}, give $\int_D W_\delta\cdot Y\dd x\to0$ for
every $Y$ satisfying~\eqref{rigidorth}. As we show in Steps~1 and~2
of the proof of Theorem~\ref{th:main}, this yields the convergence
modulo rigid motions sought in Section~\ref{sec:divoutline}. There
exist $c_\delta\in\R^2$ and $\omega_\delta\in\R$ such that
\begin{equation}
       W_\delta-c_\delta-\omega_\delta Jx\longrightarrow0
       \qquad\text{in }\mathcal D'(D).
\end{equation}

\begin{remark}[Angular modes]\label{rem:modes}

The stream functions $-x_2$, $x_1$ and $|x|^2/2$ generate $e_1$, $e_2$
and $Jx$, respectively. Together with the constants they span the
kernel of the dual operator on functions smooth up to the circle
(Appendix~\ref{sec:duality}). To see where the boundary condition
enters, we examine~\eqref{edgetraction} one angular mode at a time.

\emph{The zeroth mode.}
For $g=G(r)$ we have $\partial_\theta g=0$, so the boundary term
in~\eqref{edgetraction} vanishes for every $m$. The test field
$X=J\nabla g=\alpha(r)Jx$, with $\alpha(r)=G'(r)/r$, is itself a
twist. For a smooth twist $W=\omega(r)Jx$, the calculation in
Section~\ref{sec:divoutline} reduces the homogeneous shear equation to
\begin{equation}
 0=\int_D w_0\,\Et W:\Et X\dd x
   =\pi\int_0^{\sqrt s} w_0(r)\,r^3\omega'(r)\alpha'(r)\dd r .
\end{equation}
We can prescribe any $\alpha'\in C_c^\infty((0,\sqrt s))$ by taking
$\alpha$ constant near zero and zero near the edge. This balance of
torque forces $\omega'=0$ and rules out the twist in
Figure~\ref{fig:twist}. For these bulk tests it follows from
stationarity alone (Propositions~\ref{prop:transfer} and~\ref{prop:ward}).
The twisted near-minimizers of~\cite[Theorem~1.6]{crystal} need not
be stationary.

\emph{The first modes.}
Take $g=x_1$ and $g=x_2$ in~\eqref{edgetraction}. In both cases
$J\nabla g$ is constant, so its strain vanishes. The two angular
derivatives are $-x_2$ and $x_1$, respectively. Passing to the limit
gives $\int_{\mathbb S^1}n\,m(n)\dd\sigma(n)=0$, the counterpart at
the edge of the center-of-mass identity $\int_{\R^2}z|u|^2\dd z=0$.

\emph{Higher modes.}
For each $k\ge2$ there is a nonzero stream function $\psi$ in
the $k$th angular mode, smooth in $D$ and of finite weighted energy
$\int_D w_0|\dev D^2\psi|^2\dd x$, such that $J\nabla\psi$ satisfies
the homogeneous shear equation for all tests supported inside $D$.
For some tests that reach the edge it produces a nonzero boundary term.
Appendix~\ref{sec:angularmodes} constructs these examples. They show
why we need the boundary condition even though $w_0$ vanishes
quadratically at the edge.

\end{remark}

Two steps remain. We must absorb $c_\delta+\omega_\delta Jx$ into
the reference lattice and control the displacement and its gradient
on individual triangles.

\subsection{Interior rigidity}

Suppose first that we have adjusted the fit so that $\HH\to V$
in distributions. This controls averages of the displacement against
fixed smooth tests. To obtain the displacement law~\eqref{goal} for
individual vortices, we need $\HH\to V$ uniformly on every fixed
bulk disk. For the bond law~\eqref{bondlaw}, we also need
$\nabla\HH\to\nabla V$ uniformly on the triangles in each such disk.

Even uniform convergence of the displacements allows the strain to
oscillate on the scale of a single cell. For example,
$\delta\sin(x_1/\delta)e_1$ tends uniformly to zero, while its gradient
oscillates with amplitude one. The following rigidity result rules out
such oscillations for the constrained stationary states of Part~I.
At this stage of the argument, exact minimization is no longer needed.

In cell coordinates $z=x/\delta$, let $h$ be the piecewise affine
displacement of the projected vortices and $B$ its gradient on each
triangle. Thus
\begin{equation}
 h(z)=\delta\HH(\delta z),\qquad
 B(z)=\nabla_z h(z)=\delta^2\nabla_x\HH(\delta z).
\end{equation}

\begin{proposition}[Interior rigidity]\label{th:interior}
Let $\Psi_\Omega$ be a family of mass-one constrained stationary states
satisfying
\begin{equation}
        \Egp(\Psi_\Omega)-\min\Egp=o(1-\Omega)
        \qquad\text{as }\Omega\uparrow1.
\end{equation}
Assume that for a single rigid fit $a_\ell=Q_\Omega\ell+t_\Omega$
the displacement $h$ of the projected zeros and its gradient $B$
satisfy, for every fixed $0<\eta<1$,
\begin{equation}\label{bulkfit}
 \norm{B}_{L^\infty(\pos)}=o(1),\qquad
 \norm{B}_{L^2(\pos)}=o(1),\qquad
 \delta\norm{h}_{L^2(\pos)}=o(1).
\end{equation}

\Needspace{6\baselineskip}
Then the following statements hold for any two concentric bulk disks
$K\Subset K'\Subset D$.

\smallskip
\noindent\textup{(i) \textbf{Interior gradient estimate.}}
For every integer $m\ge0$,
\begin{equation}\label{main}
 \norm{\nabla\HH}_{L^\infty(K)}
 \le C_{K,K',m}\bigl(1+\norm{\HH}_{H^{-m}(K')}\bigr).
\end{equation}
Here $H^{-m}(K')$ denotes the dual of $H^m_0(K')$.

\smallskip
\noindent\textup{(ii) \textbf{Convergence of displacements and gradients.}}
If, in addition, $\HH\to V_0$ in $\mathcal D'(D)$ for a smooth vector
field $V_0$, then
\begin{equation}\label{upgrade}
 \norm{\HH-V_0}_{L^\infty(K)}
 +
 \norm{\nabla\HH-\nabla V_0}_{L^\infty(K)}
 \longrightarrow0.
\end{equation}
The gradients of the piecewise affine interpolants are taken almost
everywhere.
\end{proposition}

For the fit chosen in Section~\ref{sec:divoutline}, the bounds
in~\eqref{bulkfit} follow directly from the single-crystal estimates
for the projected zeros in Part~I~\cite[Corollary~1.4]{crystal}.

In~\textup{(ii)}, the uniform boundedness principle and Sobolev
embedding turn distributional convergence into a uniform bound on
$\HH$ in $H^{-m}(K')$ for some $m$. Estimate~\eqref{main} then gives
a uniform Lipschitz bound on $K$. Since one smooth average controls
the additive constant, compactness and uniqueness of the distributional
limit give $\HH\to V_0$ locally uniformly.
Convergence of the gradients relies on the rigidity of the triangular
lattice under the linearized Euler--Lagrange equation. The proof is
given in Appendix~\ref{sec:meso}.

We now return to the adjustment of the fit. To apply
Proposition~\ref{th:interior}, we must realize the subtraction of
$c_\delta+\omega_\delta Jx$ in Section~\ref{sec:dualoutline} to
leading order by a rigid motion of the reference lattice while
preserving~\eqref{bulkfit}.

\begin{lemma}[Rigid adjustment of the reference lattice]\label{lem:rigidadjust}
In the setting of Proposition~\ref{th:interior}, let
$a_\ell=Q_\Omega\ell+t_\Omega$ be a rigid fit satisfying~\eqref{bulkfit}
and let $\HH$ be the corresponding displacement interpolant. Let $c_\delta\in\R^2$ and
$\omega_\delta\in\R$ satisfy
\begin{equation}
       |c_\delta|+|\omega_\delta|=o(\delta^{-1}).
\end{equation}
Define the adjusted reference sites by
\begin{equation}
       \widetilde a_\ell=O_\delta a_\ell+\delta c_\delta,
       \qquad O_\delta=\exp(\delta^2\omega_\delta J).
\end{equation}
On the same triangulation, let $\widetilde H_\delta$ be the piecewise
affine interpolant determined by
\begin{equation}
       \widetilde H_\delta(\delta\zeta_\ell)
       =\frac{\zeta_\ell-\widetilde a_\ell}{\delta}.
\end{equation}
Then the adjusted fit also satisfies~\eqref{bulkfit}, and
\begin{equation}
       \widetilde H_\delta(x)
       =\HH(x)-c_\delta-\omega_\delta Jx+o(1)
       \qquad\text{in }H^1_{\mathrm{loc}}(D).
\end{equation}
\end{lemma}

The proof is given in Appendix~\ref{sec:rigid}.

\subsection{Proof of Theorem~\ref{th:main}}\label{sec:mainproof}

\begin{proof}[Proof of Theorem~\ref{th:main}]

Let $\Psi_\Omega$ be any family of mass-one ground states. Since these
are constrained stationary states with zero energy excess, the
single-crystal result of Part~I applies. By~\cite[Corollary~1.4]{crystal}
we can label the zeros $\zeta_\ell$ of $p=Pu$ using one rigid fit
$a_\ell=Q_\Omega\ell+t_\Omega$ on all fixed bulk disks. We normalize
this fit on the central disk as in Section~\ref{sec:divoutline}.

To verify~\eqref{bulkfit}, we use the position estimate for the
projected zeros from Part~I~\cite[(1.13) and Corollary~1.4]{crystal},
\begin{equation}
 \delta^2\sum_{\zeta_\ell\in\pos}|\zeta_\ell-a_\ell|^2=o(1).
\end{equation}
Set $h(\zeta_\ell)=\zeta_\ell-a_\ell$ and extend $h$ affinely over
the Delaunay triangles of the projected zeros. This estimate gives
the bound on $h$ in~\eqref{bulkfit}, since the triangles have
bounded area and each vertex belongs to six triangles. On each
triangle, uniform regularity bounds $|B|=|\nabla h|$ by a constant
times the largest difference of $h$ along its edges. The sum of the
squares of these edge differences tends to zero
by~\cite[(1.12) and Corollary~1.4]{crystal}, giving both bounds on
$B$ in~\eqref{bulkfit}. In both arguments we use the estimates on a
slightly larger bulk disk to include all triangles meeting $\pos$.

To apply Proposition~\ref{th:interior}\,(ii) with $V_0=V$, it remains
to adjust the fit so that $\HH\to V$ in distributions. We first show
that $W_\delta=\HH-V$ tends to zero modulo an infinitesimal rigid motion.

\smallskip
\noindent\emph{Step 1. The displacement modulo rigid motions.}
Let $Y\in C_c^\infty(D;\R^2)$ be orthogonal to the infinitesimal
rigid motions, as in~\eqref{rigidorth}. By Proposition~\ref{prop:dual},
we can write
\begin{equation}
       Y=\nabla f-\Div\bigl(w_0\Et(J\nabla g)\bigr),
\end{equation}
where $f,g$ are smooth on $\overline D$ and $f=\nabla f=0$ on
$\partial D$. Extend $g$ smoothly to a neighborhood of $\overline D$.

Fix any sequence $\Omega_j\uparrow1$ and apply
Proposition~\ref{prop:traction} to the corresponding ground states
$\Psi_{\Omega_j}$. Along the resulting subsequence,
Corollary~\ref{th:tractionfree} gives $m(n)=0$ for almost every $n$.
Since $K_\triangle>0$, the shear integral in~\eqref{edgetraction}
tends to zero along this subsequence. If it did not tend to zero
for the full family, we could have chosen $\Omega_j$ so that the
absolute value of the integral stayed bounded away from zero. Hence
\begin{equation}\label{weak}
       \int_{D^*_\delta}w_0\Et W_\delta:\Et(J\nabla g)\dd x=o_g(1).
\end{equation}

For small $\delta$, the support of $Y$ lies in $D^*_\delta$.
Pairing the decomposition of $Y$ with $W_\delta$ and integrating
by parts produces a separate boundary term on the artificial circle
$\partial D^*_\delta$. Here $w_0=O(t_\delta^2)$, so
\begin{equation}
 \left|\int_D W_\delta\cdot Y\dd x\right|
 \le
 \left|\int_{D^*_\delta}W_\delta\cdot\nabla f\dd x\right|
 +\left|\int_{D^*_\delta}w_0\Et W_\delta:\Et(J\nabla g)\dd x\right|
 +C_g t_\delta^2\int_{\partial D^*_\delta}|W_\delta|\dd\sigma .
\end{equation}
In the second term we used that $\Et(J\nabla g)$ is symmetric and
trace-free, so only $\Et W_\delta$ contributes to its contraction
with $\nabla W_\delta$. The three terms tend to zero by
\eqref{pressure}, \eqref{weak} and~\eqref{boundaryW}, respectively.
Thus
\begin{equation}\label{weakF}
       \int_D W_\delta\cdot Y\dd x\longrightarrow0
       \quad\text{for every }Y\in C_c^\infty(D;\R^2)
       \text{ satisfying~\eqref{rigidorth}.}
\end{equation}

\smallskip
\noindent\emph{Step 2. Fixing the rigid motion.}
To pass from~\eqref{weakF} to arbitrary tests, we subtract a rigid
motion $c_\delta+\omega_\delta Jx$ from $W_\delta$. We determine the
mean translation and rotation using only a fixed central disk.
Choose a nonnegative radial function
$\chi\in C_c^\infty(B_{\sqrt s/2})$ with $\int_D\chi\dd x=1$ and set
\begin{equation}
       c_\delta=\int_D\chi W_\delta\dd x,\qquad
       \omega_\delta=
       \frac{\int_D\chi Jx\cdot W_\delta\dd x}
            {\int_D\chi|x|^2\dd x}.
\end{equation}
For an arbitrary $Y\in C_c^\infty(D;\R^2)$, define
\begin{equation}
 Y_0(x)=Y(x)-\chi(x)\int_D Y(y)\dd y
       -\chi(x)Jx\,
        \frac{\int_D Jy\cdot Y(y)\dd y}
             {\int_D\chi(y)|y|^2\dd y}.
\end{equation}
Since $\chi$ is radial, $\int_D\chi Jx\dd x=0$. The first subtraction
therefore removes the total force without changing the torque, and the
second removes the torque without changing the force. Thus $Y_0$
satisfies~\eqref{rigidorth}, and~\eqref{weakF} gives
\begin{equation}
 \int_D (W_\delta-c_\delta-\omega_\delta Jx)\cdot Y\dd x
 =\int_D W_\delta\cdot Y_0\dd x\longrightarrow0.
\end{equation}
Recalling that $W_\delta=\HH-V$, we obtain
\begin{equation}\label{distributionalV}
       \HH-c_\delta-\omega_\delta Jx\longrightarrow V
       \qquad\text{in }\mathcal D'(D).
\end{equation}

In~\eqref{distributionalV} we have subtracted a rigid motion from
$\HH$. To realize this subtraction by changing the reference sites,
we must verify the size condition in Lemma~\ref{lem:rigidadjust}.
For $K=B_{\sqrt s/2}$, a change of variables and the last bound
in~\eqref{bulkfit} give
\begin{equation}
 \delta\norm{\HH}_{L^2(K)}
 =\delta\norm{h}_{L^2(K/\delta)}=o(1).
\end{equation}
As $V$ is bounded on $K$, Cauchy--Schwarz gives
\begin{equation}
 |c_\delta|+|\omega_\delta|
 \le C_\chi\norm{W_\delta}_{L^2(K)}=o(\delta^{-1}).
\end{equation}

By Lemma~\ref{lem:rigidadjust}, replacing $a_\ell$ by
$\widetilde a_\ell=\exp(\delta^2\omega_\delta J)a_\ell+\delta c_\delta$
preserves~\eqref{bulkfit}. By~\eqref{distributionalV}, the new
interpolant satisfies
\begin{equation}\label{finalweak}
       \widetilde H_\delta
       =\HH-c_\delta-\omega_\delta Jx+o(1)
       \longrightarrow V\qquad\text{in }\mathcal D'(D).
\end{equation}
Since $\chi$ is independent of $\eta$, the same fit works on all bulk
disks. We now drop the tildes.

\smallskip
\noindent\emph{Step 3. Individual vortices and bonds.}
By~\eqref{bulkfit} and~\eqref{finalweak}, we can now apply
Proposition~\ref{th:interior}\,(ii) with $V_0=V$. We conclude that
\begin{equation}
 \norm{\HH-V}_{L^\infty(K)}
 +\norm{\nabla\HH-\nabla V}_{L^\infty(K)}\longrightarrow0
\end{equation}
on every fixed bulk disk $K\Subset D$. We use the first term
for~\eqref{goal} and the second for~\eqref{bondlaw}.
Fix $0<\eta'<1$ and choose $K$ with
$\overline B_{\eta'\sqrt s}\subset K\Subset D$. For small $\delta$,
every rescaled triangle incident to a vertex $\delta\zeta_\ell$ with
$\zeta_\ell\in D_{\eta',\delta}$ lies in $K$. The estimates below
are uniform over these vertices and their neighbors.

\Needspace{7\baselineskip}
\emph{Individual vortices.}
At each projected vertex, the definition of $\HH$ gives
\begin{equation}
 \frac{\zeta_\ell-a_\ell}{\delta}
 =\HH(\delta\zeta_\ell)=V(\delta\zeta_\ell)+o(1).
\end{equation}
In particular, $\zeta_\ell-a_\ell=O(\delta)$, so smoothness of $V$
gives $V(\delta\zeta_\ell)=V(\delta a_\ell)+O(\delta^2)$.
This proves~\eqref{goal} for the projected zeros.

\emph{Nearest-neighbor bonds.}
Let $T$ be either triangle of the rescaled triangulation with edge
$[\delta\zeta_\ell,\delta\zeta_{\ell'}]$.
Since $b_{\ell\ell'}=a_{\ell'}-a_\ell$ and $\HH$ is affine on $T$,
\begin{equation}\label{bondprojected}
 \frac{\zeta_{\ell'}-\zeta_\ell-b_{\ell\ell'}}{\delta^2}
 =\frac{\HH(\delta\zeta_{\ell'})-\HH(\delta\zeta_\ell)}{\delta}
 =\bigl(\nabla\HH\bigr)\big|_T\,(\zeta_{\ell'}-\zeta_\ell).
\end{equation}
The displacement estimate at the two endpoints gives
$\zeta_{\ell'}-\zeta_\ell=b_{\ell\ell'}+O(\delta)$. Every point of $T$
lies within $O(\delta)$ of $\delta a_\ell$, since $T$ has diameter
$O(\delta)$ and $|\delta\zeta_\ell-\delta a_\ell|=O(\delta^2)$.
Uniform convergence of the gradients and continuity of $\nabla V$
therefore give $\bigl(\nabla\HH\bigr)\big|_T=\nabla V(\delta a_\ell)+o(1)$.
Substituting both estimates into~\eqref{bondprojected} yields
\begin{equation}
 \frac{\zeta_{\ell'}-\zeta_\ell-b_{\ell\ell'}}{\delta^2}
 =\nabla V(\delta a_\ell)b_{\ell\ell'}+o(1).
\end{equation}

\emph{Passage to the physical vortices.}
By~(\ref{in:zeros}) in Section~\ref{sec:partI}, the pairing of
physical and projected zeros preserves Delaunay neighbors and oriented
faces. Give each physical zero $z_\ell$ the label of its projected
partner $\zeta_\ell$. These labels are compatible on nested
disks and satisfy the convention of Section~\ref{sec:crystal2elastic}.
The labels on one oriented face determine all the others, so any two
such labellings differ by a lattice translation and a rotation through
a multiple of $\pi/3$. Both are absorbed into the rigid fit.
On every fixed bulk disk the pairing satisfies
\begin{equation}\label{eq:uniform-pairing}
 \max_{z_\ell\in D_{\eta',\delta}} |z_\ell-\zeta_\ell|=o(\delta^2).
\end{equation}
Fix $0<\eta<\eta'$. Since bulk bonds have bounded length in cell
units, each bond starting in $\pos$ and its projected partner lie
in $D_{\eta',\delta}$ for small $\delta$. By~\eqref{eq:uniform-pairing},
the error at each endpoint is $o(\delta^2)$. Dividing by $\delta$
in~\eqref{goal} and by $\delta^2$ in~\eqref{bondlaw} gives errors
of $o(\delta)$ and $o(1)$, respectively. Both laws therefore hold
for the physical vortices in the same rigid fit.

\end{proof}

\medskip
\noindent\emph{Where exact minimization enters.}
We use two comparisons. The first, with a modulated triangular state,
gives the upper bound in Lemma~\ref{lem:upper} needed for the fitting
estimate at the scale of the surface energy. The second, with
perturbations near the edge, gives the variational inequality (H2)
of Theorem~\ref{th:halfplane}. Once we have identified the displacement
in distributions, the passage to individual vortices and bonds
requires only the stationarity and energy assumptions of
Proposition~\ref{th:interior}.

\section{The projected field and its behavior at the edge}\label{sec:fields}

This section collects the description of the field on the cell scale that
the rest of the paper uses. Section~\ref{sec:cell} sets up the cell
equation and the lowest Landau level, and Section~\ref{sec:partI} lists
the results of Part~I used below. Proposition~\ref{prop:higher}
identifies the leading higher-level correction.
Lemma~\ref{lem:multiplier} locates the edge to $o(1)$ in cell units, and
Proposition~\ref{prop:edge} bounds the field near the edge. The proofs are in Appendix~\ref{sec:fieldproofs}.

\subsection{The cell equation and the lowest Landau level}\label{sec:cell}

Write $z=z_1+iz_2$ and set
\begin{equation}\label{landau}
 L=(-i\nabla-\pi Jz)^2-2\pi,\qquad
 P(z,z')=\exp\left(-\tfrac\pi2(|z|^2+|z'|^2)+\pi z\bar z'\right).
\end{equation}
The subtraction of $2\pi$ normalizes the lowest Landau energy to zero, so
that the lowest Landau level is precisely $\ker L$. The function
$P(z,z')$ in~\eqref{landau} is the integral kernel of the orthogonal
projection $P:L^2(\R^2)\to\ker L$. We use the same projection on fields of
polynomial growth. As in Section~\ref{sec:edgeintro}, we call $e^{-\pi|z|^2/2}F(z)$ with $F$ entire a lowest-Landau-level
(LLL) field. The square-integrable members of this class form $\ker L$.
For a field of polynomial growth the Gaussian integral still reproduces
the field, as one sees by expanding $F$ in polar coordinates.

We decompose the rescaled field into its lowest-level and
higher-level parts, $p=Pu$, $w=u-p$ and $q=|p|^2$,
and denote the cubic nonlinearity by
$\bN(f)=|f|^2f$.
The projected field $p$ will carry the vortex geometry,
whereas $w$ will be perturbative at the scales considered below.

Following~\cite[(3.1)--(3.7)]{crystal}, we write $b=\bt$ and set
\begin{equation}\label{profilefin}
 \muTF=2\sqrt{\frac{b(1+\Omega)}{\pi}},\qquad
 \vtrap(z)=(1+\Omega)|\delta z|^2,\qquad
 a(z)=\rhoom(\delta z)
      =\frac{(\muTF-\vtrap(z))_+}{2b}.
\end{equation}
Here $\rhoom$ is the Thomas--Fermi density at rotation
speed $\Omega$, while $\rhotf$ defined in~\eqref{profile}
is its limiting profile as $\Omega\uparrow1$. In particular,
\begin{equation}
    \muTF=2s+O(\delta^4),\qquad
    \norm{\rhoom-\rhotf}_\infty=O(\delta^4).
\end{equation}
We also put $\vout=(\vtrap-\muTF)_+$ and, for
$f\in L^4(\R^2;\C)$, define
\begin{equation}\label{granddensity}
 \dry_a(f)=|f|^4-2ba|f|^2+ba^2,\qquad
 D_a(f)=\int_{\R^2}\dry_a(f)\ddz .
\end{equation}
Since $\vtrap-\mu_\Omega=\vout-2ba$, at mass $N=\delta^{-2}$ we may subtract the
Thomas--Fermi energy and write the minimization problem in terms of the
excess functional
\begin{align}
 \G(u)&=\delta^{-2}\av{u,Lu}+D_a(u)+\int\vout |u|^2
   \byeq{scales}{=}
   \frac{\Egp(\Psi)-2\Omega}{\eps\delta^2}-\frac{2\mu_\Omega N}{3},
   \label{G}\\
 0&\byeq{G}{=}
 \delta^{-2}Lu+(\vtrap-\lambda)u+2\bN(u).
 \label{EL}
\end{align}
The pairing is conjugate-linear in the first entry. The form domain
in~\eqref{G} includes the finite trap moment, and $\lambda$ denotes the
mass multiplier.

The profile $a$ vanishes on the circle $|z|=T$ below. We
measure the distance from this circle in cell units by
\begin{equation}\label{depth}
 T=\delta^{-1}\sqrt{\mu_\Omega/(1+\Omega)},\qquad
 \dep(z)=T-|z|,
 \qquad
 a(z)\byeq{profilefin}{\asymp}\delta\dep(z)
 \quad(\dep(z)>0).
\end{equation}
Since $\muTF/(1+\Omega)=s\,(2/(1+\Omega))^{1/2}$ and
$1-\Omega=O(\delta^4)$, we have $T=\sqrt s/\delta+O(\delta^3)$: the circle
$|z|=T$ is the boundary $\partial D$ in cell coordinates, up to
$O(\delta^3)$.
Here $\dep(z)$ denotes the signed distance from the
Thomas--Fermi boundary, positive inside the cloud,
and is distinguished from the lattice spacing $d$
defined in~\eqref{geometry}. Throughout the paper,
$A\asymp B$ means that $cB\le A\le CB$ for some
positive constants $c,C$ independent of $\delta$
and the spatial variables.

We next record the magnetic-translation structure of the lowest level.
For $h\in\R^2$, the covariant derivative in direction $h$ is $\CD_h=\partial_h-i\pi Jz\cdot h$.
On an LLL field $p$ it satisfies $\CD_{e_2}p=i\CD_{e_1}p$,
where $e_1,e_2$ are the coordinate vectors. For $h,h'\in\R^2$, write
$h\wedge h'=h_1h'_2-h_2h'_1$. The magnetic translations of Section~\ref{sec:edgeintro} satisfy
\begin{equation}\label{translations}
 \tau_h f(z)=\e^{-i\pi Jh\cdot z}f(z+h),\qquad
 \tau_h\tau_{h'}=\e^{i\pi h\wedge h'}\tau_{h+h'}.
\end{equation}
They commute with $L$, with $P$, and with $S=L^{-1}(1-P)$,
where the inverse is taken on the orthogonal complement of the lowest
level. 

By centered derivatives at $h\in\R^2$ we mean the ordinary
derivatives of $\tau_h f$ at the origin. Similarly, centered
estimates refer to estimates of $\tau_h f$ on a fixed disk
about the origin.

We use the Fourier convention
\begin{equation}
        \wh f(k)=\int e^{-2\pi ik\cdot z}f(z)\ddz,
        \qquad
        D_z=\frac{\nabla}{2\pi i}
\end{equation}
in Fourier multipliers. We denote the inverse Fourier transform by
$\check f=f^\vee=\mathcal F^{-1}f$.

Completing the square in~\eqref{landau} gives the
basic relation
\begin{equation}\label{pw}
 P e^{2\pi i k\cdot z}P
 \byeq{landau}{=}
 e^{-\pi|k|^2/2}B_kP,
 \qquad
 B_k=\tau_{Jk}.
\end{equation}
Thus Fourier modes of a multiplication operator become magnetic
translations after projection to the lowest level. This identity will be
used later in the stress calculation. For completeness, the kernel of the
left-hand side is obtained by integrating $P(z,\xi)P(\xi,z')e^{2\pi ik\cdot \xi}$
in $\xi$. Gaussian decay extends~\eqref{pw} to fields of polynomial growth.

\subsection{Inputs from Part I}\label{sec:partI}

The following results of Part~I are used repeatedly. They hold for
mass-one constrained stationary states with
$\Egp(\Psi_\Omega)-\min\Egp=o(1-\Omega)$~\cite[(1.8)]{crystal}, in
particular for ground states. Let $\trig$ be the orbit, under rotations,
magnetic translations and phases, of a unit mean-square triangular
LLL field, and fix $K\Subset D$.
\begin{itemize}
\item[(I1)]\inputlabel{I1}{in:crystal}
\emph{Single crystal}~\cite[Theorem~1.1, Corollary~1.4]{crystal}.
The zeros of $u$ and of $p$ in $K/\delta$ are simple of degree $+1$ and
are the vertices of Delaunay triangulations labelled by $\ltri$,
compatibly on nested disks. For one rigid fit
$a_\ell=Q_\Omega\ell+t_\Omega$, common to all $K$, the labelling map $Y$
satisfies $\norm{\nabla Y-Q_\Omega^{-1}}_{L^\infty(K/\delta)}\to0$.
The physical displacements satisfy
$\sum |(z_{\ell'}-a_{\ell'})-(z_\ell-a_\ell)|^2\to0$ over the bonds and
$\delta^2\sum|z_\ell-a_\ell|^2\to0$~\cite[(1.10)--(1.13)]{crystal}.
The same estimates hold for the projected zeros, with $\zeta_\ell$
in place of $z_\ell$.
\item[(I2)]\inputlabel{I2}{in:zeros}
\emph{Pairing of zeros}~\cite[Lemma~5.1, (5.1) and Section~5.3, Step~6]{crystal}.
The one-to-one pairing of the zeros $\zeta_\ell$ of $p$ and
$z_\ell$ of $u$ preserves neighbors and oriented faces. It covers all
zeros of either field in $K/\delta$. We have
$|z_\ell-\zeta_\ell|=o(\delta^2)$ uniformly over pairs with at least
one member in $K/\delta$.
Moreover $|p(z)|\ge c_K\min\{1,\dist(z,\Zs(p))\}$ on $K/\delta$.
\item[(I3)]\inputlabel{I3}{in:local}
\emph{Local crystallization}~\cite[Proposition~4.3, Lemma~3.2]{crystal}.
For every $\varrho>0$,
$\sup_{\delta z\in K}\inf_{\Phi\in\trig}\norm{\tau_zp-\sqrt{a(z)}\,\Phi}_{C^1(\overline B_\varrho)}\to0$.
Consequently, gauge-invariant products of centered derivatives of $p$,
integrated with factor $\delta^2$ against a fixed smooth weight, may be
replaced by their averages on the cell of $\sqrt\rhotf\,U$, where $U$ is
the unit triangular field, provided the cell average is independent of the orientation of $U$.
\item[(I4)]\inputlabel{I4}{in:fit}
\emph{Corrected fit}~\cite[Lemma~5.2, (5.5)--(5.9)]{crystal}.
The fitting error corrected for the slope of the envelope, $e$
in~\eqref{defe}, satisfies $\int_{K/\delta}e^2\to0$.
\item[(I5)]\inputlabel{I5}{in:weight}
\emph{Fourier weight}~\cite[Corollary~2.2, Lemma~2.4, Proposition~2.1]{crystal}.
With $G(k)=\e^{-\pi|k|^2}$ there are smooth radial $W\ge0$ and
$H=GW\in\mathcal S(\R^2)$ with $\wh H=2G-H$ and $W(0)=b$.
For densities $q=|f|^2$ with $f\in\ker L$, the LLL constraint
allows us to replace the constant weight $1$ in Plancherel's identity
by $W$, giving $\int q^2=\int W|\wh q|^2$.
The weight $W$ vanishes exactly, and quadratically, on the contact circles of Part~I.
They contain $\ltri^*\setminus\{0\}$, satisfy $(\Imt)|k|^2\in\Z$, and
the smallest has radius $d$.
Beyond its use in Part~I, the computer-assisted Gaussian
estimate of~\cite{gauss} enters only through these weights. We use
them in Section~\ref{sec:rate} for the fitting estimate and in
Appendix~\ref{sec:bloch} for the linearized equation.
\item[(I6)]\inputlabel{I6}{in:rigidity}
\emph{Fourier rigidity}~\cite[Theorem~2.5, Lemma~2.7]{crystal}.
Let $M(k)=\e^{2\pi i(\Imt)|k|^2}-1$. A nonzero LLL field $F$
with tempered density and $M\wh{|F|^2}=0$ lies in $\C\trig$. If
$\Phi_*\in\trig$ and $v$ is a polynomially bounded LLL field
such that $\dot q=2\Ree(\overline{\Phi_*}v)$ satisfies $M\wh{\dot q}=0$
and $\wh{\dot q}=0$ near the origin, then $v$ is tangent at $\Phi_*$ to
the orbit $\trig$.
\end{itemize}

\subsection{The higher-level correction}\label{sec:higher}

The vortex geometry is carried by $p$, and $w$ is perturbative. It is not
negligible, however. Locally $w$ is of order $\delta^2$, while the cloud
has area of order $\delta^{-2}$ in cell units, so terms linear in $w$ may
contribute at order one after integration. We therefore identify the
leading correction explicitly.

We now quantify the error made by replacing the full field $u$ with its
lowest-level projection $p$. By the estimates in~\cite[(3.9)--(3.10), (3.22)--(3.23)]{crystal},
\begin{equation}
 \norm p_\infty=O(1),\qquad
 \norm{\sqrt{\Vt}\,p}_2=O(\delta^{-1}),\qquad
 \norm{L^{1/2}w}_2=O(\delta),\qquad
 \norm w_j=O_j(\delta),
 \quad 2\le j<\infty .
\end{equation}
Pairing~\eqref{EL} with $u$ also shows that $\lambda$ is bounded.

The leading higher-level correction is obtained by inverting $L$ on the
orthogonal complement of the lowest level. Put
\begin{equation}\label{wdec}
 d_p=-2S\bN(p),\qquad
 v=p+\delta^2d_p,\qquad
 u=v+\xi .
\end{equation}
Note that $Pv=p,\ \xi=w-\delta^2d_p\perp\ker L$.

\begin{proposition}[Higher-level expansion]\label{prop:higher}
For every fixed order, the covariant derivatives of $p$ and $d_p$ have
sup norm $O(1)$ and $L^2$ norm $O(\delta^{-1})$, and
$\norm{\sqrt{\Vt}\,d_p}_2=O(\delta^{-1})$. The remainder $\xi$ satisfies
\begin{equation}\label{resid}
 \norm{\xi}_2+\norm{L^{1/2}\xi}_2=O(\delta^2),\qquad
 \norm{\sqrt{\Vt}\,\xi}_2=O(\delta),
\end{equation}
and $\norm{\xi}_j=O_j(\delta^2)$ for $2\le j<\infty$. On every bounded
macroscopic disk, including disks that meet the edge, and in every fixed
centered $C^j$ norm,
\begin{equation}\label{higher}
 w=\delta^2d_p+O_j(\delta^3),\qquad
 P((\vtrap-\lambda+2q)p)=O_j(\delta^2).
\end{equation}
\end{proposition}

The first estimate in~\eqref{higher} identifies the higher-level part to
the order at which it enters integrated quantities. The second says that
$p$ solves the projected equation up to $O(\delta^2)$. The proof is in
Appendix~\ref{sec:fieldproofs}.

Cell averages of expressions in $p$ and $d_p$ are computed
with~(\ref{in:local}). The form in which we use it, and the symmetries of
the triangular field behind the cancellations, are recorded in
Appendix~\ref{sec:cellavgs}.

\subsection{The multiplier and the location of the edge}

The edge potential varies by order $\delta$ across a single cell.
Consequently, boundedness of the mass multiplier is not enough to locate
the zero of $\vtrap-\lambda$ on the cell scale. For the edge blow-up below
we need a sharper estimate.

\begin{lemma}[Mass multiplier]\label{lem:multiplier}
For ground states, and for the stationary families of
Proposition~\ref{th:interior},
\begin{equation}\label{multiplier}
        \lambda-\mu_\Omega=o(\delta).
\end{equation}
\end{lemma}

The proof pairs~\eqref{EL} with $u$ and uses the bounds of Part~I on the
energy excess and on the low-frequency part of the density; it is in
Appendix~\ref{sec:fieldproofs}. By~\eqref{depth}, the finite-$\Omega$ Thomas--Fermi
radius is $T=\sqrt s/\delta+O(\delta^3)$. Estimate~\eqref{multiplier}
places the zero of $\vtrap-\lambda$ within $o(1)$ cell units of this
circle.
This is the precision
needed for the straight-edge limit. Proposition~\ref{prop:higher} also
holds for the stationary families of Proposition~\ref{th:interior}: like
Lemma~\ref{lem:multiplier}, it uses only the Euler--Lagrange equation and
the bounds of Part~I for near-minimizers.

\subsection{A pointwise bound near the edge}

By~\eqref{multiplier}, the Thomas--Fermi boundary and the
circle on which the effective potential $\vtrap-\lambda$
changes sign differ by $o(1)$ in cell coordinates, so we may use
the Thomas--Fermi boundary as the reference edge on the scale of
a single cell. Since the potential changes by order $\delta$
across a cell, balancing it against the quartic term suggests that the
field has size $\sqrt\delta$ near the edge. The next proposition makes this
precise; it is the bound behind the blow-up at the edge in
Sections~\ref{sec:edgeintro} and~\ref{sec:edgelaw}.

\begin{proposition}[Pointwise bound near the edge]
\label{prop:edge}
Let $\Psi_\Omega$ be a family of mass-one constrained stationary
states with $\Egp(\Psi_\Omega)-\min\Egp=o(1-\Omega)$ as $\Omega\uparrow1$.
Then for every fixed $A>\sqrt s$,
\begin{equation}\label{point}
 |p(z)|^2+|u(z)|^2
 \le C_A(\delta+|\mu_\Omega-\Vt(z)|),
 \qquad |\delta z|\le A.
\end{equation}
\end{proposition}
The proof is in Appendix~\ref{sec:fieldproofs}. It blows up at a maximum
of $q/(\delta+|\mu_\Omega-\Vt|)$, where the limit would be a nonzero
LLL field with $P(|U|^2U)=0$, which is impossible.

\section{The two bulk equations}\label{sec:transfer}

The displacement of the vortices in the bulk satisfies two equations. Its
divergence is fixed by the vortex count, in the exact form of a divisor
identity for the reference map (Proposition~\ref{prop:divisor}).
Stationarity provides the second equation, which expresses
the balance of shear stress. Testing the Euler--Lagrange
equation with magnetic translations gives an identity for the trace-free
microscopic stress (Proposition~\ref{prop:ward}), and averaging over the
deformed cells expresses that stress through the strain, with the shear
modulus $K_\triangle$ of the triangular lattice
(Proposition~\ref{prop:transfer}). In the bulk the angular part of the
density vanishes (Proposition~\ref{prop:angularbulk}).
For tests that reach the edge, these three results lead to
the shear equation with the boundary term in~\eqref{edgetraction}.
The proof is in Section~\ref{sec:tractionproof}.

This section states these results and explains how they fit together.
The proofs are given in Appendix~\ref{sec:bulkproofs}. They rest on two
local estimates on fitted triangles: periodic functions of the reference
coordinate average out on fitted faces (Lemma~\ref{lem:faces}), and the
projection nearly commutes with a slowly varying weight acting on the
residual of a nearly triangular field (Lemma~\ref{lem:comm}). The same two
lemmas are used again near the edge, in Sections~\ref{sec:middle}
and~\ref{sec:profiles}, and on mesoscopic patches in
Appendix~\ref{sec:meso}.

\subsection{The displacement field and the reference map}
\label{sec:geometry}

On the Delaunay triangulation of the zeros $\zeta_\ell$ of
$p$, let $h$ be the piecewise affine map with
$h(\zeta_\ell)=\zeta_\ell-a_\ell$.
Within the cell calculation, $y$ denotes the corresponding reference map.
Put
\begin{equation}\label{maps}
 y(z)=z-h(z),\qquad
 B=\nabla_z h,\qquad
 A=I-B,\qquad
 \HH(x)=\delta^{-1}h(x/\delta),\qquad
 B(z)=\delta^2\nabla_x\HH(\delta z).
\end{equation}
Thus $y$ sends each triangle of projected zeros affinely onto the
corresponding reference triangle, while $B$ is the displacement gradient
on that triangle. In particular,
\begin{equation}
        \HH(\delta\zeta_\ell)
        =
        \frac{\zeta_\ell-a_\ell}{\delta},
\end{equation}
as in Section~\ref{sec:freedom}. When composing a lattice
function $F$ centered at the origin with the reference map, we use
$F(y(z)-t_\Omega)$. All statements on a fixed compact subset of $D$
concern sufficiently small $\delta$.

We use
\begin{equation}
        (\nabla h)_{ij}=\partial_jh_i,\ 
        \Et h=\dev\sym\nabla h,\ 
        \sym C=\tfrac12(C+C^t),\ 
        \dev C=C-\tfrac12(\tr C)I,
        \ 
        \curl h=\partial_1h_2-\partial_2h_1 .
\end{equation}
Thus $\Et h$ denotes the trace-free strain. The trace and trace-free parts
of $B$ will enter the two displacement equations in different ways: the
divisor comparison detects the Jacobian of the reference map, while the
stress comparison below detects the shear.

For each local argument choose two concentric bulk disks with the closure
of the smaller one contained in the larger. The cell estimates below are
on the smaller disk divided by $\delta$, with a fixed margin in cell
units. Applying~(\ref{in:crystal}) to the projected
zeros on the larger disk gives
\begin{equation}\label{bounds}
 \norm{B}_\infty=o(1),\qquad
 \norm{B}_2=o(1),\qquad
 \delta\norm{h}_2=o(1).
\end{equation}
These are the bounds~\eqref{bulkfit} verified at the start of the
proof of Theorem~\ref{th:main}. The gradient bound and averaging
give $\delta h=o(1)$ uniformly on smaller disks. Thus all compactly
supported tests below are covered by complete faces.

In the bulk put
\begin{equation}
        r=\frac qa .
\end{equation}
Denote by $R(y)$ the triangular density of mean one with zeros at the
sites $a_\ell$. In this section $R$ without a subscript denotes this
periodic function. It is even about every site and invariant there under
rotations through $\pi/3$. Write $\cell{\cdot}$ for the mean over a
period parallelogram. We use $\cell{R^2}=b$.

\subsection{The divergence equation}\label{sec:divbulk}

The projected density and the reference density both satisfy logarithmic
divisor equations. Holomorphic factorization gives
$\Delta\log q=4\pi(\sum_\ell\delta_{\zeta_\ell}-1)$ locally, and the
analogous identity holds for $R$. Pull the second back by the reference
map and subtract. The point masses cancel at the matched vertices, and an
exact equation for the Jacobian of the reference map remains.

\begin{proposition}[Divisor identity]\label{prop:divisor}
Put $r=q/a$ and $l=\log R$, and let $A=I-B$ and $\adj A=(\det A)A^{-1}$.
On the region covered by the faces of projected zeros, in the sense of
distributions,
\begin{equation}\label{flux}
 F=\nabla_z\log r-\adj A\,\nabla l(y),\qquad
 \Div_zF=4\pi(\det A-1)-\Delta_z\log a .
\end{equation}
Moreover, with the errors $\epsilon_T$ of Lemma~\ref{lem:density}, which
satisfy $\sum_T\epsilon_T^2=o(1)$ and $|B|_T\le\epsilon_T$ on every fixed
bulk disk,
\begin{equation}\label{fluxone}
 \int_T|F|\le C\epsilon_T .
\end{equation}
\end{proposition}

Since $\det A-1=-\tr B+\det B$, and since in macroscopic variables
$\tr B=\delta^2\Div H_\delta$ and $-(4\pi)^{-1}\Delta\log\rhotf=\Div V$,
the identity says that $\Div H_\delta$ equals $\Div V$ up to the flux $F$
and the quadratic term $\det B$. Tested against a fixed smooth function,
it recovers the vortex count~\eqref{previous}. We use it without passing
to a limit, up to a mesoscopic distance from the edge, in the proof of
Proposition~\ref{prop:A}. The local bound~\eqref{fluxone} holds
across the vertices because the point masses have cancelled.

\subsection{The constitutive law}\label{sec:cellavg}

For a macroscopic test $f$ write $f_\delta(z)=f(\delta z)$.
The next proposition contains two averaging statements with different
roles. The scalar relation~\eqref{scalar} will later allow us to replace
$q^2$ by its local triangular average. The tensor relation~\eqref{tensor}
identifies the linear response of the microscopic trace-free density
stress to the lattice strain. Its coefficient $K_\triangle$ is the
effective shear coefficient of the triangular state.

The comparisons are in \emph{unnormalized} cell integrals. This precision
is essential because the bond displacement that we eventually seek is of
order $\delta^2$.

\begin{proposition}\label{prop:transfer}
For $f\in C_c^\infty(D)$ and any fixed symmetric trace-free
$2\times2$ matrix $E$,
\begin{align}
 \int f_\delta(q^2-2baq+ba^2)\dd z
 &=o(1),
 \label{scalar}\\
 \int f_\delta E:(\nabla q\otimes\nabla q)\dd z
 &=
 K_\triangle
 \int_D f\rhotf^2E:\Et\HH\dd x
 +b\int_DfE:(\nabla\rhotf\otimes\nabla\rhotf)\dd x
 +o(1),
 \label{tensor}\\
 K_\triangle
 &=
 4\pi^2
 \sum_{\gamma\in\Lambda_\triangle^*}
 \e^{-\pi|\gamma|^2}
 \left(\tfrac{\pi}{2}|\gamma|^4-|\gamma|^2\right)
 >0 .
 \label{K}
\end{align}
Test functions may vary with $\delta$ in a bounded smooth family on a
fixed bulk compact set.
\end{proposition}

The coefficient $K_\triangle$ is the shear modulus of the triangular
lattice in the following precise sense. For a trace-free symmetric matrix
$C$, let $q_\varepsilon$ be the density of the magnetic-periodic
lowest-Landau-level state with zero set $\exp(\varepsilon C)\ltri$,
normalized by $\cell{q_\varepsilon}=1$. Then
\begin{equation}\label{shearmodulus}
 \frac{\dd}{\dd\varepsilon}\Big|_{\varepsilon=0}
 \cell{E:(\nabla q_\varepsilon\otimes\nabla q_\varepsilon)}
 =K_\triangle\,(C:E),
\end{equation}
where the mean is over a period cell of the sheared lattice.
Thus~\eqref{tensor} identifies the response of the trace-free stress
to the local strain after averaging against smooth macroscopic tests.
The coefficient is the same as for a uniformly sheared triangular
lattice, even at the precision of unnormalized cell integrals.
The local fitting errors are much larger
than the strain on a single cell, and their linear contributions cancel
only after averaging, because the divisor identity ties the logarithmic
density error to the strain (Appendix~\ref{sec:cellproof}).

\begin{remark}[The physical shear modulus]\label{rem:c66}
For a lattice $\Lambda$ of covolume one, let $\Phi_\Lambda$ be its
magnetic-periodic lowest-Landau-level state with
$\cell{|\Phi_\Lambda|^2}=1$ and let
$\beta(\Lambda)=\cell{|\Phi_\Lambda|^4}/\cell{|\Phi_\Lambda|^2}^2$ be its
Abrikosov parameter. The Fourier coefficients of $|\Phi_\Lambda|^2$ have
modulus $\e^{-\pi|\gamma|^2/2}$ on $\Lambda^*$
(Appendix~\ref{sec:cellproof}), so by Parseval
$\beta(\Lambda)=\sum_{\gamma\in\Lambda^*}\e^{-\pi|\gamma|^2}$; in
particular $\beta(\ltri)=b$. Differentiating twice along
$\exp(\varepsilon C)\ltri$, for trace-free symmetric $C$, and comparing
with the sum in the proof of~\eqref{shearmodulus}, both sides of
\begin{equation}\label{Kbeta}
 K_\triangle\,(C:C)
 =2\pi\,\frac{\dd^2}{\dd\varepsilon^2}\Big|_{\varepsilon=0}
 \beta\big(\exp(\varepsilon C)\ltri\big)
\end{equation}
equal
$8\pi^2\sum_{\gamma\in\ltri^*}\e^{-\pi|\gamma|^2}
\big(\pi(\gamma\cdot C\gamma)^2-|C\gamma|^2\big)$. Thus $K_\triangle$ is
$2\pi$ times the shear Hessian of the Abrikosov parameter.

In physical units the interaction energy per unit area of a
lowest-Landau-level condensate of mean density $n$ and coupling $g$ is
$\tfrac g2\beta n^2$. A simple shear by a small angle $\theta$ has
$\dev\sym\nabla u=\theta C_0$ with $C_0:C_0=\tfrac12$, so by~\eqref{Kbeta}
the quadratic energy cost per unit area is
$C_2\theta^2=\tfrac12c_{66}\theta^2$, with
\begin{equation}\label{C2}
 C_2=\frac{K_\triangle}{16\pi}\,g n^2\approx 0.1191\,g n^2,
 \qquad c_{66}=2C_2 .
\end{equation}
This is the classical shear modulus of the Abrikosov lattice near
$H_{c2}$~\cite{labusch,brandt69,brandt95}, which was identified as the
shear modulus of rapidly rotating condensates in the lowest Landau
level~\cite{sonin,kwc}. Proposition~\ref{prop:transfer} derives it from
the Gross--Pitaevskii energy, as the coefficient of the stress--strain
relation of the ground state itself rather than of a uniformly sheared
lattice.
\end{remark}

\subsection{Stationarity: the stress identity}\label{sec:full}

The magnetic translations commute with the kinetic operator. Testing the
Euler--Lagrange equation with a superposition of magnetic translations of
length $O(\delta)$ therefore produces an exact identity. Expanding it to
second order in $\delta$, the trap contributes the angular moment of the
density and the quartic term contributes the trace-free microscopic
stress. Fourier superposition in the translation direction gives an
identity for the displacement field $J\nabla g$ of every test function $g$:
the stress paired with the strain of $J\nabla g$ is balanced by the torque
that the trap exerts on the density.

Set
\begin{equation}
        T_p=\dev(\nabla q\otimes\nabla q),
        \qquad
        \partial_\theta g=Jx\cdot\nabla g.
\end{equation}

\begin{proposition}\label{prop:ward}
For every $g\in C_c^\infty(\R^2)$,
\begin{equation}\label{physicalstress}
 \int T_p:[\Et(J\nabla g)]_\delta\dd z
 =
 4\pi (1+\Omega)
 \int q\,(\partial_\theta g)_\delta\dd z
 +o(1).
\end{equation}
\end{proposition}

The identity holds on the whole plane, with no restriction on the support
of $g$. Its right-hand side involves only the angular part of the density,
since $\partial_\theta g$ has zero mean on every centered circle. In the
bulk this angular part vanishes at the relevant precision.

\begin{proposition}[Angular cancellation in the bulk]\label{prop:angularbulk}
For every $F\in C_c^\infty(D)$ whose mean on every centered circle is zero,
\begin{equation}\label{angularbulk}
        \int F_\delta q\dd z=o(1).
\end{equation}
\end{proposition}

The proof uses the projected Euler--Lagrange equation and
Lemma~\ref{lem:comm}. It divides by $\mu_\Omega-\lambda+2ba$, which loses
uniformity at the edge. This is why the angular part of the density near
the edge has to be analysed separately, in
Sections~\ref{sec:middle}--\ref{sec:profiles}.

\section{A fitting estimate at the scale of the surface energy}
\label{sec:rate}

The bulk crystallization theorem of Part~I gives convergence to the
triangular orbit on every fixed compact subset of the Thomas--Fermi
region, but it does not provide a quantitative rate as the edge is
approached. Such a rate is needed here. A strip of bounded cell width
along the edge contains $O(\delta^{-1})$ cells, while the density there is
only $O(\delta)$ by~\eqref{point}. Its total quartic energy is therefore
of order $\delta$. An error that is merely $o(1)$ in the full-plane
comparison could be much larger than the entire edge contribution and
would be useless for the boundary analysis.

The purpose of this section is to sharpen the triangular fitting estimate
to this surface-energy scale. We measure, at each point sufficiently far
inside the edge, the distance between the projected field and the orbit of
unit triangular LLL fields after removing not only the local amplitude
$\sqrt{a(z)}$ but also its first spatial variation.

Recall the orbit $\trig$ of Section~\ref{sec:partI}. Fix a sufficiently large
window radius $l$ (say $40$). On $\dep>\dep_0$, for fixed sufficiently
large $\dep_0$, put
\begin{equation}\label{defe}
 e(z)=\min_{\Phi\in\trig}
 \left\|a(z)^{-1/2}(1-\beta_z t)\tau_zp(t)-\Phi(t)\right\|_
 {C^0(\overline B_l)},
 \qquad
 \beta_z=\partial_z a(z)/a(z),\qquad
 \partial_z=(\partial_1-i\partial_2)/2 .
\end{equation}
Here $t$ is complex notation for a real two-vector. In particular, $2\Ree(\beta_z t)=\nabla\log a(z)\cdot t$.
The factor $1-\beta_z t$ removes the first-order variation of the slowly
varying envelope. Since $|\beta_z|\le C/\dep(z)$, on the
window $1-\beta_zt=(1+\beta_zt)^{-1}+O(\dep^{-2})$. We use the two forms
interchangeably;~\eqref{jet} uses the second. On fixed bulk disks this is the corrected
fit of~(\ref{in:fit}). Here its window may approach the edge
to within a fixed number of cells. Define
\begin{equation}
        E=\int_{\dep>\dep_0}a^2e^2.
\end{equation}
The weight $a^2$ is the natural local scale of the quartic energy.

The main result of the section is a quantitative crystallization estimate
at exactly the scale at which the edge contributes to the energy.

\begin{proposition}[Weighted fit up to the edge]\label{prop:rate}
For fixed sufficiently large $\dep_0$ and all sufficiently small $\delta$,
\begin{equation}\label{rate}
 E+\int(\Vt-\mu_\Omega)_+q\le C\delta.
\end{equation}
\end{proposition}

The pointwise bound~\eqref{point} gives
\begin{equation}
        q(z+t)\le C\delta(\dep(z)+1+|t|)
        \qquad (\dep(z)\ge0)
\end{equation}
by enlargement to a fixed macroscopic disk and the global bound on $p$.
Thus $e$ is uniformly bounded.

Proposition~\ref{prop:rate} is the common input of
Sections~\ref{sec:middle} and~\ref{sec:profiles}.

The proof has three ingredients. First, a modulated triangular trial field
gives an upper bound at order $\delta$, including the energy gained by
relaxing the higher Landau levels. Second, the quartic energy is written
in Fourier variables and completed into positive squares, both near zero
frequency and near every contact circle selected by the triangular
reciprocal lattice. The first-order variation of the slowly varying
envelope produces error terms, but their leading cell averages cancel the
gradient correction arising from the low-frequency square. Finally, the
remaining positive squares are converted into control of the local
fitting error $e$ by a contradiction argument using the compactness and
linearized rigidity results of Part~I.
These are Lemma~\ref{lem:upper}, Proposition~\ref{prop:fourier}
and the argument of Section~\ref{sec:absorb}. The proofs are in
Appendix~\ref{sec:rateproofs}.

\subsection{The enlarged fitting error}

The projection and resolvent kernels sample neighboring windows. To
estimate their tails together with the error at the central window, set
\begin{equation}\label{enlarge}
 e^\sharp(z)=\dep(z)^{-2}+
 \sum_{j\in\zz^2}(1+|j|)^{-12}e(z+j),\qquad \dep(z)>2\dep_0,
\end{equation}
where we set $e=1$ outside its domain in this sum. Increase the power in this
definition if needed. Translation of the weights and Cauchy--Schwarz give
\begin{equation}\label{errors}
 \int_{\dep>2\dep_0} a^2(e^\sharp)^2
 \byeq{enlarge}{\le} C(E+\delta),\qquad
 \int_{\dep>2\dep_0}a^2 \dep^{-2} e^\sharp
 \le C\sqrt{\delta(E+\delta)}.
\end{equation}
Indeed, the part lost in a translate by $j$ has weight at most
$C\delta(1+|j|)^3$ after integration, and
\begin{equation}
        \int a^2\dep^{-4}\le C\delta
\end{equation}
on this region. The first-jet approximation of the field on windows and the
averaging of slowly varying coefficients, used below, are proved in
Appendix~\ref{sec:localest}.

\subsection{Upper bound at the surface-energy scale}\label{sec:upper}

\begin{lemma}[Upper bound]\label{lem:upper}
\begin{equation}\label{upper}
 D_a(p)+\int(\Vt-\mu_\Omega)_+q\le C\delta(1+\sqrt E).
\end{equation}
\end{lemma}

The trial state is the modulated triangular field
$p_0=P(\sqrt a\,\utri)$, normalized to mass $N$ and corrected by its
leading higher-level part, $u_0=p_0-2\delta^2S\bN(p_0)$. Part~I gives
$D_a(p_0)$ and its exterior mass at order $\delta$. Comparing
$\G(u)\le\G(u_0)$ leaves the difference of the higher-level relaxation
energies of $u$ and $u_0$. Both have the same triangular cell mean, which
cancels, up to an error controlled by the fitting error. The proof is in
Appendix~\ref{sec:rateproofs}.

\subsection{Fourier constraints}\label{sec:squares}

The lower bound is most naturally expressed in Fourier variables. The
quartic multiplier is nonnegative and positive at the origin.
It vanishes on the contact circles, which contain all nonzero points
of the triangular reciprocal lattice. Thus small quartic excess does not force all Fourier
mass into a neighborhood of zero. We must complete squares simultaneously
near zero and near every contact circle.

Use $G(k)=\exp(-\pi|k|^2)$.
Take the weights $W$ and $H=GW\ge0$ of~(\ref{in:weight}). Then
\begin{equation}\label{quartfour}
 H\in\mathcal S(\R^2),\qquad
 W(0)=b,\qquad
 \int q^2
 \estby{(\ref{in:weight})}{=}
 \int W|\wh q|^2 .
\end{equation}
The radii of the contact circles are called contact radii; the least
is $d$, in the notation of~\eqref{geometry}.

Let $v=\nabla\log a$ for $\dep>2\dep_0$, smoothly cut to zero for
$\dep<\dep_0$. For every smooth compactly supported frequency test $m$
vanishing on the contact circles set
\begin{equation}\label{test}
 R_m(z)=
 m(D_z)q(z)
 +\frac{i}{2\pi}
 v(z)\cdot(\nabla m)(D_z)q(z)
 -m(0)a(z).
\end{equation}
The Fourier transform of a triangular density is supported on the
reciprocal lattice, that is, at the origin and on the contact circles.
Hence $R_m$ vanishes, to first order in the slowly varying envelope, when
$q$ is the density of a modulated triangular field.

\begin{proposition}[Fourier constraints]\label{prop:fourier}
For every such $m$,
\begin{equation}\label{fourierbound}
 \int_{\dep>3\dep_0}|R_m|^2\le C_m\big(\delta+\sqrt{\delta E}\big).
\end{equation}
\end{proposition}

The proof, in Appendix~\ref{sec:rateproofs}, completes squares in Fourier
variables. Near zero, a low-frequency square compares the low-frequency
part of $q$ with $a$, and leaves a gradient term proportional
to $\int|\nabla a|^2$. Near each contact circle, a square is built from
the frequency-localized fields and corrected to first order by the
envelope gradient $v$. The correction produces two error terms that are
not negligible separately. Their leading triangular cell averages cancel
the gradient term exactly, by the cancellation of shell curvatures in
Part~I~\cite[Lemma~4.2]{crystal}. Together with Lemma~\ref{lem:upper},
this leaves a sum of positive squares of size $O(\delta+\sqrt{\delta E})$,
and these squares control every $R_m$.

\subsection{Absorption of the fitting error}\label{sec:absorb}

Proposition~\ref{prop:fourier} bounds the filtered residuals in terms of
$E$ itself. Suppose that $E/\delta\to\infty$ along a subsequence. Then
$\delta+\sqrt{\delta E}=o(E)$, so \eqref{fourierbound} gives
$\|R_m\|_{L^2(\dep>3\dep_0)}^2=o(E)$ for each fixed $m$.
Sampling centers with density proportional to $a^2e^2$, we find
windows on which $R_m=o(ae)$ for all tests in a countable dense family,
while $\dep^{-2}=o(e)$. Along a subsequence the corrected fields
converge locally to a field $\Phi$. The tests give
$M\widehat{|\Phi|^2}=0$ and $\widehat{|\Phi|^2}|_{B_d}=\delta_0$.
By~(\ref{in:rigidity}) the first identity gives a multiple of a
triangular field. The second fixes its mean square at one,
so $e\to0$. Dividing the difference from the closest triangular field by
$e$, the linearized rigidity in~(\ref{in:rigidity}) makes the limit
tangent to the orbit, which contradicts the minimality of the fit
in~\eqref{defe}. Hence $E=O(\delta)$, and Lemma~\ref{lem:upper}
gives~\eqref{rate}. The details are in Appendix~\ref{sec:rateproofs}.

\section{Strain and stress up to mesoscopic depth}
\label{sec:middle}

This section gives the estimates behind Proposition~\ref{prop:A}. It also extends the stress
relation of Proposition~\ref{prop:transfer} to $D^*_\delta$
(Proposition~\ref{prop:middle}), which gives the left-hand side
of~\eqref{edgetraction}. Both rest on Proposition~\ref{prop:rate} and on
a scalar estimate on fitted triangles (Lemma~\ref{lem:box}). The
divergence equation then follows from the divisor identity,
Proposition~\ref{prop:divisor}. The proofs are in Appendix~\ref{sec:mesoproofs}.

We work on bands of depth comparable with $R$. Their area is of
order $R/\delta$, so we keep the cell integrals unnormalized.
Proposition~\ref{prop:rate} controls the sum of the weighted fitting
errors over these bands.

\subsection{A scalar estimate on fitted triangles}\label{sec:scalarfaces}

Consider a band of depth comparable with $R\gg1$, where
$a\asymp A_R=\delta R$. On a fixed enlargement of the band we have
$q\le C A_R$ and $|\nabla^ja|\le C_j A_R R^{-j}$ for $j\le3$.
The proof below also applies to a straight edge, with $A_R=R$ and
$a$ linear in the depth. Let $\chi$ be supported in the band or in a
portion of tangential length at least $R$, with
$|\nabla^j\chi|\le C_jR^{-j}$ for $0\le j\le3$. Denote by $S_0$
the area of a fixed enlargement of the supporting region, still at
comparable depth, and put $\mathcal E=\int_{\rm enlarged}e^2$,
where $e$ is now the corrected fitting error~\eqref{defe}. 
\begin{lemma}[Scalar estimate on fitted triangles]\label{lem:box}
In the setting just described,
\begin{equation}\label{box}
 \left|\int\chi\,\dry_a(p)\right|
 \le C A_R^2\left(\mathcal E+
             R^{-1}\sqrt{S_0\mathcal E}+S_0/R^3\right).
\end{equation}
\end{lemma}

The proof removes the poorly fitted cells and applies the averaging
Lemma~\ref{lem:faces} on the remaining faces; it is in
Appendix~\ref{sec:mesoproofs}.

\subsection{Stress transfer to mesoscopic depth}\label{sec:stresstransfer}

We now extend the tensor relation of
Proposition~\ref{prop:transfer} toward the edge. Here we
do not need to reach the last few rows of cells. It is enough
to enter the disk $D^*_\delta$ of Section~\ref{sec:structure}, whose
distance to the edge is $2t_\delta\to0$ macroscopically and
$2\dep_\delta\to\infty$ in cell units. As in
Section~\ref{sec:structure}, $h$ is the piecewise affine displacement on
the triangulation of projected zeros, $B=\nabla h$ and
$\HH(x)=h(x/\delta)/\delta$.

\begin{proposition}[Strain and stress up to mesoscopic depth]\label{prop:middle}
The triangulation of projected zeros, and with it $h$, extends to
$\{\dep>\dep_\delta/2\}$. Choose the reference rotation on the central half
disk and fix the translation so that $h$ has zero mean there. This fit
still satisfies~\eqref{bounds}, and
\begin{equation}\label{weightedB}
 \int_{\dep>\dep_\delta}a^2|B|^2\le C\delta(1+|\log\delta|).
\end{equation}
For every fixed smooth compactly supported symmetric trace-free tensor
$F$ on the macroscopic plane,
\begin{equation}\label{stress}
 \int T_p:F(\delta z)\dd z
 =
 \int_{D^*_\delta}
 \left(
   K_\triangle\rhotf^2\Et H_\delta
   +b\nabla\rhotf\otimes\nabla\rhotf
 \right):F\dd x
 +o(1),
\end{equation}
where $K_\triangle>0$ is given by~\eqref{K}.
\end{proposition}

The proof, in Appendix~\ref{sec:mesoproofs}, develops the triangulation up
to depth $\dep_\delta/2$, sums the face estimates over dyadic bands, and
treats the intermediate bands with the averaging rule following~\eqref{jet}.

Thus only the density term in~\eqref{physicalstress} can retain
a contribution from the last rows of cells. Section~\ref{sec:profiles}
identifies it by blowing up along the circular edge.

\section{The edge excess mass and the shear equation}\label{sec:profiles}

This section proves Proposition~\ref{prop:traction} and verifies, for the
edge Young measures, the hypotheses of Theorem~\ref{th:halfplane}.
By~\eqref{stress}, only the density term in~\eqref{physicalstress} can
retain a contribution from near the edge, and
Proposition~\ref{prop:massstrip} confines it to the last rows of cells.
Section~\ref{sec:edgelaw} constructs the edge Young measures,
Section~\ref{sec:orientation} identifies the lattice orientation far
inside, Section~\ref{sec:excess} defines the edge excess mass, and
Sections~\ref{sec:halfplane}--\ref{sec:tractionproof} prove the edge charge
formula and Proposition~\ref{prop:traction}. The proofs of
Proposition~\ref{prop:massstrip}, Lemma~\ref{lem:orientation},
Lemma~\ref{lem:flatband} and Proposition~\ref{prop:excess} are in
Appendix~\ref{sec:edgeproofs}.

\subsection{Angular mass up to an edge strip}\label{sec:massstrip}

For the edge strip use the two-sided cutoff
$\chi_R^\pm(t)=\chi_R(t)\chi_R(-t)$, with $\chi_R$ as
in~\eqref{eq:edge-mass-cutoff}. It equals one for $|t|\le R$ and
vanishes for $|t|\ge2R$, with $|(\chi_R^\pm)^{(j)}|\le C_j R^{-j}$.

\begin{proposition}[Angular mass away from the edge strip]\label{prop:massstrip}
For every $F\in C_c^\infty(\R^2)$ whose mean vanishes on every centered
circle, and every $R\ge1$,
\begin{equation}\label{massstrip}
 \limsup_{\delta\downarrow0}
 \left|
   \int
   (1-\chi_R^\pm(\dep))
   F(\delta z)q(z)\dd z
 \right|
 \le
 C_F\,R^{-1/2}.
\end{equation}
\end{proposition}

Thus all possible failure of the angular cancellation has been confined
to the last $O(R)$ rows of cells.  The rest of this section
identifies the limiting contribution of this remaining edge strip, and exact
minimality will eventually force it to vanish.

\subsection{Edge Young measures and their invariance}\label{sec:edgelaw}

By Proposition~\ref{prop:massstrip}, it remains to determine
the contribution of the last rows of cells. This requires the weak
limit on the circle of nonlinear functions of the edge profile, such
as the excess mass in a band of depths. As explained in
Section~\ref{sec:edgeintro}, the position of the lattice relative to
the edge can vary on the angular scale $\delta$. We therefore pass
to the Young measure generated by the profiles.
After recentering at a boundary point and
rescaling the amplitude by $\delta^{-1/2}$, the circular edge becomes a
straight line and the Thomas--Fermi profile becomes linear in the inward
normal coordinate.

For a unit vector $n$, the outward normal at $\sqrt s\,n$,
consider the recentered field $\delta^{-1/2}\tau_{Tn}p$, taken modulo
multiplication by a constant phase.
Use coordinates $(t,y)$ in the positively oriented orthonormal frame $-n,\,-Jn$,
where $t$ is the inward normal coordinate and $y$ the tangential
coordinate. By~\eqref{depth}, $|Tn-h_n|=O(\delta^3)$,
where $h_n=\sqrt s\,n/\delta$ is the center used in
Section~\ref{sec:edgeintro}. The translation law~\eqref{translations}
therefore relates the two profiles by a magnetic translation of size
$O(\delta^3)$ modulo a constant phase. The local bounds in~\eqref{point}
and the Cauchy estimates make this shift negligible in every local
$C^j$ norm, uniformly in $n$. Both choices of center thus give the
same limiting Young measure. In the remainder
of the flat-edge argument, vectors and complex numbers are understood
in this frame.
Write $U$ for a limiting edge profile and set
\begin{equation}
        q_e=|U|^2,
        \qquad
        \lambda_0=\frac{2\sqrt s}{b},
        \qquad
        a_e(t)=\lambda_0 t,
\end{equation}
where $a_e$ is understood as a signed linear function. Recall the edge density $D_t$ of Section~\ref{sec:edgeintro}, and define the corresponding residual $R_t$:
\begin{equation}\label{flatD}
 D_t(F)=|F|^4-2b\lambda_0 t |F|^2+b\lambda_0^2(t_+)^2,
 \qquad
 R_t(F)=(|F|^2-b\lambda_0 t)F .
\end{equation}

\noindent
In~\eqref{G} we have already subtracted the value $\muTF$ of the
trapping potential at the edge. At fixed mass this subtraction changes
the energy by a constant. For $z=Tn-tn-yJn$, equations~\eqref{profilefin}
and~\eqref{depth} give
\begin{equation*}
 \tag{\theequation a}\label{eq:edge-potential}
 \frac{\vtrap(z)-\muTF}{\delta}
 =-2\sqrt{\muTF(1+\Omega)}\,t+(1+\Omega)\delta(t^2+y^2)
 \longrightarrow -2b\lambda_0t .
\end{equation*}
Hence $a(z)/\delta\to\lambda_0t_+$. Substituting the field value
$\sqrt\delta\,F$ into the scalar energy density in~\eqref{G} and
using $\vout-2ba=\vtrap-\muTF$, we obtain
\begin{equation*}
 \tag{\theequation b}\label{eq:edge-energy-limit}
 \frac{\dry_{a(z)}(\sqrt\delta\,F)+\delta\,\vout(z)|F|^2}{\delta^2}
 =|F|^4+\frac{\vtrap(z)-\muTF}{\delta}|F|^2
       +b\left(\frac{a(z)}{\delta}\right)^2
 \longrightarrow D_t(F).
\end{equation*}
For $t<0$ the term $-2b\lambda_0t|F|^2$ comes entirely from
$\vout$. Since $\partial_{\bar F}D_t(F)=2R_t(F)$, the equation
for stationarity under LLL perturbations is $P R_t(U)=0$.

\medskip
\noindent\emph{From local to enlarged fitting errors.}
Write $\epsilon(t,y)=\epsilon_U(t,y)$ for the local fitting error
in~\eqref{eq:edge-fit}. This is precisely~\eqref{defe} with $U$ in
place of $p$ and $a_e(t)=\lambda_0t$ in place of $a$, so that
$\beta=1/(2t)$. The LLL projection also samples neighboring windows.
As in~\eqref{enlarge}, we therefore set
\begin{equation*}
 \tag{\theequation c}\label{eq:edge-sharp}
 \epsilon^\sharp(t,y)=t^{-2}+
 \sum_{j=(j_1,j_2)\in\zz^2}(1+|j|)^{-12}
 \epsilon(t+j_1,y+j_2),\qquad t>\dep_0 ,
\end{equation*}
where $\dep_0>1$ is the fixed depth used in~\eqref{defe}. In this
sum alone we set $\epsilon(r,y)=1$ for $r\le\dep_0$.

For any tangentially invariant probability measure $\nu$ satisfying
(H1), either error gives the same condition in (H3). Indeed, by (H1)
the local error is uniformly bounded on compact intervals of positive
depth, so we may take $t_0=\dep_0$. The term $j=0$ gives
$\epsilon\le\epsilon^\sharp$ there. Conversely,
\begin{equation*}
 \tag{\theequation d}\label{eq:edge-sharp-bound}
 \nu\Big(\int_{\dep_0}^\infty t^2\epsilon^\sharp(t,0)^2\dd t\Big)
 \le C\left(1+
 \nu\Big(\int_{\dep_0}^\infty t^2\epsilon(t,0)^2\dd t\Big)\right).
\end{equation*}
To see this, apply Cauchy--Schwarz to the sum in~\eqref{eq:edge-sharp}
with weights $(1+|j|)^{-12}$. For each $j$, put $r=t+j_1$.
On $r>\dep_0$ we have $t^2\le(1+|j|)^2r^2$, and tangential
invariance gives $\nu(\epsilon(r,j_2)^2)=\nu(\epsilon(r,0)^2)$.
On $r\le\dep_0$ the extension contributes at most
$\int_{\dep_0}^{\dep_0+|j_1|}t^2\dd t\le C(1+|j|)^3$.
Both bounds are summable with the above weights, and the term
$t^{-2}$ contributes only $\int_{\dep_0}^\infty t^{-2}\dd t$.

\begin{proposition}[Edge Young measures]\label{prop:edgelaw}
Let $\Omega_j\uparrow1$ and choose a mass-one ground state
$\Psi_{\Omega_j}$ for each $j$. Writing $\delta=\delta(\Omega_j)$,
we can pass to a subsequence along which the fitted rotations
$Q_{\Omega_j}$ converge to some $Q\in SO(2)$ and the maps
$n\mapsto\delta^{-1/2}\tau_{Tn}p$ generate a Young measure
$(\nu_n)_{n\in\mathbb S^1}$ on LLL fields modulo phase, for local
smooth convergence. That is, for every bounded function $G$ of the field,
continuous for local smooth convergence modulo phase, and every
$\vartheta\in L^1(\mathbb S^1)$,
\begin{equation}\label{young}
 \int_{\mathbb S^1}\vartheta(n)\,
 G\big(\delta^{-1/2}\tau_{Tn}p\big)\dd\sigma(n)
 \longrightarrow
 \int_{\mathbb S^1}\vartheta(n)\,\nu_n(G)\dd\sigma(n),
 \qquad
 \nu_n(G)=\int G(U)\dd\nu_n(U).
\end{equation}
Along every such subsequence, for almost every $n$ the measure
$\nu_n$ is invariant under tangential magnetic translations and
has the following properties.
\begin{enumerate}
\item[(i)] $\nu_n$-almost every field $U$ satisfies $|U(t,y)|^2\le C(1+|t|)$,
with $C$ independent of $U$ and $n$;
\item[(ii)] $\nu_n$-almost every field $U$ satisfies, for every Schwartz
LLL perturbation $\varphi$, also when $\varphi$ is chosen
measurably as a function of $U$,
\begin{equation}\label{minimal}
 \int_{\R^2}
 \big[D_t(U+\varphi)-D_t(U)\big]
 \ge0,
 \qquad
 P R_t(U)=0 ;
\end{equation}
\item[(iii)] on $\nu_n$-average, the fitting error is square integrable
with weight $t^2$, and the exterior density has a finite first moment:
\begin{equation}\label{tail}
 \nu_n\Big(\int_{\dep_0}^\infty
 t^2\epsilon(t,0)^2\dd t\Big)
 +
 \nu_n\Big(\int_{-\infty}^0
 |t|q_e(t,0)\dd t\Big)
 <\infty ;
\end{equation}
the same holds with $\epsilon^\sharp$ in place of $\epsilon$, at every
tangential location, and the left-hand side of~\eqref{tail} is integrable
in $n$.
\end{enumerate}
Here, for a quantity $Z$ computed from the field,
$\nu_n(Z)=\int Z(U)\dd\nu_n(U)$ whenever $Z\ge0$ or the integral of $|Z|$
is finite.
\end{proposition}

\begin{proof}
By compactness of $SO(2)$ we first pass to a subsequence
on which $Q_{\Omega_j}\to Q$.
By Proposition~\ref{prop:edge}, the growth bound and the centered Cauchy
estimates place the recentered fields in a common compact set for local smooth
convergence modulo phase. A countable exhaustion by disks metrizes the
local smooth topology, and quotienting by the compact circle of phases
preserves metrizability. The fundamental theorem of Young
measures~\cite{ball} holds for maps into a compact metric space, with the
same proof: the measures $\dd\sigma(n)\otimes\delta_U$, with $U$ the
recentered field at $n$, on the product of the circle with this compact
set have a weak limit along a subsequence; its first marginal is $\sigma$,
and disintegrating it with respect to $n$ gives the family $\nu_n$
and~\eqref{young}.

For almost every $n$, the measure $\nu_n$ is invariant under
tangential magnetic translations. Indeed, for fixed
$y\in\R$, a change of angle $-y/T$ changes $n$ by $O_y(\delta)$ and
moves the center by $-yJn+O_y(T^{-1})$. In the frame $(-n,-Jn)$
this is a tangential shift by $y$ up to $O_y(T^{-1})$. The frame
itself rotates by $O_y(\delta)$. Thus, modulo a constant phase, the
new profile is the magnetic translate by $(0,y)$ of the original
profile up to $o_y(1)$ in every local $C^j$ norm. Apply~\eqref{young} to
$G$ composed with this translation and to $G$ itself, with a continuous
$\vartheta$, and change variables on the circle: the two limits agree, so
$\nu_n$ and its translate integrate $G$ in the same way for almost every
$n$. Taking first rational $y$ and a countable dense family of functions $G$
gives a common set of full measure, and continuity then yields invariance
for every $y\in\R$. We shall use only this invariance; no ergodicity
assumption is needed.

Proposition~\ref{prop:edge} gives (i). For (ii), let $U$ be a local smooth
limit of recentered fields $\delta^{-1/2}\tau_{Tn_\delta}u$ with
$n_\delta\to n$. Appendix~\ref{sec:edgevarproof} proves~\eqref{edgevariation}
for $U$, by comparing $u$ with the mass-normalized competitor obtained by
adding $\delta^{1/2}$ times a recentered perturbation; the finite cloud
absorbs the change of mass at a cost $O(\delta^4)$, which disappears on
the $\delta^2$ scale of the edge comparison. Since $2b\lambda_0=\beta_{\rm e}$ and the
inward coordinate is $t$, the linear potential is $-2b\lambda_0t$, and the
inequality in~\eqref{minimal} is~\eqref{edgevariation} in these
coordinates. The two energy densities in~\eqref{minimal} need not be
integrable; their difference is, by (i) and the rapid decay of
$\varphi$. The projected equation follows by testing the variational inequality in
both real directions with projected compactly supported smooth
perturbations. For fixed $\varphi$ the integral
in~\eqref{minimal} is continuous under local smooth convergence of fields
obeying $|U|^2\le C(1+|t|)$, since $\varphi$ decays rapidly. Every field
in the support of $\nu_n$, for almost every $n$, is a limit of such recentered fields, so~\eqref{minimal} holds for all of them,
also when $\varphi$ is chosen measurably as a function of $U$. The
blow-ups of $p$ and of $u$ have the same limits, since
$\delta^{-1/2}w=O(\delta^{3/2})$ by~\eqref{higher}.

Finally, (iii) is inherited from Proposition~\ref{prop:rate}.
First average over $n$ and over bounded intervals of $t$. Since
$T\asymp\delta^{-1}$, $a(Tn-tn)/\delta\to\lambda_0 t_+$ and
$\vout(Tn-tn)/\delta\to4\sqrt{s}\,(-t)_+$,
the area element $(T-t)\dd t\dd\sigma(n)$ supplies one inverse
power of $\delta$. After division of~\eqref{rate} by $\delta$ the
two weights above have finite nonzero limiting coefficients.
First pass to the limit on bounded depth intervals, where the fit
is continuous in the local topology, using~\eqref{young}. Then use monotone convergence
in the depth interval to get~\eqref{tail}, together with its
integrability in $n$. Estimate~\eqref{eq:edge-sharp-bound}
gives the same conclusion for $\epsilon^\sharp$. Tangential invariance
gives both bounds at every tangential location.
\end{proof}

\subsection{The orientation far inside the edge profile}\label{sec:orientation}

\begin{lemma}[Orientation far inside the edge profile]\label{lem:orientation}
For almost every $n$ and $\nu_n$-almost every field $U$, along almost
every ray with fixed tangential coordinate $y$, the orientation of the
local triangular fits of $U$ converges as $t\to+\infty$ to the bulk
orientation $Q$ in laboratory coordinates, modulo $\pi/3$. The same holds for the
orientations of local rigid fits on large good disks.
\end{lemma}

This fact is essential later, because the period
translations used in Section~\ref{sec:join} must be periods of the same
lattice selected in the interior.

\subsection{Tangential averages and the edge excess mass}\label{sec:excess}

We now isolate the scalar quantity carried by the edge. Fix $n$ and
write $\nu=\nu_n$. For a quantity $F(t,y)$ computed from the field near
$(t,y)$, in the same way at every point, define
$[F]=\nu\big(\int_\R F(t,0)\dd t\big)$ whenever this is finite. By
invariance of $\nu$, the same value is obtained along the ray through
$(0,y)$ for every $y$, so $[F]$ is the contribution of $F$ per unit
tangential length.

The relevant density difference is $q_e-\lambda_0t_+$.
It need not be absolutely integrable along an individual ray, and its
sign may vary. We therefore define its average by first localizing to
smooth dyadic bands and then summing those averages.
Write $\chi^{\mathrm e}_R=\chi_R$ for the one-sided cutoff
of~\eqref{eq:edge-mass-cutoff}. It agrees with $\chi_R^\pm$
on $t\ge0$ and retains the entire exterior $t<0$. We define
\begin{equation}\label{charge}
 m(n)
 =
 \lim_{R\to\infty}
 [\chi^{\mathrm e}_R(t)(q_e-\lambda_0t_+)] .
\end{equation}
Thus $m(n)$ is an average with respect to the edge Young measure at $n$.
It may a priori depend on the subsequence. Its definition requires
neither ergodicity nor convergence of a spatial average along a
single profile.

Because the later comparison will require cutoffs adapted to the profile,
we prove a slightly more flexible tail estimate. Let $f$ be any
smooth weight supported in $R/2<t<4R$, possibly computed from the field in a way that commutes with tangential translations,
and satisfying $|\nabla^jf|\le C_jR^{-j}$, let
$\{\psi_j(y)\}$ be a partition of unity of bounded overlap by intervals
of length $O(R)$, with the same scaled derivative bounds, and set
\begin{equation}
        I_R
        =
        \nu\Big(\int_{R/8}^{8R}
        t^2(\epsilon^\sharp)^2(t,0)\dd t\Big) .
\end{equation}

\begin{lemma}[Band estimates at a flat edge]\label{lem:flatband}
Let $\nu$ be a probability measure on LLL fields modulo a
constant phase, invariant under tangential magnetic translations, such that
$\nu$-almost every field satisfies (i) and the projected equation
$PR_t(U)=0$ of Proposition~\ref{prop:edgelaw}, and such
that~\eqref{tail} holds with $\nu$ in place of $\nu_n$ and
$\epsilon^\sharp$ in place of $\epsilon$. Then
\begin{align}
 \big|[fD_t(U)]\big|
 &\le
 C\left\{
I_R+\sqrt{RI_R}+1
   \right\},
 \label{flatband}\\
 \big|[f(q_e-\lambda_0t)]\big|
 &\le
 C\left\{
\frac{I_R}{R}
      +\sqrt{\frac{I_R}{R}}
      +\frac1R
   \right\}.
 \label{flatmass}
\end{align}
For $Z=D_t(U)$ or $Z=q_e-\lambda_0t$, the same bounds hold when the
left-hand side of~\eqref{flatband} or~\eqref{flatmass} is replaced by
\begin{equation}\label{localized}
 \limsup_{N_1\to\infty}
 \frac1{2N_1}\,\nu\Bigg(
 \sum_{\supp\psi_j\subset[-N_1,N_1]}
 \left|
   \int
   \psi_j(y)f(t,y)Z(t,y)\dd t\dd y
 \right|\Bigg),
\end{equation}
and on finite intervals with $N_1\ge R$, up to a fixed multiplicative
constant.
\end{lemma}

The interval defining $I_R$ may be enlarged by a fixed factor,
rapidly decaying tails from more distant fitting windows may be included,
and $t$ may be replaced by a translated depth, without changing the
estimates. No independence assumption on $f$ is required.

\begin{proposition}[Existence of the edge excess mass]\label{prop:excess}
Under the assumptions of Lemma~\ref{lem:flatband}, the limit
in~\eqref{charge} exists and does not depend on the cutoff. More
precisely, let the smooth cutoff $\chi$ equal one below $R$ and satisfy
$|\nabla^j\chi|\le C_j r^{-j}$ on each dyadic band $r<t<2r$,
$r\ge R$, including $j=0$. The cutoff and its upper endpoint may
depend measurably on the profile, provided the cutoff commutes with
tangential translations, that is,
$\chi_{\tau_{(0,k)}U}(t,y)=\chi_U(t,y+k)$ for every $k\in\R$. Then
$[\chi(q_e-\lambda_0t_+)]\to m(n)$ as $R\to\infty$, uniformly over this
class.
\end{proposition}

The flexibility in the cutoff is used in the joining construction of
Section~\ref{sec:join}.

\subsection{The edge charge formula}
\label{sec:halfplane}

The first assertion of Theorem~\ref{th:halfplane} follows from
Proposition~\ref{prop:excess}. To apply Lemma~\ref{lem:flatband},
we use the growth bound (H1) and obtain $P R_t(U)=0$ by taking the
first variation in (H2). Estimate~\eqref{eq:edge-sharp-bound} gives
the required bound on $\epsilon^\sharp$ from (H3).
The cutoff $\chi_R$ in~\eqref{eq:edge-mass-cutoff} is precisely
$\chi^{\mathrm e}_R$ in~\eqref{charge}.

For the circular cloud, the excess masses $m(n)$ determine the angular
part of the density in the following sense.

\begin{proposition}[Edge charge formula]\label{prop:charge}
Pass to a subsequence as in Proposition~\ref{prop:edgelaw}, and let $m(n)$
be the corresponding edge excess mass.
Then $m(n)$ exists for almost every $n$, it is integrable on
$\mathbb S^1$, and for every $F\in C_c^\infty(\R^2)$ whose mean vanishes
on every centered circle,
\begin{equation}\label{edgecharge}
 \int F(\delta z)q(z)\dd z\longrightarrow
 \sqrt s\int_{\mathbb S^1}F(\sqrt s\,n)\,m(n)\dd\sigma(n)
\end{equation}
along the subsequence. Here $\dd\sigma$ is arclength.
\end{proposition}

The proof, in Section~\ref{sec:circle}, does not use
Theorem~\ref{th:halfplane}.

\begin{proof}[Proof of Corollary~\ref{th:tractionfree}]
Let $Q$ be the limit of the fitted bulk orientations along the
subsequence. For a unit vector $n$ put $Q_n=R_n^tQ$ with $R_n=(-n,-Jn)$, so
that $Q_n\ltri$ is the lattice $Q\ltri$ written in the coordinates $(t,y)$
at $n$. For almost every $n$, the edge Young measure $\nu_n$ satisfies
(H1)--(H3) by Proposition~\ref{prop:edgelaw} and (H4) for $Q_n\ltri$ by
Lemma~\ref{lem:orientation}. For all but countably many $n$,
no nonzero vector of $Q\ltri$ is tangent to $\partial D$ at $\sqrt s\,n$.
Thus the periods of $Q_n\ltri$ have arbitrarily small nonzero normal
components.
Theorem~\ref{th:halfplane} gives $m(n)=0$.
\end{proof}

Combining~\eqref{edgecharge} with Corollary~\ref{th:tractionfree}
shows that the angular part of the density vanishes up to the edge.
For any sequence $\Omega_j\uparrow1$ and corresponding ground states,
Proposition~\ref{prop:edgelaw} gives a subsequence along which the
right-hand side of~\eqref{edgecharge} is zero. Hence, for the full family,

\begin{equation}\label{angular}
 \int F(\delta z)q(z)\dd z\longrightarrow0 .
\end{equation}

\subsection{Proof of the edge charge formula}\label{sec:circle}

\begin{proof}[Proof of Proposition~\ref{prop:charge}]
For almost every $n$, Proposition~\ref{prop:edgelaw} gives
tangential invariance and \textup{(H1)--(H3)} for $\nu_n$. In particular,
part~\textup{(ii)} gives $P R_t(U)=0$ for $\nu_n$-almost every $U$.
Thus $\nu_n$ satisfies the hypotheses of Lemma~\ref{lem:flatband},
and $m(n)$ exists by Proposition~\ref{prop:excess}.
Let $F\in C_c^\infty(\R^2)$ have zero angular mean on every
centered circle. Take $\chi_R^\pm$ as in~\eqref{massstrip}. Since $a$
and $\chi_R^\pm(\dep)$ are radial we may subtract $a$ inside the integral.
For fixed $R$ the change of variables $z=(T-t)n$ and \eqref{young} give
\begin{equation}
 \begin{aligned}
 &\lim_{\delta\downarrow0}\int\chi_R^\pm(\dep)F(\delta z)q(z)\dd z\\
 &\qquad=\sqrt s\int_{\mathbb S^1}F(\sqrt s\,n)\,
   \nu_n\Big(\int_\R\chi_R^\pm(t)
      \big(q_e(t,0)-\lambda_0t_+\big)\dd t\Big)\dd\sigma(n).
 \end{aligned}
\end{equation}
Here $\dd\sigma$ is arclength on the unit circle, and the factor $\sqrt s$
comes from $\delta(T-t)\to\sqrt s$. The integrand is a bounded continuous
function of the recentered field, since $\chi_R^\pm$ is supported in
$|t|\le2R$.
Replacing $\chi_R^\pm$ by $\chi_R^{\mathrm e}$ changes only
the exterior tail $t<-R$, where $\lambda_0t_+=0$.
After integration over the normals its contribution is $O(R^{-1})$
by~\eqref{tail}.

The bounds~\eqref{flatband}--\eqref{flatmass} are integrable in $n$ by
Proposition~\ref{prop:edgelaw}\,(iii). Hence $m$ is integrable on
$\mathbb S^1$, and as $R\to\infty$ the right-hand side above tends to
$\sqrt s\int_{\mathbb S^1}F(\sqrt s\,n)m(n)\dd\sigma(n)$. By
\eqref{massstrip}, the complementary region contributes at most
$C_FR^{-1/2}$ in the limit. This proves~\eqref{edgecharge}.
\end{proof}

\subsection{Proof of Proposition~\ref{prop:traction}}\label{sec:tractionproof}

\begin{proof}[Proof of Proposition~\ref{prop:traction}]
Proposition~\ref{prop:edgelaw} gives the required subsequence.
Along any subsequence with these two convergence properties,
Proposition~\ref{prop:charge} gives the existence of $m(n)$ for almost
every $n$ and the integrability of $m$ on $\mathbb S^1$.
Let $\chi\in C_c^\infty(\R^2)$ equal one on a neighborhood of
$\overline D$. Both sides of~\eqref{edgetraction} see $g$ only on
$\overline D$, so we may replace $g$ by $\chi g$, to which~\eqref{physicalstress}
and~\eqref{stress} apply; both are statements on the whole plane.
Apply~\eqref{physicalstress} to $g$. On the left,~\eqref{stress}
replaces the microscopic stress by
\begin{equation}
 \int_{D^*_\delta}\big(K_\triangle w_0\,\Et\HH
   +b\nabla\rhotf\otimes\nabla\rhotf\big):\Et(J\nabla g)\dd x+o(1).
\end{equation}
The tensors $\nabla\rhotf\otimes\nabla\rhotf$ and $w_0\Et V$ have zero
pairing with $\Et(J\nabla g)$ on every centered disk. Indeed, averaging
$g$ over the rotation group does not change either pairing, while for
radial $g$ the test tensor has only off-diagonal entries in the polar
frame. This leaves the left-hand side of~\eqref{edgetraction}. On the
right of~\eqref{physicalstress}, the function $F=\partial_\theta g$ has
zero mean on every centered circle, so~\eqref{edgecharge} applies. Since
$4\pi(1+\Omega)\to8\pi$, the proposition follows.
\end{proof}

\section{Proof of the half-plane theorem}
\label{sec:join}

Throughout this section, fix a pair $(\Lambda,\nu)$ satisfying
the hypotheses of Theorem~\ref{th:halfplane}.
The constructions below are defined for $\nu$-almost every
field $U$. The fitting errors $\epsilon$ and $\epsilon^\sharp$, the
density $q_e=|U|^2$, the bracket $[\cdot]$ (the $\nu$-average per unit
tangential length) and the excess mass $m$ are defined as in
Section~\ref{sec:profiles} for the fixed measure $\nu$.
We construct the competitor for each such $U$ in a way that
commutes with tangential magnetic translations and average over $\nu$
only at the end.

The basic idea is to translate the edge profile by a period of
$\Lambda$.  Such a translation preserves the microscopic lattice far
inside the cloud, but if the period has a nonzero normal component it
changes the location of the effective edge.  We shall then correct the
resulting amplitude and phase mismatch and join the translated profile
back to the original field sufficiently far inside.

Write a lattice period in the local coordinates as
\begin{equation}
        e=(h,k_e),
        \qquad |h|\le\frac14,
\end{equation}
where, in this section, $h$ denotes the inward normal component of the
period and $k_e$ its tangential component.  Translating by $e$ changes
the depth $t$ to $t+h$.

\begin{figure}[!ht]
\centering
\includegraphics{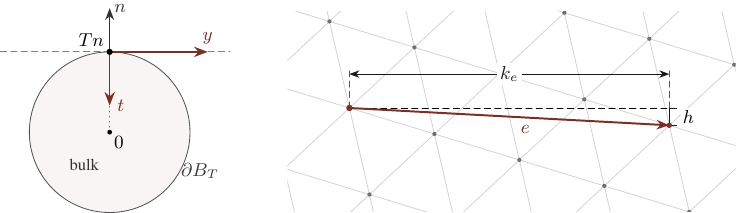}
\caption{A lattice period nearly parallel to the edge. At $Tn$ the
local axes point along $-n$ and $-Jn$. The right panel shows a period
$e=4v_2-v_1$ of a unit-area triangular lattice with generators $v_1,v_2$
at angles $13^\circ,73^\circ$ from the inward axis toward the tangent.
Here $h\simeq0.210$ and $k_e\simeq3.869$. Reversing $e$ reverses the
normal offset.}
\label{fig:period}
\end{figure}

A crucial point is that small normal component does not imply a small
period: $|h|$ gives no upper bound on $|k_e|$
(Figure~\ref{fig:period}).  We shall therefore distinguish two kinds of
error.  Errors that vanish when the joining region is sent farther into
the cloud may depend on the full period $e$.  By contrast, the
coefficient of the $h^2$ term that survives this limit must be uniform in
$k_e$.  This distinction will be essential when we later choose periods
whose normal components tend to zero.

Section~\ref{sec:translate} constructs the corrected period translate
(Lemma~\ref{lem:translate}) and records the commutator estimate used to
join it to $U$ (Lemma~\ref{lem:commedge}). Section~\ref{sec:energy}
compares energies (Lemma~\ref{lem:compare}), Section~\ref{sec:offset}
extracts the term linear in $h$ (Lemma~\ref{lem:offset}), and
Section~\ref{sec:force} concludes. The proofs of the four lemmas are in
Appendix~\ref{sec:halfproofs}.

\subsection{The corrected period translate}\label{sec:translate}

Fix the period $e$. The translate $\tau_eU$ satisfies~\eqref{minimal} for
the shifted functional $D_{t+h}$, so its reference density deep inside the cloud is
$\lambda_0(t+h)$ rather than $\lambda_0t$. We correct the amplitude by a
real factor $f=f_h(t)$, equal to $\sqrt{t/(t+h)}$ for $t\ge2$ and to one
for $t\le1$, with a smooth interpolation satisfying
$|\partial_t^j(f-1)|\le C_j|h|(1+t)^{-1-j}$ for $t\ge1$. Multiplication
by $f$ does not preserve the lowest Landau level, so we project back. For
a constant phase $c_e$ chosen in the proof, put $U'=c_e\tau_eU$ and $V'=P(fU')$.
It remains to correct the phase far inside the cloud. A joining line at
a prescribed depth may cross regions where the triangular fit is poor,
so the correction starts above a graph $t=g(y)$, depending on the field, that bends into
the cloud above every such region; the integrability~\eqref{tail} keeps
the graph finite. Above the graph the lattice can be labeled
consistently. This defines a developed displacement $b_0$, which has a
limit $b_\infty$ at infinity. The phase correction $\theta$ cancels
exactly the phase $2\pi(b_0-b_\infty)\wedge e$ produced by this
displacement, together with the curvature term $k_e/(2t)$. A Hardy
inequality controls its cost.

\begin{lemma}[Corrected period translate]\label{lem:translate}
Fix a period $e=(h,k_e)$ of $\Lambda$ with $|h|\le1/4$, and let
$L_1\to\infty$. There are a function $g\ge L_1$ of $y$, depending on the
field and commuting with tangential translations, locally finite for
$\nu$-almost every field, with
\begin{equation}\label{graphderivatives}
        |g^{(j)}|\le C_jg^{1-j},
        \qquad
        \|g'\|_\infty\le Cc_1
\end{equation}
for a small fixed $c_1>0$, a constant phase $c_e$, and a real phase
$\theta$ vanishing for $t<g$, with the following properties. Every disk
of radius a small fixed multiple of its depth, centered at a point with
$t\ge g(y)/4$, is good in the sense of Appendix~\ref{sec:graph}:
the integral of $(\epsilon^\sharp)^2$ over a fixed enlargement is at most
$\epsilon_0^2$. For $t\gg1$,
\begin{equation}\label{fprojection}
        |V'-fU'|\le C|h|\sqrt t\,t^{-2},
\end{equation}
and on $t\le0$ the difference has a Gaussian tail with prefactor
$C|h|$. Finally,
\begin{equation}\label{joinest}
 [\mathbf1_{t>0}(|\theta|^2+t^2|\nabla\theta|^2)]
 +
 [\mathbf1_{t>2g}t|\e^{i\theta}V'-U|^2]
 =
 o_{L_1}(1).
\end{equation}
\end{lemma}

Thus, sufficiently far inside the cloud, the corrected
period translate $\e^{i\theta}V'$ agrees with $U$ in the weighted sense needed for
the energy comparison.

The interpolation between $U$ and $\e^{i\theta}V'$ will involve cutoffs depending on
the joining graph.  Although $U$ and the translated field satisfy their
respective projected Euler equations, multiplying these equations by a
cutoff does not commute with $P$.  We therefore need a quantitative
commutator estimate.

Let $Z$ denote either $U$ or $U'$, and let $R(Z)$ denote the corresponding
unshifted or shifted Euler expression.

\begin{lemma}[Commutator with cutoffs]\label{lem:commedge}
Let $\zeta$ be a real cutoff whose derivatives satisfy
$|\nabla^j\zeta|\le C_jt^{-j}$, $j=1,2,3$, at large $t$. Then,
sufficiently far inside,
\begin{equation}\label{commedge}
 |P(\zeta R(Z))|
 \le
 Ct^{3/2}
 \left(
   \frac{\epsilon_Z^\sharp}{t}
   +t^{-3}
 \right).
\end{equation}
Here $\epsilon_Z^\sharp$ denotes the enlarged fitting error at the
corresponding shifted point. If, in addition, the scaled derivatives of
$\zeta$ carry a factor $|h|/t$ and $\zeta=O(|h|)$ globally, the
right-hand side gains the same factor.
\end{lemma}

The estimate follows from~\eqref{commfit}, since $PR(Z)=0$; see
Appendix~\ref{sec:halfproofs}.

\subsection{The energy comparison}\label{sec:energy}

There are two technical issues.  First, the joining height depends on the
profile, so the comparison must be localized in the tangential direction
before averaging with respect to $\nu$.  Second, the field cutoff and the energy
cutoff must be separated: this leaves a spatial gap across which the
nonlocal projection $P$ has Gaussian decay.

\begin{figure}[!ht]
\centering
\includegraphics{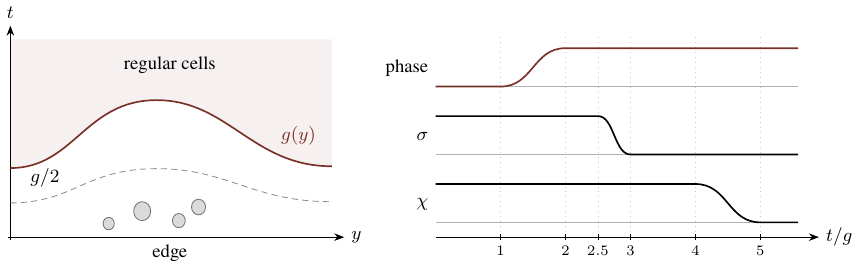}
\caption{The edge comparison.  On the left, the joining graph rises over
regions where the triangular fit is poor; the vertical scale is
exaggerated.  On the right, each row represents a cutoff taking values
between zero and one.  The phase correction is complete before the energy
cutoff $\sigma$ decreases, while the field cutoff $\chi$ changes farther
inside.  The gaps allow the nonlocal projection in~\eqref{trial} to be
controlled by Gaussian decay.}
\label{fig:cutoffs}
\end{figure}

Choose $\chi$ equal to one below $4g$ and zero above $5g$, and choose
$\sigma$ equal to one below $5g/2$ and zero above $3g$, both depending
smoothly on $t/g$.  Define
\begin{equation}\label{trial}
        U_c
        =
        U+P\big(\chi(\e^{i\theta}V'-U)\big).
\end{equation}
Thus, up to Gaussian tails, $U_c$ agrees with $P(\e^{i\theta}V')$ below $3g$,
hence with $V'$ well below $g$, where $\theta=0$, and with
$U$ sufficiently far inside the cloud.  Figure~\ref{fig:cutoffs} shows
the relative positions of the cutoffs.

\begin{lemma}[Energy comparison]\label{lem:compare}
\begin{equation}\label{compare}
        0
        \le
        [\,\sigma(D_t(V')-D_t(U))\,]
        +o_{L_1}(1).
\end{equation}
\end{lemma}

The energy difference is always formed \emph{before} integration.
The two densities need not be separately integrable.
For the signed brackets here and in
Lemma~\ref{lem:offset}, we first replace $\sigma$ by
$\sigma_S(t,y)=\chi^{\mathrm e}_S(t)\sigma(t,y)$ in the bracket,
then let $S\to\infty$. Appendix~\ref{sec:ends} justifies this limit
using~\eqref{localized}.

The proof first localizes the comparison in the tangential direction, so
that the joining height, which depends on the profile, is bounded on a
finite interval; the localization is removed only after the
cancellations. It then applies (H2) to the projected and truncated
perturbation, and shows with Lemmas~\ref{lem:translate}
and~\ref{lem:commedge} that the join itself costs $o_{L_1}(1)$.

\subsection{The normal offset}\label{sec:offset}

We now identify the part of~\eqref{compare} that survives when the join
is removed.  This is where the edge excess mass enters.

Write
\begin{equation}
        q'=|U'|^2,
        \qquad
        a'=\lambda_0(t+h),
        \qquad
        \Delta=V'-U'=P((f-1)U').
\end{equation}
Insert $D_{t+h}(U')$ between $D_t(V')$ and $D_t(U)$.
This separates translation of the profile and potential together
from the correction of the amplitude at the original potential.

\begin{lemma}[Normal offset]\label{lem:offset}
Translation of the profile and the potential together costs nothing in
the limit:
\begin{equation}\label{transcost}
 [\,\sigma(D_{t+h}(U')-D_t(U))\,]
 =
 o_{L_1}(1).
\end{equation}
After the amplitude correction,
\begin{equation}\label{normalcomp}
 [\,\sigma(D_t(V')-D_{t+h}(U'))\,]
 =
 2b\lambda_0h
 [\,\sigma(q'-(a')_+)\,]
 +O_\nu(h^2)
 +o_{L_1}(1).
\end{equation}
For $|h|\le1/4$ the constant in $O_\nu(h^2)$ is independent of the
tangential component $k_e$.
\end{lemma}

The first identity holds because a change of variables by $e$ leaves
only the difference of two cutoffs, which is small on every dyadic band.
In the second, the projected first variation vanishes in the limit, and
the only term linear in $h$ comes from the change of the potential,
which pairs with the excess density. The constant is uniform in $k_e$
because, by invariance of $\nu$, the translated fit has the same
average cost at the shifted depth.

\subsection{The force inequality and vanishing edge excess}\label{sec:force}

We now remove the join and extract the boundary condition.

Translate the cutoff in~\eqref{normalcomp} back by the period $e$.  For
fixed $e$, the tail estimate~\eqref{flatmass} gives
\begin{equation}
        [\,\sigma(q'-(a')_+)\,]
        \longrightarrow
        m
        \qquad
        \text{as }L_1\to\infty.
\end{equation}
At the same time,
\begin{equation}
        [\,\sigma(D_{t+h}(U')-D_t(U))\,]
        \longrightarrow0
\end{equation}
by~\eqref{transcost}.  Substituting these facts into
\eqref{compare} and~\eqref{normalcomp} yields
\begin{equation}\label{force}
        0
        \le
        2b\lambda_0 h\,m
        +
        C_\nu h^2 .
\end{equation}

This is the decisive inequality.  The coefficient $C_\nu$ is independent
of the tangential displacement $k_e$.

Inequality~\eqref{force} holds for every period $e$ of
$\Lambda$ with $|h|\le1/4$. Suppose now that the normal components of
the periods accumulate at zero.

Choose periods with $h>0$ and $h\downarrow0$.
Applying~\eqref{force} to both $e$ and $-e$ gives
$2b\lambda_0|m| \le C_\nu|h|$.
Since the constant is independent of $k_e$, we may let $h\downarrow0$
even though the corresponding tangential components may diverge.  We
obtain
\begin{equation}\label{zero}
        m=0 .
\end{equation}
Together with Proposition~\ref{prop:excess}, this proves
Theorem~\ref{th:halfplane}.

This is precisely why the order of limits matters: the joining region is
sent to infinity with the lattice period fixed before periods with small
normal component are chosen.

\appendix

\section{Proofs for the projected field and the edge}\label{sec:fieldproofs}

This appendix proves Proposition~\ref{prop:higher},
Lemma~\ref{lem:multiplier} and Proposition~\ref{prop:edge}, and the
variational inequality used in Proposition~\ref{prop:edgelaw}\,(ii).

\subsection{The higher-level expansion}

\begin{proof}[Proof of Proposition~\ref{prop:higher}]
The derivative bounds for $p$ follow
from the centered Cauchy estimates. For $d_p$, the kernel of $S$ in~\cite[(3.32)]{crystal} is the
projection kernel multiplied by a radial logarithm, plus a constant
multiple of the projection kernel. In the difference variable $t=z'-z$,
covariant derivatives fall on the integrand and produce only factors
linear in $t$, and all moments of the absolute kernel are finite. The same argument gives $\norm{\sqrt{\Vt}\,d_p}_2=O(\delta^{-1})$.

Test~\eqref{EL} with $\xi\perp\ker L$ and use $Ld_p=-2(1-P)\bN(p)$.
The commutator bound $|\av{\Vt p,\xi}|\le C\norm\xi_2$
follows by moving $P$ across the quadratic trap, as
in~\cite[(3.12)]{crystal}. Since $\norm{\bN(u)-\bN(p)}_2=O(\delta)$,
we obtain
\begin{align}
 \delta^{-2}\norm{L^{1/2}\xi}_2^2
 +\norm{\sqrt{\Vt}\,\xi}_2^2
 &\bytwo{EL}{wdec}{\le}
 C\norm\xi_2+C\delta\norm{\sqrt{\Vt}\,\xi}_2,
 \\
 \norm{\xi}_2+\norm{L^{1/2}\xi}_2
 &=O(\delta^2),\qquad
 \norm{\sqrt{\Vt}\,\xi}_2=O(\delta).
\end{align}
The second line follows from the first, since the spectral gap controls
$\|\xi\|_2$ by $\|L^{1/2}\xi\|_2$ and Young's inequality absorbs the
right-hand side. The diamagnetic inequality and Sobolev embedding give $\norm{\xi}_j=O_j(\delta^2)$ for $2\le j<\infty$.
This proves~\eqref{resid}.

We now prove~\eqref{higher}. For $j=1$ the first estimate is~\cite[(3.43)]{crystal}
multiplied by $\delta^2$; it holds on every bounded macroscopic disk,
including disks meeting the edge.
For higher derivatives use
\begin{equation}
 Lw=-\delta^2\big((\vtrap-\lambda)u+2\bN(u)\big).
\end{equation}
Interior elliptic estimates on successively smaller centered disks
give $w=O_j(\delta^2)$ for every fixed $j$. Projecting~\eqref{EL}
gives the second estimate in~\eqref{higher}: the terms
containing $w$ are $O(\delta^2)$ locally, and the Gaussian kernel
controls all centered derivatives and the tail outside a larger disk.

Finally,
\begin{equation}
 L(w-\delta^2d_p)
 =-\delta^2(1-P)\big((\vtrap-\lambda)u+2(\bN(u)-\bN(p))\big).
\end{equation}
The only term inside the projection that need not be $O_j(\delta^2)$
is $(\vtrap-\lambda)p$. Its projection onto the higher levels is
$O_j(\delta)$ by the Gaussian commutator and the trap difference
bound~\cite[(3.11)]{crystal}. A second application of the interior
estimates proves the first assertion of~\eqref{higher}.
\end{proof}

\subsection{The mass multiplier}

\begin{proof}[Proof of Lemma~\ref{lem:multiplier}]
We have $\G(u)=O(1)$ and $D_a(p)=o(1)$ by
\cite[(4.21), (4.29)]{crystal}, also for the stationary
families of Proposition~\ref{th:interior}: since
$\eps\delta^2=\pi(1-\Omega)/\Omega$, their hypothesis reads
$\G(u)-\inf_{\|v\|_2^2=N}\G(v)=o(1)$ by~\eqref{G}.

Let $\vartheta$ be a real even low-frequency cutoff, equal to one near
zero and supported in $B_d$. By~\cite[(4.24), (4.27)]{crystal}, $\|\vartheta(D_z)q-a\|_2 + \|(1-\vartheta(D_z))a\|_2=o(1)$.
Since $\|q\|_2+\|a\|_2=O(\delta^{-1})$,
it follows that $\int a(q-a)=o(\delta^{-1})$.
Moreover, $\int(|u|^4-|p|^4)=O(1)$
by the bounds on $w$. Pairing~\eqref{EL} with $u$ therefore gives
\begin{equation}
 N(\lambda-\mu_\Omega)
 \byeq{G}{=}
 \G(u)+\int |u|^4-b\int a^2
 \byeq{granddensity}{=}
 O(1)+D_a(p)+2b\int a(q-a)
 =o(\delta^{-1}).
\end{equation}
Since $N=\delta^{-2}$, division by $N$ proves~\eqref{multiplier}.
\end{proof}

\subsection{The pointwise bound near the edge}

\begin{proof}[Proof of Proposition~\ref{prop:edge}]
We first prove~\eqref{point} for $p$. Suppose it fails, and maximize $q/(\delta+|\mu_\Omega-\Vt|)$
on the disk of radius $(A+1)/\delta$. Let $z_0$ be a maximizer and put $m^2=q(z_0)$.
Along a sequence the maximum tends to infinity. Since $q$ is uniformly
bounded, this implies $|\delta z_0|\to\sqrt s$ and $\delta/m^2\to0$.
On the translated disk, bounded macroscopic derivatives of the potential
give
\begin{equation}\label{edgeblow}
 |m^{-1}\tau_{z_0}p(t)|^2\le 1+C|t|.
\end{equation}
Outside that disk the same estimate, with a larger constant, follows from
$\norm p_\infty\le C$ and $m^2\ge\delta$. Hence a subsequence converges
on compact sets to a polynomial-growth LLL field $U_\infty$
with $|U_\infty(0)|=1$.

Project~\eqref{EL}, recenter at $z_0$, divide by $m^3$, and use
\eqref{multiplier}. On fixed windows, $(\Vt-\lambda)/m^2\to0$,
while the terms containing $w$ are $O(\delta^2/m^3)=o(1)$.
The majorant~\eqref{edgeblow} and Gaussian tails allow passage through
$P$, giving $P(|U_\infty|^2U_\infty)=0$.

This identity is impossible. For $R\ge1$, take $\eta_R(z)=(1+|z|^2/R^2)^{-6}$
and pair with $\eta_RU_\infty$. Since $PU_\infty=U_\infty$, the error in
replacing $P(\eta_RU_\infty)$ by $\eta_RU_\infty$ satisfies
\begin{equation}\label{weight}
 \norm{\eta_R^{-3/4}[P,\eta_R]U_\infty}_4
 \le
 CR^{-1}\norm{\eta_R^{1/4}U_\infty}_4 .
\end{equation}
Indeed, the ratio of the weights at two points is at most
$C(1+|z-z'|)^{12}$ and $|\nabla\log\eta_R|\le C/R$, so the
mean-value theorem and Young's inequality against a polynomial times
the Gaussian give~\eqref{weight}; the growth bound~\eqref{edgeblow}
makes all pairings absolutely convergent.
H\"older's inequality then yields $\int\eta_R|U_\infty|^4 \le \tfrac{C}{R}\int\eta_R|U_\infty|^4$,
which is a contradiction for large $R$. This proves~\eqref{point} for
$p$, and the estimate for the full field follows from the
pointwise bound $|w|=O(\delta^2)$ of~\eqref{higher}, which holds on
bounded macroscopic disks that meet the edge.
\end{proof}

\subsection{The variational inequality at a straight edge}\label{sec:edgevarproof}

Fix a point $\sqrt s\,n\in\partial D$ and points $z^{\mathrm e}_\delta=Tn_\delta$
with $n_\delta\in\mathbb S^1$ and $n_\delta\to n$; thus $z^{\mathrm e}_\delta$ lies on
the circle $|z|=T$, which is $\partial D$ in cell coordinates up to
$O(\delta^3)$. Use $t=z-z^{\mathrm e}_\delta$ as local coordinate, so that the
interior of the cloud corresponds to $n\cdot t<0$, and put
$\beta_{\rm e}=4\sqrt s$. We show that every local smooth limit $U_e$ of
$\delta^{-1/2}\tau_{z^{\mathrm e}_\delta}u$ satisfies
$|U_e(t)|^2\le C(1+|n\cdot t|)$ and, for every LLL field
$v\in\mathcal S(\R^2;\C)$,
\begin{equation}\label{edgevariation}
 \int_{\R^2}\left[
 \beta_{\rm e}(n\cdot t)
 \big(|U_e+v|^2-|U_e|^2\big)
 +|U_e+v|^4-|U_e|^4
 \right]\dd t
 \ge 0 .
\end{equation}

\begin{proof}
At $z^{\mathrm e}_\delta$ the scaled fields are locally bounded by~\eqref{point}. The projected
fields converge along a subsequence by the centered Cauchy estimates, and
the contribution of $w$ tends to zero in every local $C^j$ norm. The
limiting growth follows from~\eqref{point}, because
\begin{equation}\label{edgepotential}
 \delta^{-1}(\Vt(z^{\mathrm e}_\delta+t)-\lambda)
 \byeq{depth}{=}
 \frac{\mu_\Omega-\lambda}{\delta}
 +2\sqrt{\mu_\Omega(1+\Omega)}\,n_\delta\cdot t
 +(1+\Omega)\delta|t|^2
 \byeq{multiplier}{\longrightarrow}
 \beta_{\rm e}\,n\cdot t .
\end{equation}

It remains to prove~\eqref{edgevariation}. Set $v_\delta=\sqrt\delta\,\tau_{z^{\mathrm e}_\delta}^{-1}v$
and use the mass-normalized version of $u+v_\delta$ as a competitor. By
\eqref{point} and the rapid decay of $v$, its unnormalized squared mass
changes by $O_v(\delta)$. Hence the normalizing factor is $1+O_v(\delta^3)$.
Introduce the grand energy
\begin{equation}\label{grand}
 \mathcal J(f)
 =
 \delta^{-2}\av{f,Lf}
 +
 \int\big((\Vt-\lambda)|f|^2+|f|^4\big).
\end{equation}
The kinetic term is unchanged before normalization because
$Lv_\delta=0$.

For the scalar map $t'\longmapsto\mathcal J(t'(u+v_\delta))$,
the derivative at one is $O_v(\delta^2)$. It vanishes for $u$ by
\eqref{EL}, while the change in the remaining integrals is
$O_v(\delta^2)$ by~\eqref{point} and~\eqref{edgepotential}. The second
derivative near one is $O_v(\delta^{-2})$ by the energy bounds.
Normalization therefore costs $O_v(\delta^4)$. Tails are handled
by~\eqref{point} on a larger fixed macroscopic disk and, outside it, by
the global mass, trap and quartic bounds and the rapid decay of $v$.

Minimality at the prescribed mass gives $\mathcal J(u+v_\delta)-\mathcal J(u) \ge -O_v(\delta^4)$.
Dividing by $\delta^2$ and passing to the limit with the same bounds gives
\eqref{edgevariation}.
\end{proof}

\section{Proofs for the bulk equations}\label{sec:bulkproofs}

This appendix proves the results of Section~\ref{sec:transfer}.
Section~\ref{sec:logflux} controls the projected density and its logarithm
near the zeros and proves the divisor identity. Sections~\ref{sec:faces}
and~\ref{sec:commutator} prove the two local estimates on fitted
triangles. They are stated with an explicit length scale $L$, since they
are also used near the edge and on mesoscopic patches. The remaining
sections prove Propositions~\ref{prop:transfer}, \ref{prop:angularbulk}
and~\ref{prop:ward}.

\subsection{Cell averages and symmetries}\label{sec:cellavgs}

We shall repeatedly average gauge-invariant expressions involving $p$ and
$d_p$ over the underlying triangular cell. We use
(\ref{in:local}) in the following form. Consider a
gauge-invariant product of centered derivatives of $p,d_p$ whose
triangular cell mean is independent of orientation. In an integral
with factor $\delta^2$ against a fixed smooth macroscopic test,
we may replace the product by its cell mean evaluated at
$\sqrt\rhotf\,U$ for any $U\in\trig$, up to $o(1)$. The same
statement holds for polynomial moments of the projection kernel acting on
$p$. To check continuity on bounded profiles, truncate the kernels and
use the centered Cauchy estimates, then remove the truncation by the
Gaussian majorants.

For the unweighted tails of the quartic
expressions below, each product contains at least two factors formed from
$p$ or its derivatives. The weighted $L^2$ bound for these factors follows
from the centered estimates and the trap moment. Hence the normalized
tails outside $|\delta z|\le R$ are $O(R^{-2})$.

The relevant cancellations follow from the symmetries of the triangular
field. When centered at a zero, that field is unchanged up to phase under
rotation through $\pi/3$, and under reflection in a lattice axis combined
with conjugation. Indeed, the transformed density solves the same periodic
logarithmic divisor equation with the same mean, and the holomorphic
factors therefore have ratio of constant modulus. The operators $P$ and
$S$ preserve these symmetries. Consequently, a real homogeneous
polynomial of degree two or four in a direction $v_0$ obtained by cell
averaging is radial in $v_0$ whenever it is invariant under the sixfold
rotations; if it also changes sign under reflection, it vanishes.

\subsection{Local density control and the divisor identity}\label{sec:logflux}

Both $r$ and $R(y)$ vanish quadratically at the vortex vertices, so the
logarithmic comparison needs an error that vanishes to the same order as
the densities. The following lemma provides it.

\begin{lemma}[Local density control]\label{lem:density}
For each triangle $T$ there are errors $\epsilon_T$ with $\sum_T\epsilon_T^2=o(1)$ and $|B|_T\le\epsilon_T$,
such that the following estimates hold almost everywhere on $T$.
Write $\rho_{\rm v}(z)=\min\{1,\dist(z,\Zs(p))\}$ for the truncated
distance to the nearest projected zero. Then
\begin{align}
 |r-R(y)|
 &\le C\epsilon_T\rho_{\rm v}^2,\qquad
 |\nabla_zr-(\nabla R)(y)|
 \le C\epsilon_T\rho_{\rm v},
 \label{fit}\\
 \eta=\log r-\log R(y),\qquad
 |\eta|
 &\byeq{fit}{\le}C\epsilon_T,\qquad
 |\nabla_z\eta|
 \byeq{fit}{\le}C\epsilon_T/\rho_{\rm v} .
 \label{logfit}
\end{align}
Here and in the sequel a bounded enlargement by neighboring faces is
allowed in defining $\epsilon_T$.
\end{lemma}

\begin{proof}

Apply~\cite[Lemma~5.2, (5.5)--(5.8)]{crystal} on a window
containing the face and its neighboring stars. In our notation
the corrected field at $z$ is
\begin{equation}
 \frac{1-\beta_z t}{\sqrt{a(z)}}\,\tau_z p(t),\qquad
 \beta_z=\frac{\partial_z a(z)}{a(z)},\qquad
 \partial_z=\tfrac12(\partial_1-i\partial_2).
\end{equation}
The coefficient $\beta_z$ is the logarithmic derivative of the amplitude
$\sqrt a$ used in Part~I. For each vertex choose a center in a fixed small
disk around it, with squared fit error at most the disk average; the
disks have bounded overlap. Cauchy estimates on a smaller window upgrade
the fit to $C^k$ for any fixed $k$.

Since the correction removes the first derivative of $\sqrt a$, the
squared modulus of the corrected field differs from $r$ by $O(\delta^2)$
in $C^k$ on this window. By simplicity, the fitted zeros match the
vertices to within the fit error, and a pair of adjacent vertices fixes
the orientation modulo $\pi/3$ to within $C$ times the fit error plus
$C|B|_T$.

Translating the reference crystal so that a zero sits at the chosen
vertex gives a $C^2$ comparison of densities with the same error plus
$O(\delta^2)$; on an incident face, composing with the affine map $y$
costs another $O(|B|_T)$. Both densities vanish to second order at the
vertex, so Taylor's formula proves~\eqref{fit} near it, and away from the
vertices the reference density is bounded below. The squared
$O(\delta^2)$ terms sum to $O(\delta^2)$. Division by the quadratic zero
gives~\eqref{logfit}.
\end{proof}

\begin{proof}[Proof of Proposition~\ref{prop:divisor}]
Each matched zero contributes a point mass $4\pi$ to both divisor
equations, so their difference has none there, although it may have an
integrable singularity.

Write $l=\log R$
and use the convention $\adj A=(\det A)A^{-1}$.
Change of variables in the two divisor formulae gives
\begin{equation}
 F=\nabla_z\log r-\adj A\,\nabla l(y),\qquad
 \Div_zF
 \estby{divisor formula, \eqref{maps}}{=}
 4\pi(\det A-1)-\Delta_z\log a.
\end{equation}
Indeed, holomorphic factorization gives
\begin{equation}
        \Delta\log q
        =
        4\pi\Big(\sum_\ell\delta_{\zeta_\ell}-1\Big)
\end{equation}
locally, and similarly for $R$. Pull back the reference flux face by
face. Its normal traces match across each side, because the tangential
derivatives of $y$ agree, and $y$ has degree one on a small circuit
around each vertex. The pulled-back point mass is therefore $4\pi$, the
mass at the corresponding projected zero, and subtraction
leaves~\eqref{flux}.

For~\eqref{fluxone} write $F = \nabla_z\eta+(A^t-\adj A)\nabla l(y)$.
The matrix difference is $O(|B|_T)$ on each face and
$|\nabla l(y)|\le C/\rho_{\rm v}$. Since $\rho_{\rm v}^{-1}$ is
integrable in two dimensions,
\begin{equation}
 \int_T|F|
 \byeq{logfit}{\le}
 C\epsilon_T ,
\end{equation}
which proves~\eqref{fluxone}.
\end{proof}

\subsection{Averaging on fitted faces}\label{sec:faces}

Here and below, a periodic function is called even if it is even about a
lattice site. Such a function has the same mean on both elementary
triangles, since inversion about the midpoint of their common edge
interchanges them. Periodic functions of the reference coordinate average
out on fitted faces, with an error controlled by the local defects of the
fit.

\begin{lemma}[Averaging on fitted faces]\label{lem:faces}
Let $L\ge1$, and let $\psi$ be a smooth weight supported on a region
covered by $N_f$ complete faces, with $|\nabla^j\psi|\le C_jL^{-j}$ for
$0\le j\le3$. On this region assume $|\nabla^j\log a|\le C_jL^{-j}$ for
$1\le j\le3$. Let $\eta$ and $F$ be the logarithmic error and the flux
of~\eqref{logfit} and~\eqref{flux}, write $J_A=\det A$, and put
\begin{equation}
 d_T=\dist(A|_T,SO(2))+\|\eta\|_{L^\infty(T)}
                   +\int_T(|\nabla\eta|+|F|).
\end{equation}
Let $M$ be smooth, even, periodic and of mean zero, and let
$\Delta\Phi=M$, $\cell{\Phi}=0$ on the reference torus. Then
\begin{align}
 \left|\int \psi M(y)\right|&\le C\left(L^{-1}\sum_T d_T+N_f/L^3\right),
 \label{cellzero}\\
 \int \psi M(y)\eta
 &=\int \psi\,\nabla\Phi(y)\cdot K_A\nabla l(y)
 +O\left(\sum_T(d_T^2+d_T/L)+N_f/L^3\right),
 \qquad K_A=AA^t-J_A I .
 \label{celllog}
\end{align}
The constants depend only on $M$ and on the constants $C_j$.
\end{lemma}

\begin{proof}
Both $M$ and $\Phi$ have zero mean on each elementary triangle. The change of variables in~\eqref{flux} gives
\begin{equation}\label{avg}
 \Div_z\big(\adj A\,\nabla\Phi(y)\big)=J_A M(y).
\end{equation}
In $\int \psi M(y)$ insert $J_A$ at cost $C L^{-1}\sum_T d_T$,
by freezing $\psi$ on each face. Integrate~\eqref{avg} once and replace
$\adj A$ by $A^t$ at the same cost, since they agree on rotations.
A second integration gives $\int\Delta \psi\,\Phi(y)$, bounded by
$CN_f/L^3$ by freezing $\Delta \psi$ on each face. This proves~\eqref{cellzero}.

\emph{The term linear in the logarithmic error.}
Insert $J_A$ in $\int \psi M(y)\eta$ and integrate once. As above,
replace $\adj A$ by $A^t$. This gives
\begin{equation}
 \int \psi M(y)\eta=-\int \psi\nabla_z[\Phi(y)]\cdot\nabla_z\eta
          +O\left(\sum_T(d_T^2+d_T/L)\right).
\end{equation}
Indeed, a derivative on $\psi$ costs $Cd_T/L$ on a face, and both
matrix replacements cost $Cd_T^2$ there.
The definition of $F$ gives the exact identity
\begin{equation}\label{linearexp}
 -\nabla_z[\Phi(y)]\cdot\nabla_z\eta
 =-\nabla_z[\Phi(y)]\cdot F
   +\nabla\Phi(y)\cdot K_A\nabla l(y),
 \qquad K_A=AA^t-J_A I .
\end{equation}
Integrate the flux term by parts using~\eqref{flux}. The derivative on
$\psi$ costs $C L^{-1}\sum_T d_T$. The remaining terms contain $\Phi(y)$,
so we can freeze $\psi$ in the term with $J_A-1$ and $\psi\Delta\log a$ in
the other. This costs at most the right side of~\eqref{cellzero}.
The integrations by parts are valid across faces by the matching normal
traces, and at the vertices because~\eqref{flux} has no point masses
and $\eta$ is bounded with integrable gradient.
This proves~\eqref{celllog}.
\end{proof}

\subsection{The commutator with the projected residual}
\label{sec:commutator}

Angular mass will be detected through the projected residual of the
Euler--Lagrange equation.
Let $\mathcal R=(q-ba)p$. Since $Pp=p$, for
every real smooth compactly supported $\zeta$ we have
\begin{equation}\label{amp}
 \int\zeta\big(\dry_a(p)+ba(q-a)\big)
 =\Ree\langle p,\zeta P\mathcal R+[P,\zeta]\mathcal R\rangle .
\end{equation}
Indeed, both sides equal $\int\zeta(q-ba)q$. The identity also holds
for fields of polynomial growth, by Gaussian decay.

The commutator in~\eqref{amp} is small when the field is
locally close to a slowly modulated triangular field. This rests on a
cancellation for triangular fields.
For any normalized triangular field $\Phi$ put $F_\Phi=(|\Phi|^2-b)\Phi$.
We use the identities
\begin{equation}\label{moments}
 P(z^j\bar z^kF_\Phi)=0,\qquad 0\le j\le2,\quad k\ge0 .
\end{equation}
Center $\Phi$ at a zero. The field $PF_\Phi$ has the same magnetic
periods as $\Phi$, so the ratio of the holomorphic factors is elliptic
with at most one simple pole per cell, hence constant; pairing with
$\Phi$ in cell average shows that the constant is zero. Inductively,
$P(z^jF_\Phi)$ has the same character since the lower moments vanish.
Rotation through $\pi/3$ forces the multiple of $\Phi$ to vanish for
$j=1,2$. Multiplication by $\bar z$ in the input differentiates the
holomorphic output of $P$ up to a constant. This proves~\eqref{moments},
also after recentering.

\begin{lemma}[Commutator with the projected residual]\label{lem:comm}
Let $\zeta$ be real, smooth and compactly supported.
Suppose $a\asymp a_L$ on an enlarged test region of scale $L\gg1$,
$|\nabla^j a|\le C_j a_L L^{-j}$ for $j\le2$, and
$|\nabla^j\zeta|\le C_j\zeta_0 L^{-j}$ for $0\le j\le3$.
Assume also $\|\zeta\|_\infty\le C\zeta_0$ on the plane.
Consider a point $z$ with $B_{cL}(z)$ contained in the enlarged
region for a fixed $c>0$.
Write $\beta_z=\partial_z a(z)/a(z)$,
$\partial_z=(\partial_1-i\partial_2)/2$. Suppose the centered field
has the approximation
\begin{equation}\label{commjet}
 a(z)^{-1/2}\tau_zp(t)
 =(1+\beta_z t)\Phi_z(t)+O\big(\epsilon(z)(1+|t|)^N\big)
\end{equation}
for a triangular field $\Phi_z$, $L^{-2}\le\epsilon(z)\le C$ and
a fixed $N$. We require~\eqref{commjet} only for $|t|\le cL$.
For $|t|>cL$ assume the uniform bound
\begin{equation}
 \frac{|p(z+t)|}{\sqrt{a_L}}+\frac{|a(z+t)|}{a_L}
 \le C(1+|t|)^N .
\end{equation}
Then
\begin{equation}\label{commfit}
 |[P,\zeta]\mathcal R(z)|
 \le C\zeta_0 a_L^{3/2}\big(\epsilon(z)/L+L^{-3}\big).
\end{equation}
\end{lemma}

\begin{proof}
Subtract $\zeta(z)$ in the kernel. Since
$2\Ree(\beta_z t)=\nabla\log a(z)\cdot t$, the normalized residual is
\begin{equation}
 a(z)^{-3/2}\tau_z\mathcal R(t)
 =\big(1+\beta_z t+2\Ree(\beta_z t)\big)F_{\Phi_z}(t)
   +O\big(\epsilon(z)(1+|t|)^{N'}\big).
\end{equation}
In the second-order Taylor expansion of $\zeta(z+t)-\zeta(z)$,
all products with the displayed jet of total degree at most two
vanish by~\eqref{moments}. The remaining terms give~\eqref{commfit}
by Gaussian integration. Indeed, on $|t|>cL$ the polynomial
bound makes the contribution of both the residual and the subtracted
jet at most $C\zeta_0 a_L^{3/2}\e^{-c'L^2}$ for some $c'>0$.
\end{proof}

\subsection{The constitutive law}\label{sec:cellproof}

\begin{proof}[Proof of Proposition~\ref{prop:transfer}]
\emph{Averaging on triangles.}
Since an even periodic $M$ has the same mean on both elementary
triangles, for every entry $B_{ij}$
\begin{equation}\label{even}
 \int f_\delta B_{ij}M(y)\dd z
 \byeq{bounds}{=}
 \cell{M}\int f_\delta B_{ij}\dd z+o(1).
\end{equation}
To see this, freeze $f_\delta$ on each face, where the Jacobian and
$B_{ij}$ are constant, and change variables by $y$. The oscillation of
the test costs
\begin{equation}
        O\left(\delta\sum_T|B|_T\right)=o(1)
\end{equation}
by Cauchy--Schwarz and~\eqref{bounds}, since the test meets
$O(\delta^{-2})$ faces.

Apply Lemma~\ref{lem:faces} with $\psi=f_\delta$ and
$L=\delta^{-1}$. By~\eqref{logfit} and~\eqref{fluxone},
$d_T\le C\epsilon_T$, so the errors in~\eqref{cellzero}
and~\eqref{celllog} are $o(1)$ by Cauchy--Schwarz. Since
$K_A=-2\dev\sym B+O(|B|^2)$ and $\nabla l$ is integrable on each face,
\begin{equation}\label{linear}
 \int f_\delta M(y)\eta\dd z
 =-2\int f_\delta\big[(\dev\sym B)\nabla\Phi(y)\big]\cdot\nabla l(y)\dd z
 +o(1).
\end{equation}
The tensor $\nabla\Phi\otimes\nabla l$ is even and integrable,
so~\eqref{even} applies to its entries.

\emph{Scalar comparison.}
Put $F_b(t)=t^2-2bt+b$.
Both $F_b(R)$ and $M=RF_b'(R)$
have mean zero. Taylor expansion in $\eta$ costs
$O(\sum_T\epsilon_T^2)$ after integration. Apply \eqref{cellzero}, with
$\psi=f_\delta a^2$ and $L=\delta^{-1}$, to $F_b(R)$ and~\eqref{linear} to $M$. In the latter case the
symmetric part of $\cell{\nabla\Phi\otimes\nabla l}$
is scalar by sixfold symmetry, so its contraction with $\dev\sym B$
vanishes. This proves~\eqref{scalar}.

\emph{Tensor comparison.}
First work with $r$ and write $u_0=\nabla R(y)$.
The zero-order term $u_0\cdot Eu_0$ is even of mean zero, so
\eqref{cellzero} makes its integral against $f_\delta$ equal to $o(1)$. By~\eqref{fit},
\begin{align}
 \int f_\delta\nabla r\cdot E\nabla r
 &\byeq{fit}{=}
 2\int f_\delta(Eu_0)\cdot
 \big(\nabla_z[r-R(y)]-B^tu_0\big)
 +o(1)
 \notag\\
 &=
 \int f_\delta M_E(y)\eta
 -2\int f_\delta(Eu_0)\cdot B^tu_0
 +o(1),
 \qquad
 M_E=-2R(E:D^2R).
 \label{gradlin}
\end{align}
The integration by parts is across a continuous piecewise smooth field;
derivatives falling on the test cost $O(\delta\sum_T\epsilon_T)$, and
replacing $A$ by $I$ in the divergence costs $O(\sum_T\epsilon_T^2)$.
The mean of $M_E$ vanishes by periodic integration and sixfold symmetry.
Equations~\eqref{linear} and~\eqref{even} express the answer as a fixed
linear functional of $\dev\sym B$, integrated against $f_\delta$. The
explicit second term in~\eqref{gradlin} also sees only this part because $\cell{\nabla R\otimes\nabla R}$
is scalar.

\emph{Calibration of the shear coefficient.}
It remains to identify this functional. Write it as
$\mathcal L_E(\dev\sym B)$, and fix a trace-free symmetric matrix $C$.
Translate the fitted lattice $\Lambda$ so that one site is at the origin.
Set $S_\varepsilon=\exp(\varepsilon C)$ and let $q_\varepsilon$ be
the normalized density of~\eqref{shearmodulus} with $\Lambda$ in place
of $\ltri$. On the fixed torus put
$r_\varepsilon(y)=q_\varepsilon(S_\varepsilon y)$, so $r_0=R$. Since
$\det S_\varepsilon=1$, the divisor equation becomes
\begin{equation}
 \Div_y\!\left(S_\varepsilon^{-1}S_\varepsilon^{-t}
       \nabla_y\log r_\varepsilon\right)=4\pi(\delta_0-1),
 \qquad \cell{r_\varepsilon}=1 .
\end{equation}
Subtract from $\log r_\varepsilon$ a fixed smooth cutoff times
$2\log|S_\varepsilon y|$, with the cutoff equal to one near the origin
and supported in a coordinate disk. The remaining equation has a
smooth right-hand side depending smoothly on $\varepsilon$.
Fourier inversion on the nonzero modes gives the same dependence
for the solution, and the mean of $r_\varepsilon$ fixes the additive
constant smoothly. Thus $r_\varepsilon-R=O(|\varepsilon|)$ in $C^2$.
Near the common zero the difference of the logarithms is
$2\log(|S_\varepsilon y|/|y|)$ plus a smooth $O(|\varepsilon|)$ term,
so it is $O(|\varepsilon|)$ with gradient $O(|\varepsilon|/|y|)$.

We may therefore repeat the calculation on the sheared torus with
$A=S_\varepsilon^{-1}$ and $a\equiv1$. All integrations by parts
are periodic, and the quadratic errors are $O(\varepsilon^2)$. Hence
\begin{equation}
 \varepsilon\,\mathcal L_E(C)
 =\cell{E:(\nabla q_\varepsilon\otimes\nabla q_\varepsilon)}
 -\cell{E:(\nabla R\otimes\nabla R)}+O(\varepsilon^2),
\end{equation}
and it suffices to prove~\eqref{shearmodulus}.

For any lattice $\Lambda'$ of covolume one, let $U'$ be a
magnetic-periodic LLL state with $\cell{|U'|^2}=1$.
The density $q'=|U'|^2$ has Fourier coefficients of modulus
$\e^{-\pi|\gamma|^2/2}$ on the dual lattice. Indeed, by~\eqref{pw} the
coefficient at $\gamma$ is $\e^{-\pi|\gamma|^2/2}\cell{\overline{U'}B_{-\gamma}U'}$.
Since $(\Lambda')^*=J\Lambda'$ for a lattice of covolume one,
$B_{-\gamma}$ is a magnetic translation by a period of $\Lambda'$ and
multiplies $U'$ by a constant phase. For $\Lambda'=\ltri$ this
is~\cite[(2.15)]{crystal}. Parseval gives
\begin{equation}
 \cell{\nabla q'\otimes\nabla q'}
 =4\pi^2\sum_{\gamma\in(\Lambda')^*}\e^{-\pi|\gamma|^2}\,\gamma\otimes\gamma .
\end{equation}
For $\Lambda'=\exp(\varepsilon C)\Lambda$ the dual lattice is
$\exp(-\varepsilon C)\Lambda^*$. Differentiating at $\varepsilon=0$,
\begin{equation}
 \frac{\dd}{\dd\varepsilon}\Big|_{\varepsilon=0}
 \cell{E:(\nabla q_\varepsilon\otimes\nabla q_\varepsilon)}
 =4\pi^2\sum_{\gamma\in\Lambda^*}\e^{-\pi|\gamma|^2}
 \big(2\pi(\gamma\cdot C\gamma)(\gamma\cdot E\gamma)-2\,C\gamma\cdot E\gamma\big).
\end{equation}
On each sixfold orbit the two products average to $|\gamma|^4(C:E)/4$ and
$|\gamma|^2(C:E)/2$, respectively, since the second and fourth angular
harmonics sum to zero. This gives $K_\triangle(C:E)$ with~\eqref{K}. Each
nonzero summand in~\eqref{K} is positive because $|\gamma|^2\ge2/\sqrt3$.

\emph{Restoring the slowly varying envelope.}
Finally use $q=ar$. After integration by parts the cross term
$\int f_\delta aE\nabla a\cdot\nabla(r^2)$ is $o(1)$, because $r^2$ can be replaced by
$b$ against tests of order $\delta^2$, by~\eqref{fit} and averaging. The
pure envelope term gives the second integral in~\eqref{tensor}. In the
first one, replace $a(x/\delta)^2$ by $\rhotf^2$ after~\eqref{maps}. This
costs $O(\delta^4)\norm{B}_1=o(1)$,
since $1-\Omega=O(\delta^4)$. This proves the proposition.
\end{proof}

\subsection{Angular cancellation in the bulk}\label{sec:angularproof}

\begin{proof}[Proof of Proposition~\ref{prop:angularbulk}]
We apply Lemma~\ref{lem:comm} with $L=\delta^{-1}$ and $a_L=1$. On a slightly larger bulk disk
\eqref{commjet} holds with $\|\epsilon\|_2=o(1)$ by the corrected fit
(\ref{in:fit}). The passage from fixed windows to polynomial errors is carried out in
the proof of~\eqref{jet}. In~\eqref{enlarge}, the translates within a
fixed larger bulk disk have $o(1)$ norm by the same input, and the more
distant terms are negligible by the summable weights. Hence the
commutator in~\eqref{amp} costs $o(1)$ by Cauchy--Schwarz for bounded
smooth macroscopic tests; outside the larger disk the projected test has
Gaussian decay.

For the other term use the exact projected equation
\begin{equation}\label{projectedmass}
 2P\mathcal R=(\lambda-\mu_\Omega)p-P(\vout p)
 -P\big((\Vt-\lambda)w+2(\bN(u)-\bN(p))\big).
\end{equation}
The exterior term is exponentially small on the support. In the last
term, $w=\delta^2d_p+O(\delta^3)$ by~\eqref{higher}. The remainder
integrates to $O(\delta)$, and the surviving coefficient, paired with
$p$, has radial cell mean by the covariance of $P,S$ and the averaging
in Appendix~\ref{sec:cellavgs}; its integral against an angular mean-zero
test tends to zero.

Take $\zeta=2F_\delta/(\mu_\Omega-\lambda+2ba)$ on the support of $F_\delta$.
The denominator is bounded below there by~\eqref{multiplier}, and
$\zeta$ still has zero angular mean. Move the multiplier term
in~\eqref{projectedmass} to the left of~\eqref{amp}. The term in
$a^2$ integrates to zero, and~\eqref{scalar} controls the scalar
excess. We are left with~\eqref{angularbulk}.
\end{proof}

\subsection{The stress identity}\label{sec:wardproof}

\begin{proof}[Proof of Proposition~\ref{prop:ward}]
For $\kappa\in\R^2$ put
\begin{equation}
        v_0=J\kappa,\qquad
        k=\delta\kappa,\qquad
        e_k(z)=\exp(2\pi ik\cdot z),
\end{equation}
and $B_kf(z)=\exp(i\pi k\cdot z)f(z+Jk)$.
Here $B_k$ is an operator, not the matrix $B$ of~\eqref{maps}. Since
$B_k$ commutes with $L$, the equation
and its adjoint give
\begin{align}
 0
 &\byeq{EL}{=}
 \av{u,[\Vt,B_k]u}+2C_k(u),
 \label{comm}\\
 C_k(f)
 &=
 \int e_k|f|^2
 \left(
 \bar f\,\e^{\delta\CD_{v_0}}f
 -
 f\,\overline{\e^{-\delta\CD_{v_0}}f}
 \right)\dd z .
 \label{C}
\end{align}
The second term in~\eqref{C} follows by a change of variables, using
$k\cdot Jk=0$, and the translations preserve the form domain, including
the finite trap moment. For fixed $\kappa$ we evaluate both terms
of~\eqref{comm} to order $\delta^2$:
\begin{align}
 \av{u,[\Vt,B_k]u}
 &\byeq{pw}{=}
 -2(1+\Omega)\delta^2
 \int e_k(\delta z\cdot v_0)q\dd z
 +o(\delta^2),
 \label{trap}\\
 2C_k(u)
 &=
 -i\delta^2
 \int e_k(\partial_{v_0}q)(\partial_\kappa q)\dd z
 +o(\delta^2).
 \label{quartic}
\end{align}

\emph{The trap commutator.}
The commutator is
\begin{equation}
        -2(1+\Omega)\delta^2
        \left(
        \delta z\cdot v_0
        +
        \frac{\delta^2|v_0|^2}{2}
        \right)B_k.
\end{equation}
Its cross terms between $p$ and $w$ cost $O_\kappa(\delta^3)$ because
$B_k$ preserves the splitting and $[z_j,P]$ is bounded by the Gaussian
kernel. The $w,w$ term costs $O_\kappa(\delta^4)$ by~\eqref{resid}.

We record the exact projected commutator, which we will use again
in Appendix~\ref{sec:meso}. By~\eqref{translations} and~\eqref{pw},
\begin{equation}
 \e^{-\pi|k|^2/2}P[e_\xi,B_k]P
 =2i\sin(\pi\xi\wedge k)\,\e^{\pi\xi\cdot k}P e_{\xi+k}P.
\end{equation}
Differentiate at $\xi=0$ once for a linear potential and apply
$-\Delta_\xi/(4\pi^2)$ there for $|z|^2$. The term differentiating
both the sine and the real exponential vanishes since $Jk\cdot k=0$.
Thus for $V_c(z)=\vtrap(c+z)$,
\begin{equation}
 \e^{-\pi|k|^2/2}P[V_c,B_k]P
 =-P\big(e_k\,Jk\cdot\nabla V_c\big)P .
\end{equation}
These identities hold on rapidly decreasing LLL fields, and then as forms
by approximation. For $c=0$ they give the leading term in~\eqref{trap}
times $\e^{\pi|k|^2/2}$. The factor can be dropped since, by the radial
limiting density and the trap moment,
\begin{equation}
 \delta^2\int e_k(\delta z\cdot v_0)q\dd z
 \longrightarrow
 \int \e^{2\pi i\kappa\cdot x}(x\cdot J\kappa)\rhotf(x)\dd x=0 .
\end{equation}
The last integral vanishes by reflection across the $\kappa$-axis.

\emph{The quartic commutator.}
In~\eqref{quartic} we may replace $u$ by $v$ from~\eqref{wdec} at cost
$O_\kappa(\delta^3)$. Terms at least quadratic in $\xi$ are
$O(\delta^4)$ by~\eqref{resid}. For terms linear in $\xi$, move every
translation off $\xi$ by a change of variables; the other three factors
are smooth and have a Taylor expansion in the translation length. The
constant term is zero, and the linear term is the variation of $\int e_k|v|^2\partial_{v_0}|v|^2=0$
at fixed $e_k$, hence also zero. The second-order remainder in $L^2$ is $O(\delta^2|v_0|^2\delta^{-1})$
by the derivative bounds after~\eqref{wdec}. Pairing with $\xi$ proves
the assertion.

For a smooth field $f$ set $j_{v_0}(f) = \Imm(\bar f\CD_{v_0}f)$.
In~\eqref{C} the term of first order integrates to zero and the
second-order term equals
\begin{equation}\label{second}
 -i\delta^2
 \int e_k\,
 \partial_{v_0}|f|^2\,
 j_{v_0}(f)\dd z .
\end{equation}
This follows by integrating $\Imm(\bar f\CD_{v_0}^2f) = \partial_{v_0}j_{v_0}(f)$
by parts.

At $f=v$, the linear response in $\delta^2d_p$ of the integrand in
\eqref{second} has zero cell mean, being quadratic in $v_0$, invariant
under sixfold rotations and odd under conjugated reflection. Hence
replacing $v$ by $p$ in~\eqref{second} costs $o_\kappa(\delta^2)$. For
$p$, $j_{v_0}(p)=\tfrac12\partial_\kappa q$.

The terms of degree three and four may use $p$ directly, since each
occurrence of $\delta^2d_p$ costs a further factor $\delta^2$. The cubic
term is
\begin{equation}\label{third}
 \frac{\delta^3}{3}
 \int e_kq\,\Ree(\bar p\CD_{v_0}^3p)
 =
 \frac{\delta^3}{2}
 \int e_k\,\partial_{v_0}q\,|\CD_{v_0}p|^2 .
\end{equation}
Use
\begin{equation}
 2\Ree(\bar p\CD_{v_0}^3p)
 =
 \partial_{v_0}^3q
 -
 3\partial_{v_0}|\CD_{v_0}p|^2
\end{equation}
and integrate by parts. Since $|\CD_{v_0}p|^2 = (|v_0|^2/4)(\Delta q+4\pi q)$,
the $q$ term drops out, and
\begin{equation}\label{cubic}
 \int e_k\,\partial_{v_0}q\,\Delta q
 =
 -2\pi i\delta
 \int e_k(\partial_{v_0}q)(\partial_\kappa q).
\end{equation}
The last integral times $\delta^2$ tends to zero by the scalar second
moment tensor of the cell.

The fourth-order term involves $q\Imm(\bar p\CD_{v_0}^4p)$,
whose cell mean vanishes by the same rotation and reflection argument as
for~\eqref{second}. The integrated remainder is $O(\delta^5|\kappa|^5\delta^{-2})$
by the derivative bounds. This proves~\eqref{quartic}.

\emph{Fourier inversion.}
Divide~\eqref{comm} by $\delta^2$, multiply by $\widehat g(\kappa)$ and
integrate. The errors have fixed polynomial bounds in $|\kappa|$: for the
trap, use the exponential formula only on $|\delta\kappa|\le1$, and
elsewhere, where $\delta^{-2}\le|\kappa|^2$, the original commutator and
the trap moment. Dominated convergence therefore applies.

The symbol of $\Et(J\nabla g)$ is $-4\pi^2 \sym(J\kappa\otimes\kappa)\widehat g$,
while $x\cdot J\nabla g=-\partial_\theta g$.
Fourier inversion in~\eqref{trap}--\eqref{quartic} gives
\eqref{physicalstress}.
\end{proof}

\section{Proofs for the fitting estimate}\label{sec:rateproofs}

This appendix proves Lemma~\ref{lem:upper} and
Propositions~\ref{prop:fourier} and~\ref{prop:rate}. Appendices~\ref{sec:lowhigh}
and~\ref{sec:cancel} complete the squares and evaluate their error terms; the result
is~\eqref{Rbound}. Appendix~\ref{sec:residuals} shows that the positive squares control
the filtered residuals. Appendix~\ref{sec:localest} first records the local
estimates on windows used throughout.

\subsection{Local estimates on windows}\label{sec:localest}

\emph{First-jet approximation.}
On a window centered at $z$ one can replace $\tau_zp(t)$ by
\begin{equation}\label{jet}
        \sqrt{a(z)}(1+\beta_z t)\Phi_z(t)
\end{equation}
at a cost $C\sqrt{a(z)}e^\sharp(z)(1+|t|)^N$
for a fixed $N$. It suffices to check this for
$|t|\le\dep(z)/4$, since the polynomial and $\dep^{-2}$ handle the
complement. For centers separated by $j$ in this range the two slope
corrections, recentered and rephased, differ by $C(1+|j|)^2/\dep^2$
on a fixed window. This follows by Taylor expansion of $\log a$ as in the
change of center in~\cite[(5.9)]{crystal}, with the local derivative
scale $\dep^{-1}$ in place of $\delta$.

Compare the minimizing triangular fields on adjacent windows by
\cite[Lemma~2.8]{crystal} and sum along the chain of windows. The loss from
the reciprocal weights in~\eqref{enlarge} is polynomial. Cauchy estimates
give this bound also for fixed centered derivatives on smaller windows.

The estimates apply equally to a continuum of centers, by averaging over
a small disk to control a smaller-window supremum. In the sequel we use a
slightly smaller window when passing from integrals to face or unit-square
errors.

\emph{Averaging slowly varying coefficients.}
We shall repeatedly replace local expressions evaluated on the slowly
modulated field by their triangular cell averages. We record the form of
this averaging principle needed below.

Suppose a local scalar expression is a translation-covariant quartic
product, integrated against rapidly decreasing kernels in the relative
variables. Its evaluation on a triangular field is periodic. A first jet
as in~\eqref{jet} gives the constant-profile term and a term linear in the
slope. If the kernels are invariant under simultaneous inversion, the mean
of this linear term vanishes after centering the reference zero at the
origin. For the part linear in the evaluation position one uses a
smoothing kernel rather than averaging over a fixed parallelogram.

More precisely, convolve the expression in its center with a real even
Schwartz kernel $K$ whose transform is one near zero and supported
strictly below the first reciprocal radius. A periodic function is then
replaced by its mean, and a coordinate times a periodic function by that
coordinate times its mean, since all first derivatives of $\wh K$ vanish
on the reciprocal lattice. In a translated triangular field the linear
jet splits into the coordinate of the center times a periodic term and a
periodic first relative moment. The latter has zero mean by inversion.
This proves the assertion at every shift.

Moving $K$ from a smooth weight to the expression costs at most the
integral of $Ca^2\dep^{-4}$
for weights with derivatives of order $j$ bounded by
$C_j\dep^{-2-j}$, using the second-order Taylor remainder and the rapid
tail. All uses are a fixed distance from the edge or involve a cutoff to
zero on $\dep<\dep_0$. Terms from bounded-width strips cost $O(\delta)$.

Thus a coefficient of order $\dep^{-2}$ requires only the triangular
mean, with total error $O(\delta+\sqrt{\delta E})$.
For a coefficient of order $\dep^{-3}$ and an odd kernel the leading mean
is zero and the same bound applies. The estimates follow
from~\eqref{errors} and
\begin{equation}
        \int_{\dep>\dep_0}a^2\dep^{-4}=O(\delta).
\end{equation}
They remain valid for complex products by taking real and imaginary
parts, and for families summed with rapidly decreasing seminorms.

\subsection{The upper bound}

\begin{proof}[Proof of Lemma~\ref{lem:upper}]
Let $p_0$ be $P(\sqrt a\,\utri)$ normalized to mass $N$, where
$\utri$ is the triangular field of~\cite[(2.11)]{crystal}.
Taking $\chi=0$ in~\cite[Proposition~3.1]{crystal} gives $D_a(p_0)=O(\delta)$ and $\int\vout|p_0|^2=O(\delta)$.
We now include the contribution of the higher Landau levels at
the same precision.

Write $\mathcal Q(v)=\av{\bN(v),S\bN(v)}$ and let $u_0$ be
$p_0-2\delta^2S\bN(p_0)$ normalized to mass $N$. We use the error
bounds in the proof of~\cite[Proposition~3.3, Step~3]{crystal}, since the
displayed remainder in~\cite[(3.39)]{crystal} is only $o(1)$. The square
in~\cite[(3.37)]{crystal} vanishes for this correction, the trap cross
term is $O(\delta)$ by~\cite[(3.12), (3.36)]{crystal}, the quadratic trap
term and the quartic remainder are $O(\delta^2)$, and by orthogonality
the squared normalization factor is $1+O(\delta^4)$, which changes the
energy by $O(\delta^2)$. Thus $\G(u_0)=-4\delta^2\mathcal Q(p_0)+O(\delta)$.
Comparing $\G(u)\le\G(u_0)$ with the lower bound in
\cite[(3.38)]{crystal} gives
\begin{equation}\label{relaxed}
 D_a(p)+\int\vout q
 \le 4\delta^2\big(\mathcal Q(p)-\mathcal Q(p_0)\big)+C\delta .
\end{equation}
By~\eqref{relaxed} it suffices to bound the difference of the two
relaxation terms, using the integrable resolvent kernel
of~\cite[(3.32)]{crystal}. In the interior, replacing $p$ by its
frozen triangle in
$\delta^2\Ree\big(\overline{|p|^2p}\,S(|p|^2p)\big)$
costs $C\delta^2\int a^3(e^\sharp+\dep^{-1}) \le C\delta(1+\sqrt E)$
by~\eqref{errors}. The averaging kernel of Section~\ref{sec:localest} replaces the
periodic value by its cell mean, which does not depend on shift or
orientation since $S$ commutes with magnetic translations and rotations.
For $p_0$ the window error after division by $\sqrt a$ is
$O(\dep^{-1})$ by~\cite[(C.2), (C.5), (C.21)]{crystal}, so the common
mean cancels in~\eqref{relaxed}.

On $\dep<-1$ the uniform bounds for $p$ and $S\bN(p)$ and the
inequality $\vout\ge c\delta$ bound the exterior contribution by $C\delta^2\int_{\dep<-1}q \le C\delta\int\vout q=O(\delta)$
using~\cite[(4.21)]{crystal}. The trial satisfies the same bound by
\cite[Proposition~3.1]{crystal}. In a strip of bounded width use
\eqref{point} and~\cite[(C.3)]{crystal}. This proves~\eqref{upper}.
\end{proof}

\subsection{The low and high squares}\label{sec:lowhigh}

Since $W$ may grow, Schwartz bounds are used only for $H$. Put
$A=G^{-1/2}\wh q$; then $|A(k)|\le\|p\|_2^2$ by~\cite[(2.25)]{crystal},
a bound that need not be uniform in $\delta$.

\emph{The low-frequency square.}
Let $\chi_0^2+\chi_1^2=1$ be smooth radial cutoffs, with $\chi_0=1$ near
zero and supported strictly below the first contact, and take $\theta=1$
near zero supported where $\chi_0=1$. Put
\begin{equation}\label{split}
 Z_0=\chi_0\sqrt W\,\wh q-b\,\theta\,\wh a/\sqrt W,\qquad
 h=\chi_1^2H,\qquad
 c_0=\tfrac14\Delta W(0).
\end{equation}
Completing the low square gives
\begin{equation}\label{low}
 D_a(p)
 \bytwo{quartfour}{split}{=}
 \norm{Z_0}_2^2+\int h|A|^2+
 \frac{c_0}{4\pi^2}\int|\nabla a|^2+O(\delta).
\end{equation}
For the edge commutator use the bound~\cite[(3.17)]{crystal} for
$a-\check\theta*a$, of size $C_N\delta(1+|\dep|)^{-N}$,
and~\eqref{point}. The scalar multiplier error is bounded by $C\int |k|^2\min(|k|^2,1)|\wh a|^2=O(\delta)$.
This follows by averaging squared differences of $\nabla a$ over
translations in the unit ball: inside the common disk the gradient
changes by $O(\delta^2)$, and the symmetric difference has area
$O(\delta^{-1})$ with gradients $O(\delta)$.

\emph{Localization near the contact circles.}
Localize $A$ in unit frequency windows: choose real smooth
$\psi_j(k)=\psi(k-j)$, with $\psi$ even and of bounded support and
$\sum_{j\in\zz^2}\psi_j^2=1$, and set $\wh f_j=\psi_jA$. Despite the
growing inverse Gaussian, each $f_j$ is local, with polynomial losses in
$j$.

Apply the opposite magnetic translations in~\cite[(2.26)]{crystal}
with both fields equal to $p$. This gives
\begin{equation}
 \mathcal F\!\left[(\tau_{-Jj/2}p)\overline{\tau_{Jj/2}p}\right](k)
 =G(k)^{1/2}A(k+j).
\end{equation}
Modulation by $\e^{2\pi i j\cdot z}$ shifts the argument to $k-j$.
The two magnetic phases contribute $\e^{-i\pi j\cdot z}$, so
$\e^{i\pi j\cdot z}p(z-Jj/2)\overline{p(z+Jj/2)}$ has transform
$G(k-j)^{1/2}A(k)$. Multiplying by $\psi_j(k)G(k-j)^{-1/2}$ yields
\begin{equation}\label{windows}
 f_j=
 \big(\psi_j(k)\exp(\pi|k-j|^2/2)\big)^\vee*
 \left[
 \e^{i\pi j\cdot z}
 p(z-Jj/2)\overline{p(z+Jj/2)}
 \right].
\end{equation}
The kernel has a common Schwartz majorant, and a magnetic translation of
$p$ translates the bracket. Hence $\norm{f_j}_2\le C\delta^{-1}$, and
$|f_j(z)| \le C\delta(1+|\dep(z)|+|j|)$ near the disk and, by the global
sup bound, everywhere.

\emph{Choosing the correction at the contact circles.}
The correction must reproduce the Hessian of $h$ at each contact. Choose
a smooth even cutoff $\omega$ supported
in $(-1,1)$ and equal to one near zero. For each positive contact radius
$r$ put $t_r=|k|-r$ and $\ell_r=c/(1+r)$. The integer condition on
$r^2$ allows us to choose $c>0$ so that these annuli are disjoint
and $\chi_1=1$ on them. Away from the circles set
\begin{equation}\label{contactX}
 X(k)=\sum_r\omega(t_r/\ell_r)\frac{k}{|k|t_r},
 \qquad F=hX,\qquad K=hXX^t ,
\end{equation}
with $X=0$ near zero. The last two symbols extend smoothly, $F$ is odd,
$K$ is even and symmetric, and at every contact
\begin{equation}\label{major}
           \partial_lF_i=K_{il}=\tfrac12\partial_{il}h .
\end{equation}
Indeed, on the annulus write $h=t_r^2 A_r(t_r)$ and $n=k/|k|$, so that
$F=\omega t_r A_r n$ and $K=\omega^2 A_r nn^t$. By the integral Taylor
formula, $A_r$ and its derivatives decay faster than any power of $r$,
while differentiating the cutoff costs only powers of $1+r$; hence $F$
and $K$ are Schwartz.

\emph{The high-frequency squares.}
Recall the field $v$ of Section~\ref{sec:squares}. Its
derivatives of order $l$ are bounded by $C_l\dep^{-1-l}$
on its support. Define
\begin{equation}\label{bigres}
 Y_j=\sqrt h\,\wh f_j+
 \frac{i}{2\pi}\sum_i\frac{F_i}{\sqrt h}\widehat{v_i f_j},
 \qquad
 \mathcal Y^2=\norm{Z_0}_2^2+\sum_j\norm{Y_j}_2^2 .
\end{equation}
With $D_z=\nabla/(2\pi i)$
and summation over coordinate indices, expansion gives
\begin{align}
 \int h|A|^2
\byeq{contactX}{=} {}&
 \sum_j\norm{Y_j}_2^2
 -\frac{i}{2\pi}
 \sum_j\langle f_j,[F_i(D_z),v_i]f_j\rangle
 \notag\\
 &-
 \frac1{4\pi^2}
 \sum_j
 \langle v_i f_j,K_{il}(D_z)(v_l f_j)\rangle .
 \label{estimate}
\end{align}
Here $F/\sqrt h=0$ on $\{h=0\}$; this quotient is bounded, and its
tensor square equals $K$ almost everywhere, which gives the last term.

\subsection{Evaluation and cancellation of the error terms}\label{sec:cancel}

The two error terms in~\eqref{estimate} are not separately negligible,
but their leading triangular averages add up to exactly minus the
gradient term in~\eqref{low}. This cancellation leaves a lower bound by
the positive squares.

Use the midpoint $z$ and the difference $t$ of the two arguments of
each kernel, and write $f_j^\pm=f_j(z\pm t/2)$,
$v^\pm=v(z\pm t/2)$. The commutator contains $v_i^--v_i^+$.
In the quadratic term the symmetry of $K$ allows us to symmetrize the
two factors of $v$. For $|t|\le\dep(z)/2$, sufficiently far inside,
\begin{align}
 v_i^--v_i^+&=-t_l\partial_l v_i(z)+O(|t|^3\dep^{-4}),\\
 \tfrac12(v_i^+v_l^-+v_l^+v_i^-)
   &=v_i(z)v_l(z)+O(|t|^2\dep^{-4}).
\end{align}
In particular all terms of order $\dep^{-3}$ cancel before averaging.
For a symbol $m$ define
\begin{equation}
 \mathcal B_j(m)(z)
   =\int\overline{f_j^+} f_j^-\,\check m(t)\dd t .
\end{equation}
Since $-t_l\check F_i(t)$ has symbol $(2\pi i)^{-1}\partial_lF_i$,
the two correction terms in~\eqref{estimate} together equal
\begin{equation}\label{correction}
 -\frac1{4\pi^2}\sum_j\int
 \left[(\partial_l v_i)\mathcal B_j(\partial_l F_i)
            +v_i v_l\mathcal B_j(K_{il})\right]\dd z+O(\delta).
\end{equation}

To check the summation, remove $\e^{2\pi i j\cdot z}$ from $f_j$ in
\eqref{windows}. The resulting function and every fixed number of its
derivatives are bounded by $C_m\delta(1+|\dep(z)|+|j|)$, by moving
the derivatives to the fixed window kernel. The product
$\overline{f_j^+}f_j^-$ now carries the factor $\e^{-2\pi i j\cdot t}$.
Integration by parts in $t$ gives arbitrary decay in $j$, absorbing
the polynomial losses from the fields. On $|t|\le\dep/2$ the
differentiated Taylor remainders still have the factor $\dep^{-4}$
with polynomial losses in $t$. For larger $|t|$ use the rapid decay
of the kernels. Outside the disk a nonzero term requires
$|t|\ge 2|\dep|$, since $v$ vanishes there. Thus the integrated
kernel remainder at $z$ in window $j$ is bounded by
\begin{equation}
 C_N(1+|j|)^{-N}\delta^2
 \begin{cases}
 (1+\dep)^{-2},&\dep\ge0,\\
 (1+|\dep|)^{-4},&\dep<0 .
 \end{cases}
\end{equation}
This includes the bounded transition strip; since strips of unit width
have area $O(\delta^{-1}+|\dep|)$, the total is $O(\delta)$. The same
integrations apply to the first-jet expansion of the leading terms,
since after removal of the oscillation all derivatives can again be
placed on the window kernel in~\eqref{windows}, also for the error
in~\eqref{jet}. This justifies summing before averaging.

To evaluate~\eqref{windows} on a triangular field $\Phi$, we must
first extend the identity beyond $L^2$. Write
$\Phi(z)=\e^{-\pi|z|^2/2}F(z)$ and for $0<r<1$ put
\begin{equation}
 \Phi_r(z)=\e^{-\pi|z|^2/2}F(rz)
          =\e^{-\pi(1-r^2)|z|^2/2}\Phi(rz).
\end{equation}
These $L^2$ fields are uniformly bounded and converge locally to
$\Phi$. Since $\psi_jG^{-1/2}$ is smooth and compactly supported and the
convolution kernel on the right is Schwartz, both sides
of~\eqref{windows} pass to the limit in tempered distributions for each
fixed $j$. Thus for $q_\triangle=|\Phi|^2$ the coefficient
of $f_j$ at a reciprocal vector $\gamma$ is $\psi_j(\gamma)G(\gamma)^{-1/2}(q_\triangle)_\gamma$.
Its modulus is $|\psi_j(\gamma)|$ by~\cite[(2.15)]{crystal}.

The frozen cell mean of $\overline{f_j^+} f_j^-$ is consequently
$\sum_\gamma|\psi_j(\gamma)|^2\e^{-2\pi i\gamma\cdot t}$.
Both symbols in~\eqref{correction} are even, and inversion pairs
the windows $j,-j$. Applying the averaging rule following~\eqref{jet}
at the midpoint costs $O(\delta+\sqrt{\delta E})$.
Since $\sum_j\psi_j^2=1$, both cell mean tensors sum, by~\eqref{major},
to the same scalar matrix
\begin{equation}
 \sum_{\gamma\ne0}\tfrac12D^2h(\gamma)
 =
 \tfrac12\sum_r c_r\kappa_r\,I
 \estby{\cite[Lemma~4.2, (4.15)]{crystal}}{=}
 -c_0I
\end{equation}
by sixfold symmetry and the cancellation of the shell curvatures in
Part~I. Here
\begin{equation}
        c_r=\sum_{|\gamma|=r}G(\gamma),
        \qquad
        \kappa_r=W_{\rm rad}''(r)/2.
\end{equation}
The zero frequency contributes nothing.

Thus~\eqref{correction} is
\begin{equation}
 \frac{c_0}{4\pi^2}
 \int a^2(\Div v+|v|^2)
 +O(\delta+\sqrt{\delta E})
 \estby{integration by parts}{=}
 -\frac{c_0}{4\pi^2}
 \int|\nabla a|^2
 +O(\delta+\sqrt{\delta E}) .
\end{equation}
Indeed, $\int a^2\Div v=-2\int a\nabla a\cdot v$, and where
$v=\nabla\log a$ the two integrands sum to $-|\nabla a|^2$; the
remaining strip has bounded width and contributes $O(\delta)$.

This cancels the negative gradient term in~\eqref{low}. Combining
\eqref{upper}, \eqref{low} and~\eqref{estimate} therefore gives
\begin{equation}\label{Rbound}
 \mathcal Y^2+\int(\Vt-\mu_\Omega)_+q
 \bytwo{upper}{estimate}{\le}
 C(\delta+\sqrt{\delta E}) .
\end{equation}
Thus all the positive Fourier squares are small at the surface-energy
scale, modulo the still unknown fitting error $E$.

\subsection{The filtered residuals}\label{sec:residuals}

Let $m$ be as in Proposition~\ref{prop:fourier} and $R_m$ as in~\eqref{test}.
We show
\begin{equation}\label{testbound}
 \int_{\dep>3\dep_0}|R_m|^2
 \byeq{bigres}{\le}
 C_m(\mathcal Y^2+\delta),
\end{equation}
one frequency region at a time. Since $R_m$ is linear in $m$,
we may split $m$ by a finite smooth partition of unity and use the
same notation for each piece. Each piece still vanishes on the contact
circles.

Choose the piece containing the origin with support in a neighborhood
where $\theta=\chi_0=1$. There
\begin{equation}
 \frac{m}{\sqrt W}Z_0=m\wh q-\frac{bm}{W}\wh a .
\end{equation}
Since $b/W-1=O(|k|^2)$, the scalar bound following~\eqref{low} gives
$\|m(D_z)(q-a)\|_2\le C_m(\mathcal Y+\sqrt\delta)$, and likewise
for each $\partial_i m$.
Taylor expansion of the convolution on $a$ gives
$m(0)a+(2\pi i)^{-1}\nabla m(0)\cdot\nabla a$ with remainder
$O_m(a\dep^{-2})$ in the interior. There $av=\nabla a$, so
\begin{equation}
 \frac{i}{2\pi}v\cdot(\nabla m)(D_z)a
 =\frac{i}{2\pi}\nabla m(0)\cdot\nabla a+O_m(a\dep^{-2}).
\end{equation}
The two linear terms cancel.

On any compact patch $K$ away from zero with $\chi_0>0$,
the factor $\chi_0\sqrt W$ is bounded below by a positive constant.
By~\eqref{split} and the scalar bound following~\eqref{low},
\begin{equation}
 \|\wh q\|_{L^2(K)}
 \le C_K\big(\|Z_0\|_2+\|\wh a\|_{L^2(K)}\big)
 \le C_K(\mathcal Y+\sqrt\delta).
\end{equation}
This controls both multipliers in~\eqref{test} for $m$ supported in $K$,
including where $\theta$ varies and $\chi_0=1$.

For the remaining pieces choose compact patches where $\chi_1>0$ and
$l_j=\psi_j G^{-1/2}$ is nonzero. For $m$ supported there and vanishing
on the contacts, multiply $Y_j$ by $m/(l_j\sqrt h)$.
By~(\ref{in:weight}), $\sqrt h\asymp |t_r|$ near each contact
circle on the patch. Since $m$ vanishes there, this multiplier is bounded
and $mX_i/l_j$ extends smoothly across the circle.
Commuting $v_i$ past this last convolution gives
\begin{equation}\label{filtered}
 \left\| m(D_z)q+\frac{i}{2\pi}v_i(mX_i)(D_z)q\right\|_{L^2(\dep>3\dep_0)}
 \le C_m(\mathcal Y+\sqrt\delta).
\end{equation}
Indeed, the commutator uses a first derivative of $v$, so the pointwise
error is $O_m(a\dep^{-2})$ plus a rapidly decreasing strip tail of size
$O_m(\delta)$. Its $L^2$ norm is $O_m(\sqrt\delta)$
since $\int_{\dep>2\dep_0}a^2\dep^{-4}\le C\delta$ and
a strip of unit width has area $O(\delta^{-1})$.

For each $i$ the smooth symbol $m_i=\partial_i m-m X_i$ again vanishes
on the contacts. Near a circle write $m=t_r\widetilde m$ and use
$X=\nabla t_r/t_r$ there. Apply~\eqref{filtered} to $m_i$ and multiply
by $v_i$. The term $v_i v_l(m_iX_l)(D_z)q$ has interior norm at most
$C_m\|a\dep^{-2}\|_{L^2(\dep>3\dep_0)}+O_m(\sqrt\delta)
=O_m(\sqrt\delta)$, by the local bound on $q$ and rapid kernel decay.
This supplies the missing part of $\nabla m$ in~\eqref{test}.
The patches above cover $\supp m$ since
$\chi_0^2+\chi_1^2=1$ and $\sum_j\psi_j^2=1$. Summing over the finite
partition proves~\eqref{testbound}. All convolution estimates here
follow by splitting at $|t|=\dep/2$ as above.

Together with~\eqref{Rbound}, the bound~\eqref{testbound} proves
Proposition~\ref{prop:fourier}.

\subsection{Proof of Proposition~\ref{prop:rate}}

\begin{proof}[Proof of Proposition~\ref{prop:rate}]
Suppose now that $E/\delta\to\infty$
along a subsequence. Then $\delta+\sqrt{\delta E}=o(E)$,
so~\eqref{Rbound} and~\eqref{testbound} give $\int_{\dep>3\dep_0}|R_m|^2=o(E)$
for each fixed $m$.

Sample the center with density proportional to $a^2e^2$ on
$\dep>3\dep_0$; the excluded strip costs only $O(\delta)$, so the
normalizing integral is $E(1+o(1))$. Since also
$\int_{\dep>3\dep_0}a^2\dep^{-4}=O(\delta)$, we can choose centers along a subsequence such that
\begin{equation}\label{selection}
 \dep^{-2}=o(e),\qquad
 R_m\bytwo{Rbound}{testbound}{=}o(ae),\qquad
 e(z+j)\le C(1+|j|)^6e(z)
 \quad(|j|<\dep/3).
\end{equation}
Here $j\in\Z^2$, and $m$ runs through a countable dense family, in the
smooth topology on each compact frequency set, of the tests specified
below. For the first two assertions the expectations of the squared
normalized errors tend to zero, and a diagonal choice treats the whole
family. For the last, the expectation of the sum of the squared ratios
with weights $(1+|j|)^{-12}$ is bounded, by translation of $a^2$ on
$|j|<\dep/3$, and Markov's inequality selects the centers. In
particular $\dep\to\infty$.

The corrected field in~\eqref{defe} has density
$q_z^{\rm corr}(t)=q(z+t)\bigl(1-v(z)\cdot t+|\beta_zt|^2\bigr)/a(z)$. With our Fourier convention,
$(\partial_i m)^\vee(t)=-2\pi i t_i\check m(t)$. Consequently
\begin{equation}
 (m(D)q_z^{\rm corr})(0)-m(0)
   =a(z)^{-1}R_m(z)+O_m(\dep^{-2})=o(e).
\end{equation}
The remainder comes from $|\beta_z t|^2$ and the pointwise bound
following~\eqref{rate}. We use two families of tests,
\begin{equation}
 m=\eta M,\quad M(k)=\e^{2\pi i(\Imt)|k|^2}-1,\quad
 \eta\in C_c^\infty(\R^2),\qquad
 \text{and}\qquad m\in C_c^\infty(B_d).
\end{equation}
These tests give the last two conditions
in~\cite[(5.18)]{crystal} after linearization. Testing against $\eta M$
is essential because a distribution supported on a contact circle may
contain normal derivatives of a measure on that circle.

The density bound above is polynomial in $t$, uniformly in the selected
centers, so the tests pass to every locally smooth limit $\Phi$ of the
corrected fields:
\begin{equation}
 M\widehat{|\Phi|^2}=0,\qquad
 \widehat{|\Phi|^2}\big|_{B_d}=\delta_0 .
\end{equation}
Here $\delta_0$ is the unit point mass at zero. The first identity
gives a multiple of a triangular field by~(\ref{in:rigidity}),
and the second fixes its mean square at one. Thus $e\to0$.

Now subtract a closest triangular field $\Phi_z$ and divide the
field difference by $e$. The
comparison of overlapping windows used in~\eqref{jet}
and~\eqref{selection} gives a polynomial bound on the resulting fields,
also outside $|t|\le\dep/4$ by $1/e=o(\dep^2)$.
Take a subsequence on which $\Phi_z\to\Phi_*$ and the normalized
difference converges locally smoothly to $v_*$. Subtract the exact
tests for $|\Phi_z|^2$ and divide by $e$; by the polynomial bound the
quadratic remainder vanishes on Schwartz tests. Thus for
$\dot q=2\Ree(\overline{\Phi_*}v_*)$ we have
$M\widehat{\dot q}=0$ and $\widehat{\dot q}|_{B_d}=0$.
The second part of~(\ref{in:rigidity}) now makes $v_*$ tangent to the orbit. Moving the
reference point by $e$ times that tangent vector contradicts minimality of
the fit, exactly as in the proof of~\cite[Lemma~5.2]{crystal}.

This contradiction shows that $E=O(\delta)$. Combining this with
\eqref{Rbound} gives $E+\int(\Vt-\mu_\Omega)_+q\le C\delta$,
and proves Proposition~\ref{prop:rate}.
\end{proof}

\section{Proofs for the mesoscopic estimates}\label{sec:mesoproofs}

We prove Lemma~\ref{lem:box} and Proposition~\ref{prop:middle}
of Section~\ref{sec:middle}, then use these estimates to prove
Proposition~\ref{prop:A} of Section~\ref{sec:divoutline}.

\subsection{Proof of Lemma~\ref{lem:box}}

\begin{proof}
\emph{Removing the poorly fitted cells.}
Take a smooth partition of unity on unit squares with bounded overlap
and uniformly bounded derivatives. Mark a square if
$\int_{Q^+}e^2>\kappa^2$, where $Q^+$ contains the support of its
partition function and a fixed margin, and $\kappa>0$ is a small fixed
constant. There are at most $C\mathcal E$ marked squares. Replacing
$\chi$ by its product $\widetilde\chi$ with the sum of the unmarked
partition functions costs $O(A_R^2\mathcal E)$ by the pointwise bound.
The extra derivatives are bounded and supported on a set of area
$O(\mathcal E)$ even after a fixed enlargement.

On each unmarked support one can choose a center in $Q^+$ with small
fitting error. The window in~\eqref{defe} covers that support and
several neighboring stars. By the local argument of
\cite[Section~5.3, Step~1]{crystal}, simplicity of the zeros and
the strict Delaunay inequalities give a triangulation there, with
the same faces of projected zeros on overlaps. Use a fixed reference lattice
and label each such patch by its elementary triangles.

\emph{Independence of the labeling.}
Two orientation-preserving choices of reference coordinates on a
common face differ by $y\mapsto Oy+\ell$, with $O$ a rotation through
a multiple of $\pi/3$ and $\ell$ a lattice period. Let $R_0$ be the
reference density centered at a lattice site. On a face $T$ put
$A=\nabla y$, $l=\log R_0$ and
\begin{equation}
 \eta=\log(q/a)-l(y),\qquad
 F=\nabla\log(q/a)-\adj A\,\nabla l(y).
\end{equation}
These are independent of the labeling since $\adj(OA)O=\adj A$.
The same holds for $\Phi(y)$ and $\adj A\,\nabla\Phi(y)$ for any
periodic sixfold-invariant $\Phi$. On each pair of neighboring faces
choose labels that agree across their common side. The normal fluxes
then match, and a consistent labeling on each vertex star gives the
same cancellation of point masses as in~\eqref{flux}. Thus
\eqref{flux} and~\eqref{avg} hold throughout the retained region
without choosing a single labeling there.

For each retained face choose a fixed neighborhood $T^+$ and write
\begin{equation}\label{smoothbox}
 b_T=\left(\int_{T^+}e^2\right)^{1/2}+R^{-2},
 \qquad \sum_T b_T^2\le C(\mathcal E+S_0/R^4).
\end{equation}
The fit on a smaller window is controlled by $Cb_T$ by change of
center as in Section~\ref{sec:rate}. Matching the three vertices
therefore gives $\dist(A,SO(2))\le Cb_T$. In a frame rotated to that
fit, the proof of~\eqref{fit}--\eqref{fluxone} gives
$\|\eta\|_{\infty,T}+\int_T(|\nabla\eta|+|F|)\le Cb_T$.
The sum in~\eqref{smoothbox} uses bounded overlap of $T^+$.

\emph{The scalar cancellation.}
Set $\psi=\widetilde\chi(a/A_R)^2$ and $F_b(s)=s^2-2bs+b$.
On each face,
\begin{equation}
 F_b(q/a)=F_b(R_0(y))+R_0(y)F_b'(R_0(y))\eta+O(b_T^2).
\end{equation}
Both periodic coefficients are even, sixfold-invariant and of zero
mean. The same symmetries hold for their mean-zero Poisson potentials.
We can therefore apply Lemma~\ref{lem:faces} with
$L=R$, $N_f\le CS_0$, logarithmic error $\eta$ and $d_T\le Cb_T$.
Terms involving extra cutoff derivatives cost $O(\mathcal E)$ by the
uniform local bounds on the $O(\mathcal E)$ faces meeting their support.

In~\eqref{celllog}, $\|K_A\|\le Cb_T$. Freeze $\psi$ on the face
at cost $Cb_T/R$ outside the exceptional cutoff region.
The symmetric part of $\nabla\Phi\otimes\nabla l$ has the same
mean on each reference triangle as on a full cell by inversion,
and this mean is scalar by sixfold symmetry. Its contraction with
$K_A$ costs only $Cb_T^2$, since
\begin{equation}
 \tr K_A=(A_{11}-A_{22})^2+(A_{12}+A_{21})^2\le C b_T^2.
\end{equation}
This proves~\eqref{box} by~\eqref{smoothbox} and Cauchy--Schwarz.
\end{proof}

\subsection{Proof of Proposition~\ref{prop:middle}}

\begin{proof}
\emph{The choice of depth.}
Any choice $\dep_\delta=\delta^{-\varkappa}$ with
$1/2<\varkappa<2/3$ would do. The lower bound gives
$\delta/t_\delta^2=\delta^{2\varkappa-1}\to0$ below. The upper bound gives
$\delta\dep_\delta^{3/2}=t_\delta^{3/2}\delta^{-1/2}=\delta^{1-3\varkappa/2}\to0$,
which is what the intermediate bands, the sharp cutoff in~\eqref{stress}
and~\eqref{boundaryW} require. We take $\varkappa=3/5$, so that this
power is $\delta^{1/10}$.

\emph{The triangulation.}
On $\dep>\dep_\delta/2$
the unweighted squared corrected fitting error is bounded by $C\delta/t_\delta^2=o(1)$.
By the smaller-window estimate following~\eqref{jet}, this
integral bound makes the corrected fit uniformly small on every window in
this region.
Hence the arguments for local zeros, consistent development of the
triangulation and geometric rigidity from
\cite[Section~5.3]{crystal} apply throughout this entire disk.
Indeed, the change-of-center errors are $O(\dep^{-2})$, while
\begin{equation}
        \int_{\dep>\dep_\delta/2}\dep^{-4}
        \le
        \frac{C}{\delta\dep_\delta^3}
        =
        o(1).
\end{equation}
All triangle shapes are therefore uniformly controlled by the same
normalized-window estimates.

\emph{The weighted strain bound.}
For $\dep_\delta/2\le R\le T/2$ the disk $\{\dep>R\}$ contains the
central half disk. The face estimate in~\cite[(5.20)--(5.22)]{crystal}
and $a\ge c\delta R$ give
\begin{equation}
 \int_{\dep>R}\dist(\nabla y,SO(2))^2
 \le C\int_{\dep>R}\big(e^2+\dep^{-4}\big)
 \le \frac{C\delta}{(\delta R)^2}.
\end{equation}
Here $\dep^{-4}$ is the square of the slope remainder in
$b_T$, see~\eqref{smoothbox}, and $\int_{\dep>R}\dep^{-4}\le C/(\delta R^3)$.
Apply geometric rigidity~\cite[Theorem~3.1]{fjm} on each disk.
The fitted rotation and the one on the central disk differ in
squared norm by at most the last bound divided by the area of
the central disk, up to a fixed factor. Since the areas are comparable,
the same integral bound holds for $|B|^2$ in the common frame.
Summation over dyadic bands and~\eqref{rate} give~\eqref{weightedB}.

\emph{The normalization.}
The change of translation preserves~\eqref{bounds}.  Indeed, the
old and new reference maps differ by a single rigid motion, after a
possible relabeling of the lattice, because both follow the same
neighboring faces.
Their gradients differ from $I$ by $o(1)$ in $L^2$ on the central disk:
for the original fit this is~\eqref{bounds}, and for the new fit it follows
from local rigidity.  Dividing by the square root of the area shows that
the relative angle is $o(\delta)$.  Its effect on positions is therefore
$o(1)$ throughout the cloud.  The mean of the former displacement was
$o(1)$ by Cauchy--Schwarz, so the translation changes by $o(1)$ as well.

\emph{The stress relation.}
We explain why the fixed-bulk comparison from Proposition~\ref{prop:transfer},
which gives~\eqref{tensor}, remains valid up to this moving boundary.

\emph{The exterior and bounded-width regions.}
For $\dep<-R$, away from the transition by a few cell lengths, the
centered Cauchy estimates and the exterior mass bound give
\begin{equation}
        \int |\nabla q|^2\le \frac{C}{R}.
\end{equation}
In a strip of bounded width, $q+|\nabla q|\le C_R\delta$.

\emph{Intermediate bands.}
On a band $1\ll R\lesssim\dep_\delta$ use the even smoothing kernel
following~\eqref{jet}. The frozen trace-free stress has zero cell
mean by sixfold symmetry. The term linear in the slope has zero
mean by inversion, and the first moments of the smoothing kernel
vanish. This cancellation leaves a relative error
$O(e^\sharp+R^{-2})$, including the cost of smoothing the band test.
With $A_R=\delta R$ and $S_0=O(R/\delta)$, the error per band is at most
\begin{equation}
 C\int_{\rm band}a^2(e^\sharp+R^{-2})
 \le C\big(A_R\sqrt{S_0\delta}+A_R^2 S_0/R^2\big)
 \le C(\delta R^{3/2}+\delta R)
\end{equation}
by~\eqref{errors} and~\eqref{rate}. The dyadic sum tends to zero
since $\delta\dep_\delta^{3/2}=\delta^{1/10}$.

\emph{The developed interior.}
Here fix the common labeling and set $b_1|_T=b_T+|B|_T$ with
$b_T$ from~\eqref{smoothbox}. Use Lemma~\ref{lem:faces} and
\eqref{linear}--\eqref{gradlin} on each band. In~\eqref{linearexp} retain $-2\dev\sym B$ in $K_A$,
with error $O(|B|^2)$. The mean tensor in the linear term is evaluated
in the common frame. The total error is bounded by
\begin{align}
 &C\int a^2b_1^2
 +C\int a^2b_1/\dep
 +C\sum_{R\ge\dep_\delta}\delta
 \notag\\
 &\hspace{2cm}
 \bytwo{rate}{weightedB}{\le}
 C\delta(1+|\log\delta|)
 +C\sqrt{\delta(1+|\log\delta|)}
 +o(1).
\end{align}
The sums are dyadic. The linear term is $K_\triangle a^2\Et h$.

For $q=ar$, the derivative cross term is integrated onto the smooth
weights and the mean of $r^2$ is replaced by $b$, exactly as in the proof
of Proposition~\ref{prop:transfer}.  The pure-envelope term gives $b\nabla\rhotf\otimes\nabla\rhotf$.
A smooth cutoff near $\dep_\delta$ can be replaced by the sharp disk in
\eqref{stress}: by Cauchy--Schwarz and~\eqref{weightedB}, the linear term
on that band is bounded by
$C\delta\dep_\delta^{3/2}\sqrt{1+|\log\delta|}=o(1)$.
The finite-profile correction is $O(\delta^4)$ in macroscopic
coefficients.  Finally, $\int a^2/\dep^2=O(1)$
in the interior, and~\eqref{maps} converts cell area to macroscopic area.
This proves~\eqref{stress}.
\end{proof}

\subsection{Proof of Proposition~\ref{prop:A}}\label{sec:divergence}

\begin{proof}[Proof of Proposition~\ref{prop:A}]

The first issue is to justify integration by parts up to the moving
boundary $\partial D^*_\delta$.  From~\eqref{weightedB} and the normalization of
the translation on the fixed central disk,
\begin{equation}\label{trace}
 \int_{\partial D^*_\delta}|H_\delta|\dd\sigma
 \byeq{weightedB}{\le}
 C\left(
   \frac{\delta^{-1}(1+|\log\delta|)}{t_\delta}
 \right)^{1/2}.
\end{equation}
Indeed, after the change of variables $B=\delta^2\nabla H_\delta$,
the macroscopic weighted squared-gradient bound is $C\delta^{-1}(1+|\log\delta|)$.
Start with the $L^2$ average on a fixed central annulus using Poincar\'e's
inequality, and then integrate along rays.  Since
\begin{equation}
        \int^{\sqrt s-2t_\delta}\rhotf^{-2}\dd r
        \le \frac{C}{t_\delta},
\end{equation}
this gives~\eqref{trace}.

Multiplying~\eqref{trace} by $t_\delta^2$ yields
\begin{equation}
        Ct_\delta^{3/2}\delta^{-1/2}
        (1+|\log\delta|)^{1/2}
        =
        C\delta^{1/10}(1+|\log\delta|)^{1/2}
        \longrightarrow0.
\end{equation}
The corresponding contribution of $V$ is $O(t_\delta)$, because $|V|=O(t_\delta^{-1})$
on $\partial D^*_\delta$.  Hence
\begin{equation}
        t_\delta^2
        \int_{\partial D^*_\delta}|W_\delta|\dd\sigma
        =
        o(1),
\end{equation}
and the same argument applies to every circle
$\{|x|=\sqrt s-\tau\}$ with $t_\delta\le\tau\le2t_\delta$. This proves~\eqref{boundaryW}.

We next prove~\eqref{pressure}. Let $f$ be smooth on $\overline D$ with
$f=\nabla f=0$ on $\partial D$.

Rewrite the divisor identity~\eqref{flux} in macroscopic
variables.  Since $\det(I-B)=1-\tr B+\det B$,
we obtain
\begin{equation}\label{fluxmacro}
 \Div H_\delta
 \byeq{flux}{=}
 -\frac1{4\pi}\Delta_x\log a(x/\delta)
 -\frac1{4\pi}
 \Div_x\!\left(\delta^{-1}F(x/\delta)\right)
 +\delta^{-2}\det B(x/\delta).
\end{equation}

Test~\eqref{fluxmacro} with $f$ multiplied by a smooth radial cutoff equal
to one on $D^*_\delta$ and vanishing before cell depth $\dep_\delta$.  Because
$f=\nabla f=0$ on $\partial D$, the resulting test is
\begin{equation}
        O(\rhotf^2),
        \qquad
        \nabla(\text{test})=O(\rhotf),
\end{equation}
uniformly.

The flux $F$ has poles at the vortex vertices, so its absolute value must
first be integrated face by face.  Let $a_T$ be the supremum of $a$ on
a face $T$.  On the support of the cutoff the weight is comparable across
each face.  By~\eqref{fluxone}, with $\epsilon_T\le C(b_T+|B|_T)$ and $b_T$ defined in
\eqref{smoothbox},
\begin{equation}
 \delta\int_{\dep>\dep_\delta}a|F|\dd z
 \byeq{fluxone}{\le}
 C\delta\sum_Ta_T\epsilon_T
 \le
 C\left(\sum_Ta_T^2\epsilon_T^2\right)^{1/2}
 \bytwo{rate}{weightedB}{\le}
 C\sqrt{\delta(1+|\log\delta|)}.
\end{equation}
The sum contains at most $C\delta^{-2}$ faces and one additional row.
The last estimate uses~\eqref{rate} for the corrected fit and
\eqref{weightedB} for the face gradients.

The determinant term contributes at most
\begin{equation}
        C\int_{\dep>\dep_\delta}a^2|B|^2=o(1).
\end{equation}
Moreover, because $1-\Omega=O(\delta^4)$,
the second derivatives of $\log a(x/\delta)-\log\rhotf(x)$
are $O(\delta^4\rhotf^{-3})$
on this region.  Subtracting $\Div V$ therefore leaves an $o(1)$ bulk
error.

Finally remove the transition cutoff.  Its contribution is bounded by
$Ct_\delta^2$ times the largest $L^1$ trace on a circle in the transition
band, that is, on a circle $\{|x|=\sqrt s-\tau\}$ with
$t_\delta\le\tau\le2t_\delta$, and tends to zero by~\eqref{boundaryW}.  This proves
\eqref{pressure}.
\end{proof}

\section{Proofs for the edge excess mass}\label{sec:edgeproofs}

This appendix proves Proposition~\ref{prop:massstrip},
Lemma~\ref{lem:orientation}, Lemma~\ref{lem:flatband} and
Proposition~\ref{prop:excess}, stated in Section~\ref{sec:profiles}.

\subsection{Scalar and projection errors on a band}\label{sec:band}

Consider a band as in Section~\ref{sec:scalarfaces}. In the finite cloud the enlarged band has area $S_0=O(R/\delta)$.
With $E_R=\int_{\rm band^+}a^2e^2$, estimate~\eqref{box} gives
\begin{equation}\label{band}
 \left|\int\chi\,\dry_a(p)\right|
 \byeq{box}{\le} C\left(E_R+\sqrt{\delta R E_R}+\delta\right).
\end{equation}
Take the enlargements with bounded overlap over dyadic $R$, treating
the central region as one last band with $R\asymp\delta^{-1}$.

For the companion estimate in~\eqref{amp}, let $\zeta$ be supported
in the same region and satisfy $|\nabla^j\zeta|\le C_j\zeta_0 R^{-j}$
for $j\le3$. Put $\mathcal E^\sharp=\int_{\rm enlarged}(e^\sharp)^2$.
By~\eqref{jet} we can use Lemma~\ref{lem:comm} with $L=R$,
$a_L=A_R$ and $\epsilon=e^\sharp$. This gives, also on rectangles,
\begin{equation}\label{bandcomm}
 \big|\langle p,[P,\zeta]\mathcal R\rangle\big|
 \le C\zeta_0 A_R^2\left(
   R^{-1}\sqrt{S_0\mathcal E^\sharp}+S_0/R^3\right).
\end{equation}
Indeed, apply Cauchy--Schwarz on the enlargement.
Outside it only $P(\zeta\mathcal R)$ contributes, and the Gaussian
tail over distances comparable with $R$ is absorbed in the last term
by the translated pointwise bound following~\eqref{rate}.
The same argument applies with the linear growth bound at a straight edge.

\subsection{Proof of Proposition~\ref{prop:massstrip}}

\begin{proof}
Let $\chi$ be a band test as in Section~\ref{sec:band} with
zero angular mean on each centered circle. We claim
\begin{equation}\label{massband}
 \left|\int\chi q\right|
 \le C\left(R^{-1/2}+(\delta R)^{3/2}\right).
\end{equation}
Use $\zeta=2\chi/(\mu_\Omega-\lambda+2ba)$ in~\eqref{amp}.
By~\eqref{multiplier} the denominator is comparable with $A_R$, so
$\zeta_0=C/A_R$ is admissible. As in the proof of~\eqref{angularbulk},
moving the multiplier term of~\eqref{projectedmass} to the left
leaves $\int\chi q$ and the scalar excess, since the radial term
pairs to zero. By~\eqref{rate} and~\eqref{errors},
$E_R+A_R^2\mathcal E^\sharp\le C\delta$. Hence~\eqref{band}
applied to $A_R\zeta$, and~\eqref{bandcomm}, bound the scalar and
commutator contributions by $CR^{-1/2}$, since
$R\ge1$.

The term $P(\vout p)$ has a Gaussian tail into the band.
Indeed, on a fixed macroscopic disk larger than the cloud,
for a band center $z$ and offset $t$, \eqref{point} gives
\begin{equation}
 |\Vt(z+t)-\lambda|+|p(z+t)|^2+|u(z+t)|^2
 \le C\delta(R+|t|).
\end{equation}
The exterior term requires $|t|\ge cR$, so its pairing costs at most
$C A_R S_0\e^{-c'R^2}=O(R^{-1})$. For the last term
in~\eqref{projectedmass} use $|w|\le C\delta^2$ from~\eqref{higher}
and integrate the same bound against the Gaussian kernel. This gives
$O(\delta^2 A_R)$ on the band. Beyond the larger disk the kernel
decays exponentially in $\delta^{-2}$ and the global norm bounds
of Section~\ref{sec:higher} suffice. Pairing with $\zeta p$ costs
$C\delta^2\sqrt{A_R}\,R/\delta=C(\delta R)^{3/2}$,
proving~\eqref{massband}.
This is the argument of~\eqref{angularbulk} with $L=R$,
$a_L=A_R$ and $\zeta_0=C/A_R$. The only difference is the term
containing $w$. In the bulk it is averaged over cells using~\eqref{higher};
on a band we use only $|w|\le C\delta^2$, which produces the term
$(\delta R)^{3/2}$.

For $\dep<-R$, $\vout\ge c\delta R$, so~\eqref{rate} gives
$\int_{\dep<-R}q\le C/R$, which is at most $CR^{-1/2}$. Inside, sum~\eqref{massband} over a smooth
dyadic partition from depth $R$ to $\eta/\delta$. The first term sums to $O(R^{-1/2})$ and the last to
$O(\eta^{3/2})$.
The remaining interior test is covered by~\eqref{angularbulk} for
fixed $\eta$. Letting $\delta\downarrow0$ and then
$\eta\downarrow0$ gives~\eqref{massstrip}.
\end{proof}

\subsection{Proof of Lemma~\ref{lem:orientation}}

\begin{proof}
Represent the orientation of a sufficiently good triangular fit by its
sixth power on the unit circle. This removes the ambiguity modulo
$\pi/3$. On two overlapping unit windows, the change in this quantity is
bounded by $C(\epsilon_1+\epsilon_2+t^{-2})$
by the slope correction and the orbit comparison lemma. If either fit is
poor, the same estimate holds after replacing the right-hand side by a
sufficiently large trivial bound.

On the triangular orbit the sixth power of the orientation is a
Lipschitz function of the field on a fixed window. Indeed, choose a
pair of neighboring zeros away from the edge of the window. By
simplicity, a small change in the sup norm moves each of these zeros
by at most a constant times that change, as in~\cite[(5.20)]{crystal}.
The direction of their bond determines the sixth power. For larger
changes boundedness suffices. We take the distance modulo phase,
since the observable is unchanged by a constant phase. Extend its two real
components by the Lipschitz extension formula and clip them to
$[-1,1]$. The difference between this extended observable and the true
orientation is controlled by the distance to the triangular orbit.

Uniform control along a unit segment is obtained by using a slightly
smaller fitting window. Its error is bounded by a local average of the
larger-window errors plus $Ct^{-2}$,
as follows by recentering from any point in a unit disk.

We now return temporarily to the finite cloud. Along a
radius, from cell depth $r$ to $T/2$, the sum of the smaller-window errors
over unit steps has average over the direction of the radius at most
$C/\sqrt r$.
Indeed, this follows from~\eqref{rate} and Cauchy--Schwarz together with
$\sum_{k\ge r}k^{-2}\le C/r$.
At depth $T/2$ we are in a fixed bulk disk. By~(\ref{in:crystal}),
the orientation of the projected bonds converges uniformly to $Q$
modulo $\pi/3$. By~(\ref{in:local}) and simplicity of the triangular
zeros, the endpoints of each such bond are within $o(1)$ of the
endpoints of a bond of the local fit. Hence the fits have the same
limiting orientation. Let $\mathcal O_r$ be the extended sixth-power observable
at depth $r$ in laboratory coordinates, identifying rotations with
unit complex numbers. Passing to the edge limit gives
\begin{equation}
  \int_{\mathbb S^1}\nu_n\big(|\mathcal O_r-Q^6|\big)
           \frac{\dd\sigma(n)}{2\pi}\le\frac C{\sqrt r},
\end{equation}
where~\eqref{young} applies because the observable is bounded and continuous.

On the other hand,~\eqref{tail} implies summability of the changes of
orientation along almost every vertical line, for $\nu_n$-almost every field. Hence the orientation has
a limit as $t\to\infty$. The limit is independent of the
choice of minimizer in~\eqref{eq:edge-fit}. Indeed, the growth bound and
centered Cauchy estimates give uniform continuity of $t\mapsto\epsilon(t,y)$
at large depth, since constant phases do not affect the fit. Thus
$\epsilon(t,y)\to0$ along these rays by~\eqref{tail}. The sixth powers
of the orientations of any two minimizers differ by at most
$C\epsilon(t,y)$ by the Lipschitz estimate above. By dominated convergence in the
preceding estimate, this limit is $Q$ modulo $\pi/3$ for $\nu_n$-almost every field,
for almost every $n$. The statement for local rigid fits on
large good disks follows by comparison on overlaps.
\end{proof}

\subsection{Proofs of Lemma~\ref{lem:flatband} and Proposition~\ref{prop:excess}}

\begin{proof}[Proof of Lemma~\ref{lem:flatband}]
Apply~\eqref{box} and~\eqref{bandcomm} with $p=U$, $a=\lambda_0 t$,
$A_R=R$ and errors $\epsilon,\epsilon^\sharp$. The first-jet
approximation follows from the same window argument as~\eqref{jet}
since $\beta=1/(2t)$. To obtain the absolute values in~\eqref{localized},
fix the profile and take $\chi=f\sum_j s_j\psi_j$ over the indicated
intervals, choosing $s_j\in\{-1,1\}$ to be the sign of the corresponding
integral for the quantity being estimated. This is an admissible test
by bounded overlap. Take $\zeta=\chi/(b\lambda_0 t)$. By~\eqref{minimal},
$P\mathcal R=0$, so~\eqref{amp} gives
\begin{equation}
 \int\chi(q_e-\lambda_0 t)
 =\Ree\langle U,[P,\zeta]R_t(U)\rangle-\int\zeta D_t(U).
\end{equation}
Apply~\eqref{box} to $\chi$ for the scalar estimate and to $R\zeta$
for the mass estimate. By~\eqref{bandcomm} the latter has the same
bound divided by $R$, using $\mathcal E^\sharp$ in both.
For $N_1\ge R$ the enlarged rectangle has area $O(N_1R)$ and
$\nu(\mathcal E^\sharp)\le CN_1 I_R/R^2$ by invariance of $\nu$.
Cauchy--Schwarz in $L^2(\nu)$ therefore bounds the scalar
contribution, after division by $2N_1$, by
\begin{equation}
 C R^2\left(I_R/R^2+R^{-1}\sqrt{R I_R/R^2}+R^{-2}\right)
 =C\left(I_R+\sqrt{RI_R}+1\right).
\end{equation}
This proves~\eqref{localized} and the finite-interval assertion.
For fixed $R$, the omitted end intervals contribute $o(1)$ after
normalization as $N_1\to\infty$ by the growth bound. Invariance of $\nu$ gives~\eqref{flatband} and~\eqref{flatmass}.
\end{proof}

\begin{proof}[Proof of Proposition~\ref{prop:excess}]
By~\eqref{tail}, $\sum_{R=2^j}I_R<\infty$
over all sufficiently large dyadic $R$. Moreover,
\begin{equation}
 \sum_R\sqrt{\frac{I_R}{R}}
 \le
 \left(\sum_R I_R\right)^{1/2}
 \left(\sum_R R^{-1}\right)^{1/2}
 <\infty.
\end{equation}
Thus~\eqref{flatmass} is summable over dyadic bands. Summing it and using
the exterior term in~\eqref{tail} proves existence of the
limit~\eqref{charge} and its independence of the particular smooth
cutoff. The same sum bounds the contribution beyond $R$ of
any cutoff in the class, uniformly.
\end{proof}

\section{Proofs for the half-plane theorem}\label{sec:halfproofs}

This appendix proves Lemmas~\ref{lem:translate}, \ref{lem:commedge},
\ref{lem:compare} and~\ref{lem:offset}. The setting is that of
Section~\ref{sec:join}. Appendices~\ref{sec:graph} and~\ref{sec:match}
construct the corrected translate, Appendix~\ref{sec:ends} localizes the
comparison, and the last two parts estimate the join and the normal
offset.

\subsection{The joining graph and the developed displacement}
\label{sec:graph}

Fix the period $e$ and let the minimum joining depth $L_1$ tend to
infinity. A line at fixed depth may cross regions where the triangular
fit is poor, so we bend the joining region deeper into the cloud above
every such region; the integrability~\eqref{tail} keeps the resulting
boundary locally finite for $\nu$-almost every field.

Take dyadic values of $R$.  Call a disk of radius $cR$, centered at a
point whose depth lies between $R$ and $2R$, \emph{bad} if the integral
of $(\epsilon^\sharp)^2$ over a fixed enlargement exceeds a small
constant $\epsilon_0^2$.  Choose the constant $c>0$ so small that every enlarged disk stays
between depths $R/2$ and $4R$.

We use all such centers, not a fixed grid, so that the construction commutes with tangential translations; by the strict threshold and the continuity of the disk
integral, suprema over centers may be taken over a countable dense
family. By invariance of $\nu$ and Chebyshev's inequality, the set of
fields with a bad center at level $R$ within horizontal distance $CR$ of
the origin has $\nu$-measure at most $CI_R/R$, for every fixed aperture
$C$, and these measures are summable over dyadic $R$ by~\eqref{tail}.

After fixing $c$ and $\epsilon_0$ for the local estimates,
choose $c_1$ sufficiently small and then $C_1$ sufficiently large,
independently of $L_1$. Over every bad center $(t_0,y_0)$ at scale
$R\ge L_1/16$, place the cone $(C_1R-c_1|y-y_0|)_+$.
Centers at smaller scales lie below depth $L_1/8$.
Let $s_0(y)$ be the supremum of these cones and the constant $L_1$. By this
estimate, $s_0$ is locally finite for $\nu$-almost every field, and it is Lipschitz
with constant at most $c_1$.

We replace $s_0$ by a smooth comparable majorant $g$ satisfying $s_0\le g\le2s_0$ and $|g^{(j)}|\le C_jg^{1-j}$.
To keep the construction commuting with tangential translations, take a nonnegative even smooth
bump $\xi$ of integral one supported in $(-1,1)$ and solve $g(y)=\tfrac32\int s_0(y-g(y)v)\xi(v)\dd v$.
The right side is Lipschitz in the height with constant
$\tfrac32 c_1\int|v|\xi(v)\dd v<1/4$ for $c_1$ small. Comparison
with its value at height zero gives $s_0\le g\le 2s_0$.
For height $r>0$ the integral is convolution with $r^{-1}\xi(\cdot/r)$.
In every derivative of positive order we may subtract $s_0(y)$
under this kernel, and the Lipschitz bound gives
$O_j(c_1r^{1-j})$ for mixed derivatives of total order $j\ge1$.
Implicit differentiation proves~\eqref{graphderivatives} and
$\|g'\|_\infty\le Cc_1$.

Every disk used near a point with $t\ge g(y)/4$
is good. Indeed, its scale $R$ satisfies $t/4\le R\le 4t$ and its
center satisfies $|y_0-y|\le Ct$, with a fixed $C$ that also covers
the overlapping disks used to reach the next scale along the ray.
Thus $R\ge L_1/16$. A bad center would give
$g(y)\ge C_1R-c_1|y-y_0|\ge (C_1/4-Cc_1)t>4t$,
a contradiction.

\medskip
\noindent
\emph{Consistent lattice labels above the graph.}
We first label the lattice consistently on $\{t>g(y)/3\}$. Every point
there has a neighborhood covered by complete stars of triangles, with
the fit controlled on a larger neighborhood in $\{t>g(y)/4\}$: small
integral fitting error on a good disk gives small uniform error on a
reduced window by the recentering estimate following~\eqref{jet}, and the
local arguments in~\cite[proof of Lemma~5.1 and Section~5.3, Step~1]{crystal}
give six nearest neighbors in cyclic order. The gap between the first and
second neighbor distances of the triangular lattice makes this adjacency
independent of the window.

Label one oriented face by an oriented elementary triangle of $\Lambda$.
Across a common edge there is a unique continuation of the labeling, and
following the six faces around a vertex returns to the original label.
Hence the labeling continues along paths in the region. The region is
simply connected and homotopies have compact image, so subdivision into
local charts shows that the continuation does not depend on the path.

Extending the labels affinely defines a reference map $z\longmapsto z-b_0(z)$
throughout this region, initially up to the direct symmetries of
$\Lambda$.  Global injectivity is not needed.

The key estimate is
\begin{equation}\label{devgraph}
 \nu\Big(\int_{t\ge g(0)/2}
 t^2|\nabla b_0(t,0)|^2\dd t\Big)
 =
 o_{L_1}(1),
\end{equation}
after aligning the labels with a fixed rotation
$Q_\Lambda\in SO(2)$ such that $\Lambda=Q_\Lambda\ltri$.
The estimate must be independent of the maximal height of the graph,
which has no deterministic bound.

The larger labeling region allows geometric rigidity on whole disks: on
$\{R\le t\le 2R,\ t\ge g(y)/2\}$ we have $t-g(y)/3\ge R/3$, and since
$g$ is Lipschitz this difference varies by $O(cR)$ on a fixed
enlargement of a disk of radius $cR$ meeting this set. For $c$ small the
reference map is therefore defined on the whole enlarged disk.

On a good disk of radius comparable with $R$, the face comparison
in~\eqref{smoothbox} and geometric rigidity~\cite[Theorem~3.1]{fjm} give
a squared $L^2$ gradient error bounded by $CD_R^2$,
where $D_R^2$ denotes the integral of $(\epsilon^\sharp)^2$ over a fixed
enlargement.  A bounded chain of overlapping disks connects this disk to
the next one at doubled scale, so the corresponding fitted rotations
differ by at most $CD_R/R$,
after enlarging the definition of $D_R$ by a fixed factor.

Along a vertical ray at $y$, let $O_R$ be the rotation
fitted to the gradient of $z\mapsto z-b_0(z)$ on a disk centered at
$(3R/2,y)$. Above the graph the $D_R$ are bounded by goodness and
bounded overlap. Hence the dyadic sum of $D_R/R$ converges and
$O_R\to O_\infty$.

The rectangle estimate below gives $\nu(D_R^2)\le C I_R/R$.
By~\eqref{tail} this is summable over dyadic $R$, so $D_R\to0$ for
$\nu$-almost every field and almost every $y$ by Fubini's theorem.
On the same rays, (H3) and tangential invariance give
$\int_{t_0}^\infty t^2\epsilon(t,y)^2\dd t<\infty$.
Let $J_R$ be the middle half of the vertical diameter of the disk.
Since $|J_R|\asymp R$, we can choose $t_R\in J_R$ with
\begin{equation}
 \epsilon(t_R,y)^2
 \le \frac{C}{R^3}\int_{J_R}t^2\epsilon(t,y)^2\dd t
 \longrightarrow0 .
\end{equation}
For large $R$ a face containing $(t_R,y)$ lies inside the disk.
Since its area is bounded below, the gradient of the reference map
on this face differs from $O_R$ by at most $CD_R$. Comparing two
adjacent vertices with the fit at $(t_R,y)$ bounds the difference
between the fit orientation and $O_R^{-1}Q_\Lambda$ modulo $\pi/3$
by $C(D_R+\epsilon(t_R,y))$. Thus (H4) gives
$O_\infty^{-1}Q_\Lambda=Q_\Lambda$ modulo $\pi/3$, so $O_\infty$
preserves $\Lambda$. Disks on neighboring rays overlap at large
depth, hence their limiting rotations agree. Rotating all labels
by $O_\infty^{-1}$ gives limiting rotation $I$.

To prove~\eqref{devgraph}, let $D_R(y)^2$ denote the integral over the
full rectangle of heights comparable with $R$ and tangential width $CR$
about $y$.  By invariance of $\nu$ and $t\asymp R$ on this rectangle, $\nu(D_R(y)^2)\le CR\,R^{-2}I_R= C I_R/R$.
Cover the band by disks of radius $cR$ with bounded overlap.  Its
contribution to~\eqref{devgraph} is bounded by
\begin{equation}\label{graphband}
 C I_R
 +
 C R^3
 \left(
   \sum_{R'\ge R}
   (I_{R'})^{1/2}(R')^{-3/2}
 \right)^2.
\end{equation}
Indeed, on one disk the squared $L^2$ cost is bounded by $CD_R^2$ plus
$CR^2$ times the squared sum of the rotation changes.  There are
$O(R^{-1})$ such disks per unit tangential length, while the weight
$t^2$ contributes $O(R^2)$.

We may use a fixed grid of centers and retain only the disks
meeting $\{R\le t\le 2R,\ t\ge g(y)/2\}$.  Dropping this restriction in the nonnegative rectangle bounds
and applying Minkowski's inequality in $L^2(\nu)$ to the rotation
increments gives~\eqref{graphband}.  The second term is
$C(\sum_{j\ge0}2^{-3j/2}\sqrt{I_{2^jR}})^2$.
Young's inequality for sequences bounds its dyadic sum over
$R\ge L_1/4$ by $C\sum_{R\ge L_1/4} I_R=o(1)$.
This proves~\eqref{devgraph}.

The same estimates hold on fixed enlargements of the transition region,
and with local face suprema in place of pointwise gradients, since faces
have area bounded below and the corrected errors on smaller windows are
controlled by neighboring averages.

\medskip
\noindent
\emph{The limiting translation.}
Along almost every vertical ray, $b_0$ has a limit at infinity, by
Cauchy--Schwarz with the weight $t^2$, and the limit is the same on
almost all rays of a given field. Indeed, on a bounded tangential
interval, above the maximum of the graph there, $\int t^2|\nabla b_0|^2$
is finite for $\nu$-almost every field by Fubini, so there are heights tending to
infinity at which the horizontal oscillation tends to zero. Denote the
common limit by $b_\infty$; it is defined up to the same lattice
translation as $b_0$.

The one-dimensional Hardy inequality gives
\begin{equation}\label{hardy}
 \nu\Big(\int_{g(0)/2}^\infty
 |b_0(t,0)-b_\infty|^2\dd t\Big)
 \le
 4\nu\Big(\int_{g(0)/2}^\infty
 t^2|\partial_tb_0(t,0)|^2\dd t\Big)
 \byeq{devgraph}{=}
 o_{L_1}(1).
\end{equation}
It follows by integrating by parts in
$b_0(t)-b_\infty=-\int_t^\infty\partial_sb_0(s)\dd s$, with finite
truncations.

For the fixed period $e$, and $L_1$ sufficiently large, the same estimates
hold along segments of length at most $|e|$ beginning at points
$t\ge g(y)$.  Such a segment remains inside $t>g/2$ when the latter
condition is evaluated along the segment.  We may therefore use
invariance of $\nu$ after a fixed tangential translation and change the depth
variable.

The graph, $\nabla b_0$ and $b_0-b_\infty$ can be chosen
measurably and commute with tangential translations. The limiting
shift $b_\infty$ modulo $\Lambda$ determines the phase used in
Appendix~\ref{sec:match}. The
finite choices needed to develop a star may, for example, be made by
ordering the coordinates of its vertices.  Changing the initial vertex
changes only the common lattice labeling and has no effect on the
estimates.

\subsection{Matching the translated field to the original one}\label{sec:match}

We compare the edge profile with its period translate $U'=c_e\tau_eU$,
with a constant phase $c_e$ chosen below. Translation by $e=(h,k_e)$
changes the depth by $h$, so $U'$ satisfies~\eqref{minimal} for $D_{t+h}$, and its
reference density deep inside is $\lambda_0(t+h)$ rather than
$\lambda_0t$. We first correct this amplitude mismatch.

Let $f=f_h(t)$ be real, equal to $\sqrt{t/(t+h)}$
for $t\ge2$ and equal to one for $t\le1$, with a smooth interpolation
satisfying $|\partial_t^j(f-1)| \le C_j|h|(1+t)^{-1-j}$ for $t\ge1$.
Multiplication by $f$ does not preserve the lowest Landau level, so we
project back and set $V'=P(fU')$. For $t\gg1$, by $PU'=U'$ and the first
moment of the Gaussian kernel,
\begin{equation}
 |V'-fU'|
 \byeq{landau}{\le}
 C|h|\sqrt t\,t^{-2},
\end{equation}
and on $t\le0$ the difference has a Gaussian tail with prefactor $C|h|$.

We next identify the phase mismatch.  Let $\Phi_\Lambda$ denote the unit triangular field with zero
set $\Lambda$. Write
$\tau_e\Phi_\Lambda=\omega_e\Phi_\Lambda$.
At a point $z$ in the joining region, the leading factor relating
$\tau_eU$ to $U$ is
\begin{equation}\label{phase}
 \omega_e\,
 \e^{2\pi i b_0(z)\wedge e}
 \left(
   1+\frac{h+ik_e}{2t}
 \right),
 \qquad
 e=(h,k_e),
 \qquad
 v\wedge w=v_1w_2-v_2w_1 .
\end{equation}

To obtain~\eqref{phase}, use the local fit~\eqref{jet} together with $\tau_z\tau_e = \e^{2\pi iz\wedge e}\tau_e\tau_z$
and replace the local rotation and zero shift by the developed ones using
the two-vertex comparison from~\eqref{fit}.  In the gauge centered at
$z$, the fitted triangular field is a phase multiple of $\tau_{z-b_0(z)}\Phi_\Lambda$.
Applying $\tau_e$ gives the period character $\omega_e \e^{-2\pi i(z-b_0(z))\wedge e}$,
while removal of the centered gauge contributes $\e^{2\pi iz\wedge e}$.
Their product gives the phase in~\eqref{phase}.

The relation is an additive field estimate, including at the zeros.  Denote the factor in~\eqref{phase} by $A_e(z)$. For fixed $e$ and
almost every $z=(t,y)$ with $t\ge g(y)$, the jet estimate~\eqref{jet}
at offsets $0$ and $e$ and the two-vertex comparison give
\begin{equation}
 |(\tau_eU)(z)-A_e(z)U(z)|
 \le C_e\sqrt t\,\big(\epsilon^\sharp(z)+|\nabla b_0(z)|\big).
\end{equation}
Here $\epsilon^\sharp$ includes the $t^{-2}$ slope remainder.
Squaring and using~\eqref{tail}, $g\ge L_1$ and~\eqref{devgraph} gives
\begin{equation}
 [\mathbf1_{t\ge g}\,t|\tau_eU-A_eU|^2]
 \le C_e[\mathbf1_{t\ge g}\,t^2
 ((\epsilon^\sharp)^2+|\nabla b_0|^2)]=o_{L_1}(1).
\end{equation}

Choose
\begin{equation}
        c_e
        =
        \left(
          \omega_e
          \e^{2\pi ib_\infty\wedge e}
        \right)^{-1}.
\end{equation}
For a tangential shift $v$, the limiting displacement of $\tau_vU$
is $b_\infty-v$ modulo $\Lambda$. Hence
$c_e(\tau_vU)=\e^{2\pi i v\wedge e}c_e(U)$, and~\eqref{translations} gives
\begin{equation}
 c_e(\tau_vU)\,\tau_e\tau_v U=\tau_v\big(c_e(U)\,\tau_e U\big).
\end{equation}
Thus the corrected translate commutes with tangential magnetic
translations.
Changing the lattice label by a period has no effect because
$\Lambda$ has covolume one.  Hence all phase estimates may be made modulo
a constant phase.

The amplitude factor $f$ cancels the real correction $h/(2t)$ in
\eqref{phase}.  The imaginary term requires an additional phase correction:
for $t>2g$,
\begin{equation}\label{phasecancel}
 f(t)\e^{-ik_e/(2t)}
 \left(
   1+\frac{h+ik_e}{2t}
 \right)
 \estby{\eqref{phase}, Taylor}{=}
 1+O_e(t^{-2}).
\end{equation}

There remains the phase produced by $b_0-b_\infty$.  We cancel it exactly,
rather than assuming pointwise smallness of that displacement.  Choose a
real phase $\theta$ equal to zero for $t<g$, and equal to $-2\pi(b_0-b_\infty)\wedge e-k_e/(2t)$
for $t>2g$, with a smooth cutoff on the scale $g$ in between. Equations~\eqref{devgraph}--\eqref{fprojection}
and~\eqref{phasecancel} give
\begin{equation}
 [\mathbf1_{t>0}(|\theta|^2+t^2|\nabla\theta|^2)]
 +
 [\mathbf1_{t>2g}t|\e^{i\theta}V'-U|^2]
 \bytwo{hardy}{phasecancel}{=}
 o_{L_1}(1).
\end{equation}
No bounded lift of the displacement is needed: the derivative of the
cutoff in $\theta$ costs exactly the quantity controlled
by~\eqref{hardy}.

This completes the proof of Lemma~\ref{lem:translate}.

\subsection{The commutator with cutoffs}

\begin{proof}[Proof of Lemma~\ref{lem:commedge}]
We have $P R(Z)=0$ by~\eqref{minimal} and translation covariance, so
$P(\zeta R(Z))=[P,\zeta]R(Z)$, and~\eqref{commfit} gives
\eqref{commedge} at depth $t$, with the shifted depth $t+h$ for $U'$.
The proof of Lemma~\ref{lem:comm} also applies to bounded
cutoffs without compact support. After subtracting $\zeta(z)$ in the
kernel, we use the same local Taylor expansion. The remaining integral
converges absolutely by Gaussian decay, since (H1) gives at most
polynomial growth of $R(Z)$. Hence, if the scaled derivatives have
an additional factor $|h|/t$ and the cutoff is $O(|h|)$ globally,
the right side gains the same factor, by Gaussian decay outside
the local window.

The estimate holds throughout the interior. Away from the transition
region one may instead use the rapid Gaussian decay of the projection
kernel.
Smooth functions that are constant outside the joining region and vary
on the scale $g$ satisfy the required derivative bounds.  For a pure
cutoff the right-hand side of~\eqref{commedge} is needed only where
$t$ is comparable with $g$; away from a fixed enlargement of that region,
the distance to the transition is at least $c(g+|t|)$,
and Gaussian decay gives a stronger estimate.
\end{proof}

\subsection{Localization of the comparison}
\label{sec:ends}

Since the joining height $g(y)$ depends on the profile, all
cancellations are first performed on a finite tangential interval and
only then averaged with respect to $\nu$.

For fixed $L_1$, define the set of fields
\begin{equation}\label{finitecomp}
 A_{N,M_0}
 =
 \{\max(g(-N),g(N))\le M_0\},
\end{equation}
and
\begin{equation}
 I_{N,M_0}(Z)
 =
 \frac1{2N}\,
 \nu\Big(
   \mathbf1_{A_{N,M_0}}
   \int_{|y|<N}Z(t,y)\dd t\dd y
 \Big).
\end{equation}
With $L_1$ and $e$ fixed, we take the upper limit as
$N\to\infty$ of the absolute errors in the localized comparison and
then let $M_0\to\infty$. We next remove the upper cutoff
$\chi^{\mathrm e}_S$ in the signed brackets by letting $S\to\infty$.
It enters only the energy integrals, leaving the competitor
in~\eqref{trial} unchanged. Only afterwards do we let $L_1\to\infty$,
still keeping $e$ fixed. This order avoids any moment assumption on
high powers of the graph height and requires no uniformity in $e$.

Restrict the perturbation in~\eqref{trial} to $|y|\le N$ by a smooth
cutoff of width one and, at first, also to $t$ above a large negative
value; use it on $A_{N,M_0}$ and the zero perturbation on the
complement. The projected input is then a Schwartz perturbation
admissible in~\eqref{minimal}. The negative truncation is removed after averaging with respect to $\nu$: the projection kernel is bounded on
$L^2((1+|t|)\dd t\dd y)$ by its first moment and on $L^4$ by Young's
inequality, and the exterior field has finite average weighted mass and
fourth power per unit tangential length by~\eqref{tail} and the growth
bound.

On the positive side, Lipschitz continuity gives $g(y)\le M_0+C\,\dist(y,\{\pm N\})$
on $A_{N,M_0}$.  Insert the same tangential cutoff in every integrated
identity below.  Errors produced by its derivatives, as well as errors
from replacing the projected truncated perturbation by~\eqref{trial}
away from the ends, have average absolute integral $O_{L_1,M_0,e}(1)$
before division by $2N$. Indeed, at tangential distance $s'$ from an end
the graph height is at most $M_0+Cs'$, so absolute integrals in the
positive half-plane grow at most polynomially in $1+M_0+s'$, while
nonlocal projection errors carry an extra Gaussian factor in $s'$ and,
above the transition graph, in the vertical distance.

In the negative half-plane we use the weighted mass bound above. When a
projection is moved across a pairing, its kernel is applied before the
end cutoff is removed, so the error contains the difference of the
tangential cutoffs at the two variables. For terms linear in $\theta$, the first factor is controlled by this
pointwise Gaussian decay and the second by~\eqref{hardy}, with a summable
Gaussian weight over consecutive unit intervals.

The dyadic estimates~\eqref{flatband}--\eqref{flatmass} can be localized
in the same way.  Boxes meeting an end at height $R$ are taken with side
a small fixed fraction of $R$.  If $R\gg M_0+|e|$,
such a box cannot meet the support below $5g$ at that end, provided the
Lipschitz constant of $g$ was chosen small.  The remaining end boxes have
bounded total cost.  Every such error is bounded, after averaging and
normalization, by
\begin{equation}
 \frac{C_{L_1,M_0,e}}{N}
 \left(
   1+
   \int_0^\infty
   (1+s')^C\e^{-c(s')^2}\dd s'
 \right).
\end{equation}

\emph{Removing the restriction to $A_{N,M_0}$.}
At fixed $S$ we can remove the restriction in each bracket with
$\sigma_S=\chi^{\mathrm e}_S\sigma$. We first give the estimate for
absolutely integrable terms, then control the omitted bands using
\eqref{localized}, which takes absolute values \emph{after} integration
on each box.
Keep $L_1$ and $e$ fixed and perform the cancellations below with
$\mathbf1_{A_{N,M_0}}$ in place. For any integrand $Z$ computed from the field in a way that commutes
with tangential translations, with $Y(y)=\int_\R|Z(t,y)|\dd t$ and
$\nu(Y(0))<\infty$, the cost of removing the restriction is bounded, for
every $K>0$, by
\begin{equation}
 \frac1{2N}\,\nu\Big(\mathbf1_{A_{N,M_0}^c}
      \int_{-N}^N Y(y)\dd y\Big)
 \le 2K\,\nu\big(g(0)>M_0\big)+\nu\big(Y(0)\mathbf1_{\{Y(0)>K\}}\big).
\end{equation}
Indeed, split at $Y=K$ and use the invariance of $\nu$; $g$ and $Y$ are
computed from the field in a way that commutes with tangential
translations. By invariance, the average without the restriction equals
$[Z]$ for every $N$. The bound is uniform in $N$, so letting $M_0\to\infty$
and then $K\to\infty$ gives
\begin{equation}
 \lim_{M_0\to\infty}\limsup_{N\to\infty}
 \big|I_{N,M_0}(Z)-[Z]\big|=0.
\end{equation}
We need no convergence of $I_{N,M_0}(Z)$ as $N\to\infty$ at fixed $M_0$.

For $T_0>1$, the growth bound and
\eqref{tail} give
\begin{equation}
 \nu\Big(\int_{-\infty}^{-T_0}D_t(U(t,0))\dd t\Big)
 \le C\nu\Big(\int_{-\infty}^{-T_0}|t|q_e(t,0)\dd t\Big)
 \longrightarrow0\qquad(T_0\to\infty).
\end{equation}
The same integrability holds for the translated field and for the
projected competitors by the weighted estimates above.

\emph{Removal of the upper cutoff.}
At fixed $S$, (H1) and the exterior estimate above give
$\nu(Y(0))<\infty$ for each difference in~\eqref{compare}--\eqref{normalcomp}
multiplied by $\sigma_S$. To estimate the omitted part write
$\eta_S=\sigma-\sigma_S$. In~\eqref{transcost} change variables by $e$
in the translated term. The coefficient of $D_t(U)$ becomes
$\eta_S(z-e)-\eta_S(z)$, where $z=(t,y)$. It vanishes for $t<S-|h|$.
On a band $t\asymp R$ it and its scaled derivatives are $O_e(R^{-1})$
by the mean value theorem and~\eqref{graphderivatives}. Applying~\eqref{flatband} in the
localized form~\eqref{localized} gives, per unit tangential length,
\begin{equation}
 \frac{C_e}{R}\big(I_R+\sqrt{RI_R}+1\big)
 =C_e\left(\frac{I_R}{R}+\sqrt{\frac{I_R}{R}}+\frac1R\right).
\end{equation}
This is summable by~\eqref{tail}, as is the mass bound~\eqref{flatmass}.
Appendix~\ref{sec:offsetproof} separates the first variation and
the linear mass term in~\eqref{poly} and bounds the two remaining
scalar terms in~\eqref{uniformh}.
The absolute values in~\eqref{localized} allow us to use these same
bounds with the restriction present.

For fixed $M_0$ and large $N$, the bound on $g$ on $A_{N,M_0}$ and
its small Lipschitz constant ensure that all contributing bands below
the cutoffs have $R\le N$. We may therefore use the finite-interval
version of~\eqref{localized}, with the end errors estimated above.
For the projected first variation in~\eqref{firstvar}, move $P$ onto
$\eta_S f^3 R_{t+h}(U')$ as in Appendix~\ref{sec:offsetproof}.
Below $S/2$ the Gaussian tail is exponentially small. Above $S/2$,
$\eta_S f^3$ has the derivative bounds in Lemma~\ref{lem:commedge},
uniformly in $S$. Pairing~\eqref{commedge} with
$|(f-1)U'|\le C|h|/\sqrt t$ therefore costs at most
\begin{equation}
 C|h|\,[\mathbf1_{t>S/2}(\epsilon^\sharp_{U'}+t^{-2})]
 \le C_\nu |h|(S^{-1/2}+S^{-1}),
\end{equation}
by Cauchy--Schwarz, tangential invariance and~\eqref{tail}.
The same bound holds with the restriction in place by dropping it
in this nonnegative estimate, up to the end errors above.

The omitted mass term is bounded by the tail of~\eqref{flatmass}
summed over $R\gtrsim S$, and the remaining scalar terms by the
corresponding tail of~\eqref{uniformh}. All these bounds tend to zero.
They also apply to the difference of two truncations at depths
$S'\ge S$ and $S$. Thus $[\sigma_S Z]$ converges for each signed
difference $Z$ in~\eqref{compare}--\eqref{normalcomp} and for
$Z=q'-(a')_+$. In each case
\begin{equation}
 \lim_{S\to\infty}\limsup_{M_0\to\infty}\limsup_{N\to\infty}
 \big|I_{N,M_0}(\sigma Z)-[\sigma_S Z]\big|=0 .
\end{equation}
Only now do we send $L_1$ to infinity at fixed $e$.

\subsection{The cost of the join}

The interpolation between the translated and the original field costs no
energy as $L_1\to\infty$.

Below $3g$, the competitor $U_c$ agrees with $P(\e^{i\theta}V')$ up to a Gaussian
tail of size $C(1+|t|+g)^C \exp(-c(g+|t|)^2)$.
Set $v=U_c-U$. For the linear term we use the intermediate
height $9g/4$, strictly between the end of the phase correction
at $2g$ and the start of the energy cutoff at $5g/2$. We have
\begin{equation}\label{joinv}
 [\,\mathbf1_{t>9g/4}\,t|v|^2\,]
 \byeq{joinest}{=}o_{L_1}(1).
\end{equation}
Indeed, apply the Gaussian convolution to the part of~\eqref{trial}
with input depth above $2g$; the weight $t$ moves to the input at the
cost of a Gaussian moment. The remaining input lies at distance at least
$c(t+g)$, since $g$ has small Lipschitz constant, and contributes an
exponentially small amount. Also $|v|\le C\sqrt t$ there, so the terms of degree at least two in $v$ multiplied
by $1-\sigma$ cost $o_{L_1}(1)$.

For the linear term use $Pv=v$ and move $P$ onto $(1-\sigma)R_t(U)$.
By~\eqref{commedge} and~\eqref{tail},
\begin{equation}
 \left[\mathbf1_{t>9g/4}\frac{|P((1-\sigma)R_t(U))|^2}{t}\right]
 \le C\left[\mathbf1_{t>9g/4}
               \big((\epsilon^\sharp)^2+t^{-4}\big)\right]
 =o_{L_1}(1).
\end{equation}
Cauchy--Schwarz with~\eqref{joinv} controls the pairing above $9g/4$.
Below this height the input to the last projection is supported at
depth at least $5g/2$, so Gaussian decay controls the rest.

It remains to control the phase in $P(\e^{i\theta}V')$.  Write $\e^{-i\theta}P(\e^{i\theta}V')=V'+Z$.
The projection kernel gives
\begin{equation}
 Z=i[P,\theta]V'+Z_2,
\end{equation}
with
\begin{equation}
 |Z_2(z)|
 \byeq{landau}{\le}
 C\int
 \e^{-c|z-z'|^2}
 |\theta(z')-\theta(z)|^2
 |V'(z')|\dd z'.
\end{equation}

For an offset $r=(r_1,r_2)$,
\begin{equation}
        |\theta(z+r)-\theta(z)|^2
        \le
        |r|^2
        \int_0^1|\nabla\theta(z+sr)|^2\dd s
\end{equation}
almost everywhere, including across edges of the piecewise affine
triangulation.  The same square controls $|Z|^2$ by
Cauchy--Schwarz in the Gaussian kernel.

Since $|V'(z+r)| \le C(1+|t+r_1|)^{1/2}$,
the weighted quantities $t|Z|^2$ and $t^{3/2}|Z_2|$
are controlled by a finite Gaussian moment times $(1+|t+sr_1|)^2|\nabla\theta(z+sr)|^2$.
Invariance of $\nu$ removes the shift $sr_2$, while the change of
variable $t'=t+sr_1$
removes the normal shift.  Since the phase gradient is supported on
$t'\ge L_1$, we obtain
\begin{equation}
 [\,\mathbf1_{t>1}
   (t|Z|^2+t^{3/2}|Z_2|)
 \,]
 \le
 C[
   \mathbf1_{t>0}t^2|\nabla\theta|^2
 ]
 =
 o_{L_1}(1)
\end{equation}
by~\eqref{joinest}.  For $t<L_1/2$, the Gaussian gap gives still faster
decay.

There remains one term linear in the phase: $\Ree[ \sigma \overline{R_t(V')} \,i[P,\theta]V' ]$.
In this pairing we may replace $V'$ by $fU'$ and $R_t(V')$ by
$f^3R_{t+h}(U')$.  Indeed, $a_e(t)=f^2a_e(t+h)$ for $t>2$,
and~\eqref{fprojection} together with $|U'|+|V'|\le C\sqrt t$ gives
\begin{equation}
 |V'-fU'|\le C|h|t^{-3/2},\qquad
 |R_t(V')-f^3R_{t+h}(U')|\le C|h|t^{-1/2}.
\end{equation}  The resulting error is bounded by local Gaussian averages of
$|\nabla\theta|$ on $t\gtrsim L_1$ and therefore tends to zero by
\eqref{joinest} and
\begin{equation}
        \int_{L_1/2}^\infty t^{-2}\dd t=\frac2{L_1}.
\end{equation}

Moving $f$ out of the commutator has the same cost because $|f'|\le C|h|t^{-2}$.
Thus only
\begin{equation}
 \Ree[
   \sigma f^4
   \overline{R_{t+h}(U')}
   \,i[P,\theta]U'
 ]
\end{equation}
remains.  Its multiplication part is purely imaginary, since $\overline{R_{t+h}(U')}U'$
is real.  In the other part move $P$ onto $\sigma f^4R_{t+h}(U')$.
On $t\ge g$ use~\eqref{commedge}; small depths are separated by a Gaussian
gap.  The resulting bound is
\begin{equation}
 C_e[
   \mathbf1_{t\ge g}
   |\theta|
   (t\epsilon_{U'}^\sharp+t^{-1})
 ]
 =
 o_{L_1}(1)
\end{equation}
by Cauchy--Schwarz,~\eqref{tail}, and~\eqref{joinest}.

Applying the variational inequality~\eqref{minimal} with the localization
convention of Section~\ref{sec:ends} therefore proves~\eqref{compare},
that is, Lemma~\ref{lem:compare}.

\subsection{Variation with respect to the normal offset}\label{sec:offsetproof}

We now identify the part of~\eqref{compare} that survives when the join
is removed.  This is where the edge excess mass enters.

Write
\begin{equation}
        q'=|U'|^2,
        \qquad
        a'=\lambda_0(t+h),
        \qquad
        \Delta=V'-U'=P((f-1)U').
\end{equation}
Insert $D_{t+h}(U')$ between $D_t(V')$ and $D_t(U)$.
This separates translation of the profile and potential together
from the correction of the amplitude at the original potential.

\medskip
\noindent
\emph{Translation of the profile.}
We first claim
\begin{equation}
 [\,\sigma(D_{t+h}(U')-D_t(U))\,]
 \byeq{flatband}{=}
 o_{L_1}(1).
\end{equation}
Indeed, change variables by the period $e$ in the first integral.  The
field and potential then agree, leaving only the difference between two
cutoffs multiplying $D_t(U)$.  On a band $t\asymp R$ this difference,
together with its scaled derivatives, is $O_e(R^{-1})$, and it vanishes
below $L_1$ once $L_1$ is sufficiently large.  Summing
\eqref{flatband} over dyadic bands gives~\eqref{transcost}.  Tangential
end errors vanish by the localization argument above.

\medskip
\noindent
\emph{The projected first variation.}
Write $F'=R_{t+h}(U')$, $D'=D_{t+h}(U')$ and $c=f-1$. Since
$PF'=0$ and $\Delta=P(cU')$, we have
\begin{equation}\label{firstvar}
 \Ree[\,\sigma f^3\overline{F'}\Delta\,]
   =o_{L_1}(1)+O_\nu(h^2).
\end{equation}
Indeed, with the end cutoffs of Section~\ref{sec:ends} in place,
move $P$ onto $\sigma f^3F'$ and split $f^3=1+(f^3-1)$.
For the first part, pair~\eqref{commedge} with
$|cU'|\le C|h|/\sqrt t$ at large $t$. The contribution is bounded by
\begin{equation}
 C|h|\,[\,\mathbf1_{t\gtrsim L_1}
       (\epsilon_{U'}^\sharp+t^{-2})\,]
\end{equation}
up to vanishing Gaussian tails, and tends to zero by~\eqref{tail}.
For the second part the scaled derivatives of $\sigma(f^3-1)$
gain $C|h|/t$. Thus the integrand after projection is bounded by
$Ch^2(\epsilon_{U'}^\sharp/t+t^{-3})$ at large depth.
This is integrable in tangential average by~\eqref{tail} and
Cauchy--Schwarz. Bounded depths cost $O(h^2)$ and $c=0$ for $t\le1$.
This proves~\eqref{firstvar}.

\medskip
\noindent
\emph{The normal-offset term.}
After the first variation has been removed, the only term linear in $h$
is the excess mass of the translated profile.  More precisely,
\begin{equation}
 [\,\sigma(D_t(V')-D_{t+h}(U'))\,]
 =
 2b\lambda_0h
 [\,\sigma(q'-(a')_+)\,]
 +O_\nu(h^2)
 +o_{L_1}(1).
\end{equation}
Crucially, for $|h|\le1/4$, the constant in $O_\nu(h^2)$ is independent
of the tangential component $k_e$.

For $t\ge2$ we have $f^2a'=\lambda_0t$. Consequently $D_t(fU')=f^4D'$ and $R_t(fU')=f^3F'$.
Expand at $fU'$ and put $d_0=V'-fU'=\Delta-cU'$.
By~\eqref{fprojection}, the quadratic remainder is at most
$Ct|d_0|^2\le Ch^2t^{-2}$. Using
$\Ree(\overline{F'}U')=D'+ba'(q'-a')$ gives
\begin{align}
 D_t(V')-D'
   &=(f^4-1-4f^3c)D'-4ba'f^3c(q'-a')\notag\\
   &\quad+4f^3\Ree(\overline{F'}\Delta)+O(h^2t^{-2}).
 \label{poly}
\end{align}
The first coefficient is $O(h^2/t^2)$ and the second is
$2b\lambda_0h+O(h^2/t)$, with the same bounds on the scaled
derivatives of the errors. Apply the localized estimates
\eqref{flatband}--\eqref{flatmass} at shifted depth, with a smooth
cutoff to large $t$. After subtraction of the linear charge,
the first two terms in~\eqref{poly} cost at most
\begin{equation}\label{uniformh}
 Ch^2\sum_{R=2^j\ge R_0}
 \left(\frac{I_R}{R^2}+\frac{\sqrt{I_R}}{R^{3/2}}+\frac1{R^2}\right)
 =O_\nu(h^2).
\end{equation}
A fixed enlargement in $I_R$ accommodates all $|h|\le1/4$.
By invariance of $\nu$ the translated fit has the same average
cost at the shifted depth, independently of $k_e$. The weights may
depend on the profile by~\eqref{localized}.

On bounded depths expand instead at $U'$. Since $t_+^2$ has Lipschitz
derivative and $\Delta=O(|h|)$ there, we obtain
$2b\lambda_0h(q'-(a')_+)+4f^3\Ree(\overline{F'}\Delta)+O(h^2)$.
For $t<-1$ the potential change is exactly linear and the remaining
error has a Gaussian tail with factor $h^2$. Combining the two regions
with~\eqref{firstvar} proves~\eqref{normalcomp}.
This proves Lemma~\ref{lem:offset}.

\section{The dual problem and the rigid adjustment}\label{sec:skeletonproofs}

This appendix proves Proposition~\ref{prop:dual} and
Lemma~\ref{lem:rigidadjust}. We then use the same spectral
decomposition to construct the higher angular modes of
Remark~\ref{rem:modes}.

\subsection{The dual problem}\label{sec:duality}

\begin{proof}[Proof of Proposition~\ref{prop:dual}]
Let $Y$ satisfy~\eqref{rigidorth}. We construct $g$ and $f$
as in~\eqref{dual}.

\medskip
\noindent
\emph{The equation for the stream function.}
Taking the curl of~\eqref{dual} removes the unknown gradient.  Since $\Et(J\nabla g)=J\dev D^2g$,
the equation for $g$ becomes $\Div\Div(w_0\dev D^2g) = -\curl Y$.
Rescale to the unit disk and put $u_0=1-|z|^2$.
Up to a positive factor, the operator to invert is
\begin{equation}\label{dualoperator}
 \mathcal L g=2\Div\Div(u_0^2\dev D^2g)
 =8\big\{\partial_{\bar z}^2(u_0^2\partial_z^2g)
         +\partial_z^2(u_0^2\partial_{\bar z}^2g)\big\}.
\end{equation}
The last equality follows from
$4\partial_z^2g=g_{11}-g_{22}-2ig_{12}$ and the corresponding
formula for $\partial_{\bar z}^2g$.

\emph{Kernel and compatibility conditions.}
Since $u_0^2$ and its gradient vanish on the circle, two integrations
by parts give
\begin{equation}
 \langle v,\mathcal L g\rangle
   =2\int_{B_1}u_0^2\,\overline{\dev D^2v}:\dev D^2g .
\end{equation}
Thus $\mathcal L$ is symmetric.
If $\mathcal Lg=0$ for a real $g$ smooth up to the circle,
testing with $g$ gives $\dev D^2g=0$, that is, $g_{12}=0$ and
$g_{11}=g_{22}$. Hence $g(x_1,x_2)=f_1(x_1)+f_2(x_2)$ with
$f_1''=f_2''$ constant, so $g$ is affine up to a multiple of $|x|^2$.
Conversely, such functions have vanishing trace-free Hessian, so the
real kernel is
\begin{equation}\label{dualkernel}
        \ker\mathcal L
        =
        \operatorname{span}\{1,x_1,x_2,|x|^2\}.
\end{equation}

The four compatibility conditions are geometric. Compact support gives
$\int_D\curl Y=0$, and integration by parts gives
$\int_Dx_1\curl Y=-\int_DY_2$, $\int_Dx_2\curl Y=\int_DY_1$
and $\int_D|x|^2\curl Y=-2\int_DJx\cdot Y$. The last three
conditions are therefore exactly~\eqref{rigidorth}: orthogonality to the
two translations and the infinitesimal rotation.

\medskip
\noindent
\emph{Smooth solvability.}
The operator $\mathcal L$ preserves angular modes and maps
polynomials of degree at most $n$ into the same space. In the mode $j-k$
the leading coefficient on $z^j\bar z^k$, $n=j+k$, comes solely from
$z^2\bar z^2$ in $u_0^2$. By~\eqref{dualoperator} it is
\begin{equation}\label{dualeigen}
 \lambda_{jk}=8\big\{j(j-1)(k+1)(k+2)+k(k-1)(j+1)(j+2)\big\}.
\end{equation}
Orthogonalize these monomials in $L^2(B_1)$ in increasing degree within
each angular mode. By symmetry of $\mathcal L$ the one-dimensional
orthogonal complement at each step is invariant, so the resulting
polynomials are eigenfunctions with eigenvalues~\eqref{dualeigen}. Up to
normalization they are the Zernike circle polynomials
$Z_{jk}(z)=R^{|j-k|}_{j+k}(|z|)e^{i(j-k)\arg z}$. They are complete in
$L^2(B_1)$, and $|R^m_n|\le1$ on $[0,1]$ and
$\|Z_{jk}\|_{L^2(B_1)}^2=\pi/(n+1)$~\cite[Appendix~VII]{bornwolf}.
Consistently with~\eqref{dualkernel}, $\lambda_{jk}=0$ exactly when
$j,k\le1$.

Off the kernel, $\lambda_{jk}\ge c(1+n)^2$ by considering the larger of
$j,k$. For a smooth right-hand side $H$ and the normalized eigenfunctions
$\widetilde Z_{jk}=Z_{jk}/\|Z_{jk}\|_{L^2(B_1)}$, repeated integration by
parts gives
\begin{equation}
 |\langle \widetilde Z_{jk},H\rangle|\le
 \lambda_{jk}^{-i}\|\mathcal L^iH\|_2,\qquad i\ge1,
\end{equation}
so the coefficients decay faster than any power of $n$. By the bounds
above, $\|\widetilde Z_{jk}\|_\infty\le C(1+n)^{1/2}$. The
one-dimensional Markov inequality along segments, from each point toward
two separated interior directions, gives
$\|\nabla^i\widetilde Z_{jk}\|_\infty\le C_i(1+n)^{2i+1/2}$.
Since there are $n+1$ monomials of degree $n$, division by the
positive eigenvalues gives convergence in every $C^r$ norm.
Taking the real part gives the required solution $g$, smooth up to
the circle, which we extend smoothly across it.

The remaining vector field in~\eqref{dual} is curl-free, hence a
gradient on the disk. It vanishes on $\partial D$, since $Y$ is
supported in the interior and $w_0$ and $\nabla w_0$ vanish on the
boundary, so its potential is constant there; subtracting the constant
gives both boundary conditions in~\eqref{dual}.
\end{proof}

\subsection{Rigid adjustment of the fit}\label{sec:rigid}

\begin{proof}[Proof of Lemma~\ref{lem:rigidadjust}]

The adjusted sites are $\widetilde a_\ell=O_\delta a_\ell+\delta c_\delta$,
while the vertices $\delta\zeta_\ell$ remain fixed. Evaluating the
two interpolants at these vertices and extending affinely over each
face gives the identity of~\cite[(5.59)]{crystal},
\begin{equation}\label{adjustedfit}
 \widetilde H_\delta(x)
 =O_\delta\HH(x)-c_\delta-\delta^{-2}(O_\delta-I)x.
\end{equation}
On each fixed bulk disk $K\Subset D$, we have
$\norm{\HH}_{H^1(K)}=o_K(\delta^{-1})$ by~\eqref{maps}--\eqref{bounds}.
Since $\norm{O_\delta-I}_{\mathrm{op}}\le\delta^2|\omega_\delta|=o(\delta)$ and
\begin{equation}
 \delta^{-2}(O_\delta-I)
 =\omega_\delta J+O(\delta^2\omega_\delta^2)
 =\omega_\delta J+o(1),
\end{equation}
\eqref{adjustedfit} gives the asserted expansion in $H^1(K)$.

Let $\widetilde h$ and $\widetilde B$ denote the adjusted displacement
and its gradient in cell coordinates. Differentiating~\eqref{adjustedfit}
on each face gives
\begin{equation}
       \widetilde B=O_\delta B+I-O_\delta.
\end{equation}
Since $|\pos|^{1/2}=O_\eta(\delta^{-1})$, the $o(\delta)$ bound on
$I-O_\delta$ preserves both the $L^\infty$ and the $L^2$ bounds
on $B$ in~\eqref{bounds}. Moreover, by~\eqref{adjustedfit},
\begin{equation}
 \delta\norm{\widetilde h}_{L^2(\pos)}
 =\delta\norm{\widetilde H_\delta}_{L^2(B_{\eta\sqrt s})}=o(1).
\end{equation}

\end{proof}

\subsection{Higher angular modes and the boundary condition}
\label{sec:angularmodes}

We justify Remark~\ref{rem:modes}. The smooth kernel
in~\eqref{dualkernel} describes solutions that are smooth up to
the circle. The equation in the open disk admits further solutions
of finite weighted energy. We construct one for each angular
frequency $k\ge2$ by prescribing its boundary term.

Work on the unit disk with $u_0=1-|x|^2$ and $\mathcal L$ as
in~\eqref{dualoperator}. For real functions put
\begin{equation}
 \mathcal B(v,g)=2\int_{B_1}u_0^2\,\dev D^2v:\dev D^2g\dd x .
\end{equation}
Since $\Et(J\nabla g)=J\dev D^2g$, this is the shear pairing of
$J\nabla v$ and $J\nabla g$ up to a positive constant. Fix $k\ge2$.
We seek $\psi$ such that
\begin{equation}\label{modeboundary}
 \mathcal B(\psi,g)
 =\int_0^{2\pi}g(1,\theta)\cos(k\theta)\dd\theta
 \qquad\text{for all }g\in C^\infty(\overline{B_1}).
\end{equation}
The right-hand side vanishes on the kernel of $\mathcal L$ and on
all tests supported in the interior. For $g=r^k\cos(k\theta)$ it
equals $\pi$.

\medskip
\noindent\emph{Construction.}
For $j\ge0$ set $n_j=2j+k$ and
$P_j(r,\theta)=R_{n_j}^k(r)\cos(k\theta)$, with
$R_{n_j}^k(1)=1$. These are the real parts of the polynomials
$Z_{j+k,j}$ of Appendix~\ref{sec:duality}. In particular,
\begin{equation}
 \mathcal L P_j=\lambda_{j+k,j}P_j,\qquad
 \|P_j\|_2^2=\frac{\pi}{2(n_j+1)},\qquad
 \|P_j\|_\infty\le1 .
\end{equation}
Testing~\eqref{modeboundary} on $P_j$ suggests the expansion
\begin{equation}\label{modeseries}
 \psi=\sum_{j\ge0}a_jP_j,\qquad
 a_j=\frac{\pi}{\lambda_{j+k,j}\|P_j\|_2^2}
     =\frac{2(n_j+1)}{\lambda_{j+k,j}}.
\end{equation}
By~\eqref{dualeigen}, all $a_j$ are positive and
$a_j=1/(4j^3)+O_k(j^{-4})$ as $j\to\infty$.
Thus the series converges uniformly. It also converges in weighted
energy, since orthogonality gives
\begin{equation}
 \sum_{j\ge0}a_j^2\,\mathcal B(P_j,P_j)
 =\sum_{j\ge0}a_j^2\lambda_{j+k,j}\|P_j\|_2^2
 =\pi\sum_{j\ge0}a_j<\infty .
\end{equation}
On compact subsets of $B_1$ the weight is bounded below, so the
limit of the trace-free Hessians is the distributional trace-free
Hessian of $\psi$. The identity~\eqref{modeboundary} holds on the
polynomial basis by construction and angular orthogonality. The
smooth expansion proved in Appendix~\ref{sec:duality} then gives it
for every smooth $g$.

In particular, $\mathcal L\psi=0$ in $B_1$, so interior elliptic
regularity gives $\psi\in C^\infty(B_1)$. Yet the right-hand side
of~\eqref{modeboundary} is nonzero for some tests that reach the
edge. Replacing the cosine by a sine gives the other real mode of
the same frequency.

\medskip
\noindent\emph{Behavior near the circle.}
The boundary value is $A_k\cos(k\theta)$, where
$A_k=\sum_{j\ge0}a_j>0$. The logarithmic term appears in the first
correction to this value. With $\varrho=1-r$, we have
\begin{equation}\label{modeasymptotic}
 \psi(r,\theta)=
 \left(A_k+\tfrac14\varrho\log\varrho+O_k(\varrho)\right)
 \cos(k\theta).
\end{equation}
To see this, note that $(R_n^k)'(1)=(n(n+2)-k^2)/2$.
Indeed, the operator $-\Div((I-x\otimes x)\nabla)$ is symmetric
on polynomials since $(I-x\otimes x)x=0$ on the circle.
It preserves angular modes and acts on the top homogeneous part
of degree $n$ by multiplication by $n(n+2)$. The orthogonalization
argument of Appendix~\ref{sec:duality} therefore gives the same
polynomials as eigenfunctions. Evaluating the eigenvalue equation
at $r=1$ gives $2(R_n^k)'(1)+k^2=n(n+2)$.

Put $N=\lfloor\varrho^{-1/2}\rfloor$. For $j\le N$ expand
$R_{n_j}^k(1-\varrho)$ to first order at $1$. The Markov inequality
gives $\|(R_{n_j}^k)''\|_\infty=O_k((1+j)^4)$ on $[0,1]$,
so the sum of the weighted Taylor remainders is
$O_k(\varrho^2N^2)=O_k(\varrho)$. The tail $j>N$ contributes
$O_k(N^{-2})$ both at $1-\varrho$ and at $1$. Finally,
\begin{equation}
 -\varrho\sum_{j=0}^N a_j (R_{n_j}^k)'(1)
 =-\frac{\varrho}{2}\sum_{j=1}^N\frac1j+O_k(\varrho)
 =\tfrac14\varrho\log\varrho+O_k(\varrho),
\end{equation}
which proves~\eqref{modeasymptotic}.

\section{The equation at a single vortex}\label{sec:bloch}

The interior rigidity argument of Appendix~\ref{sec:meso} needs a
microscopic statement: a stationary triangular crystal cannot support
oscillations of the zero motions from one cell to the next. We prove it
for the linearization about a single triangular LLL state.

Fix a rotated copy $\Lambda$ of the direct lattice. In this appendix $U$
denotes its triangular field, centered at a zero and normalized by $\cell{|U|^2}=1$.
Put $R_0=|U|^2$.
The derivative on real variations of $p\longmapsto P((|p|^2-b)p)$
at $U$ is
\begin{equation}\label{jacop}
 \mathcal J_U v=P((2R_0-b)v+U^2\bar v).
\end{equation}

For a simple zero of $U$, the derivative at $t=0$ of the nearby zero of
$U+tv$, $t\in\R$, is its infinitesimal motion. The next lemma shows that
bounded differences of neighboring motions rule out an oscillating
strain.

\begin{lemma}[Linearized equation]\label{lem:linear}
Let $v$ be an LLL field of polynomial growth solving
\begin{equation}\label{jacobi}
 \mathcal J_U v=\sum_j P(p_j F_j),
 \qquad
 \tau_\ell F_j=\omega_\ell F_j,\qquad
 \tau_\ell U=\omega_\ell U\quad(\ell\in\Lambda),
\end{equation}
where the sum is finite, the $p_j$ are polynomials of degree at most
two and the $F_j$ are smooth bounded fields. The zero right-hand side
is allowed. If the infinitesimal zero motions have bounded
nearest-neighbor differences, they are affine on the lattice.
In the homogeneous case, if the motions vanish and $\Ree(v/U)$
is bounded outside fixed small disks about the zeros, then $v=icU$
for a real constant $c$.
\end{lemma}

\begin{proof}
\emph{Bloch decomposition and nontrivial characters.}
The right-hand side of~\eqref{jacobi} has only the trivial lattice
frequency. We show that the linearized operator is invertible at all
other characters. The zero motions will then be polynomial on the
lattice, and bounded first differences will make them affine.

Write $\Gamma=\Lambda^*$ and use $B_k=\tau_{Jk}$. Normalize magnetic
translations by the phase of $U$, that is, let
\begin{equation}
        T_\ell=\omega_\ell^{-1}\tau_\ell
        \qquad\text{for}\qquad
        \tau_\ell U=\omega_\ell U.
\end{equation}
They form an ordinary representation of $\Lambda$ since their composition
factor cancels on $U$. We regard the character $k$ as a point of $\R^2/\Gamma$.
An LLL field with $T_\ell$-character
$\e^{2\pi i k\cdot\ell}$ is a multiple of $U_k=B_kU$: $U_k$ has this character by the translation
law, and after translating back, the quotient by $U$ is elliptic with at
most one simple pole per period cell, hence constant. The projection
commutes with these translations, and $P(R_0U)=bU$ by averaging against
$U$; projection can be moved across a cell average by first using large
unions of cells and the Gaussian kernel.

Complexify~\eqref{jacobi} by placing $v,\bar v$ in two independent slots.
On the character $k$ use the basis $(U_k,0)$ and $(0,\overline{U_{-k}})$.
This gives a Hermitian matrix $\mathcal A(k)$, smooth in local frequency
coordinates. Indeed, its first row is obtained by averaging against
$\overline{U_k}$ the two fields $(2R_0-b)U_k$ and $U^2\overline{U_{-k}}$.
The other row follows by conjugation and interchange of $k,-k$.

\medskip
\noindent
\emph{An exact sum of squares.}
Let $G(k)=\e^{-\pi|k|^2}$ and take $H=GW$ from
(\ref{in:weight}). It is radial and Schwartz, with
\begin{equation}
 \wh H=2G-H,\qquad H|_\Gamma=b\mathbf1_{\{0\}},
 \qquad H\ge0,\qquad H>0\ \text{on }B_d .
\end{equation}
We claim that for $c_1,c_2\in\C$ and $\mathbf c=(c_1,c_2)^t$,
\begin{equation}\label{finite}
 \mathbf c^*\mathcal A(k)\mathbf c
 =\sum_{\gamma\in\Gamma}H(k+\gamma)
   \left|c_1\e^{-i\pi\gamma\wedge k}+c_2\e^{i\pi\gamma\wedge k}\right|^2 .
\end{equation}
Indeed, $|U_k|^2=R_0(\cdot+Jk)$ and
$|\wh R_0(\gamma)|^2=G(\gamma)$. Both diagonal entries equal
\begin{equation}
 2\sum_{\gamma\in\Gamma}G(\gamma)\cos(2\pi\gamma\wedge k)-b
 =\sum_{\gamma\in\Gamma}H(k+\gamma)
\end{equation}
by Poisson summation, since $\Lambda=J\Gamma$ and
$\wh H(J\gamma)=2G(\gamma)-b\mathbf1_{\{\gamma=0\}}$.

The upper right entry is the cell inner product of $\bar U U_k$ and
$\overline{U_{-k}}U$. Both have frequencies $k+\Gamma$. At $k+\gamma$
their respective coefficients are
\begin{equation}
 \omega_{-J\gamma}\,\e^{-\pi|k+\gamma|^2/2}
                         \e^{\mp i\pi\gamma\wedge k}.
\end{equation}
In fact, inserting $P\e^{-2\pi i(k+\gamma)\cdot z}P$ in the two
pairings gives the translation products $B_{-k-\gamma}B_k$
and $B_kB_{-k-\gamma}$ by~\eqref{pw}. Thus Parseval gives
$\mathcal A_{12}(k)=S_G(k)$, where for radial Schwartz $F$ we put
\begin{equation}
 S_F(k)=\sum_{\gamma\in\Gamma}F(k+\gamma)\e^{2\pi i\gamma\wedge k}.
\end{equation}
Poisson summation applied to $F(x)\e^{-2\pi i x\cdot Jk}$ yields
\begin{equation}
 S_F(k)=\sum_{\ell\in\Lambda}\wh F(\ell+Jk)\e^{2\pi i\ell\cdot k}
       =S_{\wh F}(k).
\end{equation}
Hence $S_H=2S_G-S_H$, giving~\eqref{finite} for every character.

For a nontrivial character choose its representative $k$ in the
Voronoi cell of zero. Then $0<|k|\le d/\sqrt3$. Of the two shortest
lattice vectors bounding a sixty-degree sector containing $k$, choose
a vector $\nu$ making the larger angle with $k$. This angle belongs
to $[\pi/6,\pi/3]$, so $|k-\nu|<d$ and
$0<|\nu\wedge k|\le d^2/\sqrt3=2/3$. The terms for $\gamma=0,-\nu$
in~\eqref{finite} have positive weights and independent linear forms.
This proves strict positivity.

\medskip
\noindent
\emph{Polynomially growing solutions.}
The same matrix detects polynomially growing solutions. Take the Fourier
series in $\ell$ of $T_\ell v$ and its conjugate, with kernel
$\e^{-2\pi i k\cdot\ell}$, as a distribution in $k$ with smooth local
field values. Polynomial bounds and centered Cauchy estimates justify
the series on smooth tests.

In a local choice of the representative $k$, act by $B_{-k}$
on the first slot and by $\overline{B_k}$ on the second, where
$\overline{B_k}w=\overline{B_k\bar w}$. These operators depend
smoothly on $k$ and send the two basis vectors to $(U,0)$ and
$(0,\bar U)$. Each now has the
fixed character of the base field in its respective slot. Testing in $k$
and applying the one-dimensionality just proved gives scalar distributions
times the two smooth basis fields. The Gaussian projection commutes with
the series in the distribution sense by rapid decay of the test
coefficients. Since $T_\ell(p_j F_j)=p_j(\cdot+\ell)F_j$ and
$P$ commutes with $T_\ell$, the translated forcing is polynomial in
$\ell$. Its Fourier series is therefore supported at zero.
Off zero the matrix $\mathcal A(k)$ annihilates the two scalar
distributions and is invertible by~\eqref{finite}. Hence both
distributions are supported at zero.
Distributions supported at a point are finite sums of derivatives of a
point mass, so $(T_\ell v)(0)$
is polynomial in the two integer coordinates of $\ell\in\Lambda$.

In centered gauges the infinitesimal zero motion at $\ell$ is
\begin{equation}
        -\frac{(T_\ell v)(0)}{U'(0)},
\end{equation}
using the complex derivative at the central zero. Since this motion is
polynomial in the two lattice coordinates and its first differences in
the two primitive lattice directions are bounded, the polynomial has
degree at most one, so the motions are affine on $\Lambda$.

In the homogeneous case, when the zero motions vanish, $v/U$ is entire and the bound on its real
part extends over the disks by the maximum principle. Liouville's
theorem applied to its exponential gives a constant quotient.
Substitution into~\eqref{jacobi} removes its real part.
\end{proof}

We also record the cancellation of the affine part of the density
envelope used in Appendix~\ref{sec:meso}.

For a real linear function $a_1(z)=2a_0\Ree(\beta z)$
let $p_\tau=\sqrt{a_0}(1+\tau\beta z)U$.
The constant and linear coefficients in $\tau$ vanish as
polynomial-growth fields in the expansion
\begin{equation}\label{affine}
 P\big((|p_\tau|^2-b(a_0+\tau a_1))p_\tau\big)
 \byeq{moments}{=}
 O(\tau^2).
\end{equation}
Indeed, the first two coefficients before projection are
$a_0^{3/2}(R_0-b)U$ times $1$ and $\beta z+2\Ree(\beta z)$,
respectively. Both vanish after projection by~\eqref{moments}.

\section{Interior estimates and convergence of the strain}
\label{sec:meso}

Proposition~\ref{th:interior} compares two measurements of the strain: a
smooth macroscopic test averages over many vortex cells, whereas a bond
sees the deformation of a single face. This appendix connects the two
scales.

The basic device is a dyadic comparison: we estimate how a local average
of the displacement gradient changes when the observation radius
doubles, and sum from a fixed number of cells up to a macroscopic disk.
The constant and linear parts of the density envelope must be removed
first; otherwise an error of order $\delta^2$ would accumulate at every
scale and be visible at the bond scale.

The same local comparison is used twice. If the fitting error $M$ is
much larger than $\delta^2$, the limiting linearized equation is
homogeneous and the large-scale average rules out such an error; this
proves~\eqref{main}. At $M=\delta^2$ the quadratic envelope and the
higher Landau levels may force the equation, but
Lemma~\ref{lem:linear} still makes the limiting zero motions affine, and
the large-scale average identifies their gradient with that of the
macroscopic limit; this gives~\eqref{upgrade}.

\subsection{The local comparison field}

In this appendix only, $a=(\lambda-\vtrap)/(2b)$ on compact bulk disks,
so that the projected equation has exactly the coefficient $ba$;
by~\eqref{multiplier}, this differs from~\eqref{profilefin} by
$o(\delta)$.

Use the triangular field $U$ from Appendix~\ref{sec:bloch}, with the
orientation of the fitted lattice, and put $R_0=|U|^2$.
We denote by $R(y)$ the corresponding density centered at the reference
sites.

At a projected vertex $c=\zeta_\ell$, define the affine-envelope
comparison
\begin{equation}\label{cfit}
 F_c(t)
 =
 \sqrt{a(c)}
 \left(
   1+\frac{\partial_z a(c)}{a(c)}t
 \right),
 \qquad
 d_c
 =
 \min_{|\xi|=1}
 \norm{\tau_c p-\xi F_cU}_{C^0(\overline B_{10})},
\end{equation}
where
\begin{equation}
        t=t_1+it_2,\qquad
        \partial_z=(\partial_1-i\partial_2)/2,
        \qquad
        \tau_cp(t)=\e^{-i\pi Jc\cdot t}p(c+t).
\end{equation}
Let $e_c$ be $d_c$ plus the maximum of $|B|$ over the faces incident to
$c$.  Thus $e_c$ measures both the local field mismatch and the local
bond deformation.

On every fixed larger bulk disk,
\begin{equation}\label{cerrors}
 \sum_c e_c^2
 \estby{(\ref{in:fit})}{=}
 o(1),
 \qquad
 \sup_c e_c=o(1).
\end{equation}
Indeed, \cite[(5.5)--(5.9)]{crystal} gives the integrated fit and the
change of center on a larger fixed window, for the profile defined with
$\mu_\Omega$. Choosing a center in a small disk at each vertex and
matching the central and an adjacent zero fixes translation and
orientation, with errors bounded by the fit distance plus adjacent bond
errors; inverting the holomorphic slope correction costs $O(\delta^2)$.
By~\eqref{multiplier}, replacing $\mu_\Omega$ by $\lambda$ costs
$o(\delta)$ per vertex, hence $o(1)$ after squaring and summing over
$O(\delta^{-2})$ vertices. Bounded overlap and~\eqref{bounds}
prove~\eqref{cerrors}, for any fixed radius in~\eqref{cfit}.

\subsection{Local first-jet control on a patch}

Translate a vertex $c$ to the origin in magnetic gauge and use $z$ as
local coordinate.  Suppose $e_{c'}\le CM$
for all vertices in a disk of radius $L_0$, where $\delta^2\le M=o(1)$.
All constants below are uniform on a fixed compact subset of the bulk.

Abbreviate
\begin{equation}
        a_0=a(c),
        \qquad
        a_1(z)=\nabla a(c)\cdot z,
        \qquad
        h_0(z)=h(c+z)-h(c).
\end{equation}
Then $|h_0(z)|\le CM|z|$.
On this patch we write $y=z-h_0(z)$ and $R(y)=R_0(y)$.

We shall use three consequences of the local fit: logarithmic density
control, first-jet control of the field, and control of the higher Landau
levels.

\begin{enumerate}
\item
On each triangle the estimates~\eqref{fit}--\eqref{logfit} hold with
error $CM$, by the same Taylor expansion at matched simple zeros. With
$\rho_{\rm v}(z)=\min\{1,\dist(z,\text{vertices})\}$,
\begin{equation}\label{logestimate}
 |\log(q/a)-\log R(y)|
 \byeq{logfit}{\le}
 CM,
 \qquad
 |\nabla[\log(q/a)-\log R(y)]|
 \byeq{logfit}{\le}
 \frac{CM}{\rho_{\rm v}}.
\end{equation}

\item
In the centered gauge at a point $z$ of the patch, and on a fixed window
with local variable $t$, the field equals, up to a constant phase,
\begin{equation}\label{local}
 \sqrt{a(c+z)}
 \left(
   1+\frac{\partial_z a(c+z)}{a(c+z)}t
 \right)
 (\tau_{y(z)}U)(t)
 +O(M).
\end{equation}
The error holds in every fixed $C^j$ norm on a smaller window.

This follows by translating~\eqref{cfit}, since $|h_0(z)-h_0(c'-c)|=O(M)$
for a nearby vertex, while the linear scalar factors differ only by a
constant phase and $O(\delta^2)$.

For larger windows it is enough to allow an error $C_jM(1+|t|)^N$
when the field is inserted against rapidly decreasing kernels. To see
this, compare neighboring local formulae on their overlaps, where the
modulus is bounded below away from the reference zeros. After rephasing,
the phase discrepancy on one unit step is at most $CM$; transporting to
a fixed starting gauge adds at most $CM(1+|t|)$ per step by the
magnetic-translation law; and Taylor expansion of the slowly varying
scalar to a common first jet costs $C\delta^2(1+|t|)^2$. Summing along a
chain of $O(1+|t|)$ overlapping windows gives the polynomial bound; if
$\delta|t|$ or $M(1+|t|)^2$ is large, it follows from boundedness after
increasing $N$. All comparisons use interior portions of the patch.

\item
The higher-level expansion~\eqref{higher} follows from stationarity
and~\cite[(3.43)]{crystal}. The proof of~\eqref{multiplier} uses
\cite[(4.21), (4.24), (4.27), (4.29)]{crystal} and the $o(1)$
excess above $\min\G$. Thus neither step requires exact minimality.
\end{enumerate}

\subsection{Mesoscopic divergence and stress estimates}

We continue on a patch as above.  Assume $L_0\ge\delta^{-c_*}$
for a fixed $c_*>0$, and $L_0\le C/\delta$.
For $1\le R\le c_{\mathrm p}L_0$
with $c_{\mathrm p}>0$ small enough for the fixed test support, define the
normalized local average $\langle f\rangle_R = R^{-2}\int f(z)\dd z$
for compactly supported integrands, and put
\begin{equation}\label{errR}
       \mathfrak e_R=M\big(R^{-1}+\delta R\big).
\end{equation}
The first term is the cost of averaging the cell oscillations, the
second the variation of the envelope across the patch. Quadratic errors
are covered by the first term: by the patch bound and~\eqref{cerrors},
on any disk of radius comparable with $R$ inside the patch,
$R^{-2}\sum_{c'} e_{c'}^2\le C\min\{M^2,R^{-2}\}\le CM/R$, and the same
holds with a fixed number of neighboring faces.

In this subsection, $R$ as a real number or subscript always denotes the
observation radius; the periodic reference density remains $R_0$.

Recall that in this appendix $a=(\lambda-\vtrap)/(2b)$ uses
the mass multiplier $\lambda$ in place of $\mu_\Omega$.
Let $\varphi$ be a fixed smooth compactly supported scalar test and set $\varphi_R(z)=\varphi(z/R)$ and $G_R=R^2\varphi_R$.

\begin{lemma}[Estimates for the two equations]\label{lem:meso}
For every such $\varphi$ with $\int\varphi=0$,
\begin{equation}\label{mesodiv}
 \big|
   \langle\varphi_R\tr B\rangle_R
 \big|
 \le
 C_\varphi\mathfrak e_R.
\end{equation}
For every $\varphi$,
\begin{equation}\label{mesostress}
 \big|
   \langle
     \Et(J\nabla G_R):\Et h
   \rangle_R
 \big|
 \le
 C_\varphi\mathfrak e_R.
\end{equation}
The constants are independent of $M,R,\delta$ on the patches described
above.
\end{lemma}

\begin{proof}
The two estimates have different sources.  The zero-mean assumption in
\eqref{mesodiv} removes the constant part of the smooth term in the
divisor equation.  For~\eqref{mesostress}, we compute the same density
stress in two ways: first from the locally fitted triangular lattice and
then from stationarity.  Comparing the two expressions isolates the
trace-free strain.

\medskip
\noindent
\emph{Step 1. The divisor equation.}
With $A=I-B$ and $l=\log R_0$,
the flux $\mathcal F = \nabla\log(q/a)-\adj A\,\nabla l(y)$
satisfies
\begin{equation}\label{mesoflux}
 \Div\mathcal F
 \byeq{flux}{=}
 4\pi(\det A-1)-\Delta\log a .
\end{equation}
As in~\eqref{flux}, the change of variables through the continuous face
map cancels the point masses, including at the vertices.

By~\eqref{logestimate}, the mean absolute flux on the test disk is at
most $CM$, because $\rho_{\rm v}^{-1}$ is locally integrable with
uniformly bounded integral per face.  Since $|\det B|\le |B|^2/2$, its mean absolute contribution
is $O(M/R)$ by the estimate following~\eqref{errR}.  The smooth term $\Delta\log a$ varies by
$O(\delta^3R)$, while its constant part pairs to zero because
$\int\varphi=0$.  Since $M\ge\delta^2$, this proves~\eqref{mesodiv}.

\medskip
\noindent
\emph{Step 2. Comparison with the fitted triangular stress.}
Use a superscript $[1]$ for the value plus the first derivative at
$\tau=0$ of an expression in the reference family~\eqref{affine}, with $\beta=\partial_za(c)/a_0$.
In particular, $q^{[1]}=(a_0+a_1)R_0$.
Products are truncated only after taking the product.

For $T=\nabla q\otimes\nabla q$ and $E_R=\Et(J\nabla G_R)$,
we claim
\begin{equation}\label{transfer}
 \left|
 \langle E_R:(T-T^{[1]})\rangle_R
 -
 K_\triangle a_0^2
 \langle E_R:\Et h\rangle_R
 \right|
 \le
 C_\varphi\mathfrak e_R .
\end{equation}
Here $K_\triangle$ is given by~\eqref{K}; the dependence on $R$ matters
because the bound is later summed over dyadic radii.

As observed after~\eqref{errR}, the quadratic fitting errors
cost $O(M/R)$ in mean. The squared slope remainder $O(\delta^4)$
satisfies the same bound since $M\ge\delta^2$ and $R\le C/\delta$.

For every even periodic integrable function $F$, replacing $F(y)$ by its
cell mean in a term linear in an entry of $B$ costs $O(M/R)$ against a
smooth weight with derivative $O(R^{-1})$.  Indeed, $B$ is constant on a
face, the two elementary reference triangles have equal means by
inversion, and the test can be frozen on each face.

For an even smooth mean-zero periodic function $F$ and a smooth test $f$
whose derivatives of orders $j\le2$ are bounded by $C_jR^{-j}$,
\begin{equation}\label{periodchange}
 \big|
   \langle f[F(y)-F(z)]\rangle_R
 \big|
 \le
 \frac{CM}{R}.
\end{equation}
Solve $\Delta\Phi=F$ on the reference torus with $\cell{\Phi}=0$.
Using $\nabla y=I-B$ twice gives the distributional identity
\begin{equation}
 \begin{aligned}
 F(y)-F(z)
 &=\Delta_z\big(\Phi(y)-\Phi(z)\big)
   +\Div_z\big(B^t(\nabla\Phi)(y)\big)+B:D^2\Phi(y).
 \end{aligned}
\end{equation}
Indeed, $\nabla_z[\Phi(y)]=(I-B)^t(\nabla\Phi)(y)$ and
$(\nabla\Phi)(y)$ is continuous across the faces. Move both
derivatives of the first term onto $f$ and use
$|\Phi(y)-\Phi(z)|\le C|h_0|\le CMR$ on the test disk.
The second term costs $CM/R$ after one integration by parts.
The entries of $D^2\Phi$ are even and have mean zero, so face
averaging gives the same bound for the last term. Without evenness
we can still bound the last term by $CM$.

We now apply the logarithmic linearization
\eqref{linear}--\eqref{gradlin} to $r=q/a$.
For a trace-free symmetric matrix $E$, put
\begin{equation}
        F_E=-2R_0(E:D^2R_0),
        \qquad
        \Delta\Phi_E=F_E,
        \qquad
        \cell{\Phi_E}=0.
\end{equation}
The functions are even, and $F_E$ has zero mean by sixfold symmetry.

With $e=\log r-\log R_0(y)$,
the two terms linear in the perturbation of $\nabla r\cdot E\nabla r$
after subtracting the reference tensor at $y$ are, against a test,
\begin{equation}\label{twoterms}
 F_E(y)e
 -
 2(E\nabla R_0(y))\cdot B^t\nabla R_0(y).
\end{equation}
Indeed, expand the square and integrate the derivative of
$r-R_0(y)$ by parts.  A derivative falling on the test costs $CM/R$,
while replacing $A$ by $I$ in the coefficient of $r-R_0(y)$ gives a
quadratic error.

For the first term in~\eqref{twoterms} use~\eqref{linearexp} with
$\Phi=\Phi_E$ and $F=\mathcal F$. By~\eqref{mesoflux} the flux term
can be integrated by parts. Expanding $K_A=-2\dev\sym B+O(|B|^2)$
leaves the contribution
\begin{equation}\label{survive}
 -2
 \big(
   (\dev\sym B)\nabla\Phi_E(y)
 \big)\cdot\nabla l(y).
\end{equation}
The determinant term linear in $B$ pairs with the even mean-zero function
$\Phi_E$ and costs $CM/R$.  Products of two fitting errors with
$\rho_{\rm v}^{-1}$ are controlled by their squared errors per unit area.
The term $(\Delta\log a)\Phi_E(y)$
costs $O(\delta^2/R+\delta^2M)$
after one periodic integration by parts.  Thus the total remainder is
$O(\mathfrak e_R)$.

The coefficient in~\eqref{survive} is even and integrable.  Face
averaging and the constant-strain calibration in
Proposition~\ref{prop:transfer} give $K_\triangle\Et h$
against trace-free tensors.  Replacing the weight $a^2$ by $a_0^2$ costs
$O(\delta RM)$.

The zero-order periodic tensor in this calculation is even with scalar
mean.  Apply~\eqref{periodchange} to its trace-free part.  Its remaining
multiplier $a^2-a_0^2-2a_0a_1$
has size $C\delta^2R^2$, with $j$th derivatives bounded by $C_j\delta^2R^{2-j}$.
Three periodic integrations against the undeformed tensor cost
$O(\delta^2/R)$.

The cross term in $\nabla(ar)\otimes\nabla(ar)$
is a derivative of $r^2$ multiplied by $a\nabla a$.  Integrate that
derivative by parts.  Replacing $r^2$ by $R_0(y)^2$ costs
$O(\delta M/R)$; replacing $y$ by $z$ costs $O(\delta M)$ by the
one-integration estimate; and the constant mean drops out of the
integrated divergence.  For the remaining periodic difference of
coefficients, one more integration by parts gives $O(\delta^2/R)$.

Finally, the pure-envelope term has coefficient $\nabla a\otimes\nabla a$.
Its constant part times the mean of $R_0^2$ pairs to zero with $E_R$, and
the remaining errors are $O(\delta^3R+\delta^2/R+\delta^2M)$.
This proves~\eqref{transfer}.

\medskip
\noindent
\emph{Step 3. A localized stationary identity.}
We now use stationarity to bound the first term in~\eqref{transfer}.
Since the test depends on $R$, the fixed-test limit~\eqref{physicalstress}
is not precise enough, and we return to the magnetic-translation
commutator to prove
\begin{equation}\label{wardR}
 \big|
   \langle E_R:(T-T^{[1]})\rangle_R
 \big|
 \le
 C_\varphi\mathfrak e_R .
\end{equation}

Use
\begin{equation}
        \widehat g(k)
        =
        \int\e^{-2\pi ik\cdot z}g(z)\dd z,
        \qquad
        \CD_v=\partial_v-i\pi Jz\cdot v,
        \qquad
        v=Jk,
        \qquad
        e_k=\e^{2\pi ik\cdot z}.
\end{equation}
In translated coordinates write $V_c(z)=\Vt(c+z)$.
The stationary equation gives
\begin{align}
 0
 &\byeq{EL}{=}
 \av{u,[V_c,B_k]u}
 +2C_k(u),
 \label{ward}\\
 C_k(f)
 &=
 \int e_k|f|^2
 \left(
   \bar f\,\e^{\CD_v}f
   -
   f\,\overline{\e^{-\CD_v}f}
 \right)\dd z .
 \label{quart}
\end{align}
All fields are understood in the recentered gauge.

Integrate~\eqref{ward} with weight $R^{-2}\widehat G_R(k)\e^{-\pi|k|^2/2}$.
The resulting test operator on the lowest level is $PG_RP$.  Subtract the
same identity, through first order, for the affine reference family
$p_\tau$ of~\eqref{affine} with affine trap $\lambda-2b(a_0+\tau a_1)$;
it holds after integration by~\eqref{affine}, and the Gaussian factor and
the compact support of $G_R$ justify the pairing with these polynomially
growing fields.

We keep the translated factors in covariant form. For example,
differentiating $\e^{\CD_{Jk}}f$ in $k$ gives centered derivatives
and factors polynomial in $k$, with no additional powers of $z$.
We shall repeatedly use the following localization rule. A term with
$j$ explicit components of $k$ in the integrated identity, and remaining
amplitude $A(z,k)$ multiplying $e_k$, is bounded by
\begin{equation}\label{loc}
 C_N
 R^{2-j}R^{-2}
 \int
 (1+|z|/R)^{-N}
 \max_{|\beta|\le N}\sup_k
 \e^{-\pi|k|^2/4}
 |\partial_k^\beta A(z,k)|
 \dd z .
\end{equation}
This follows by setting $k=\xi/R$
and integrating by parts in $\xi$.  If $A$ is a Taylor coefficient
evaluated at $k=0$, the same rule applies with derivatives falling only
on the fixed cutoff and Gaussian.

Outside the test disk one can localize more sharply.  The $k$-integral is
a convolution of a derivative of $G_R$ with the inverse transform of the
Gaussian times the amplitude at fixed $z$; the latter decays faster than
any power in the difference variable.  Hence contributions from outside
the patch, or from translations reaching outside it from a half patch,
are $O(\delta^n)$ for every prescribed $n$.

Choose $c_{\mathrm p}$ so that the support of the test remains at distance at least
$L_0/4$ from the half-patch boundary.  For the true field,
\eqref{EL} in a unit magnetic gauge gives bounds for every fixed number
of derivatives that grow only polynomially in $1+|\delta z|$, uniformly
in $\delta$.  Start from the global $L^j$ bounds on $w$, the sup bound on
$p$, and local elliptic estimates, and bootstrap. Gaussian
decay allows us to restrict to $|k|\le L_0/8$. The convolution estimate and
$L_0\ge\delta^{-c_*}$ then give the same tail bound for the polynomial
reference field.

\medskip
\noindent
\emph{Step 4. The trap and the higher Landau levels.}
For the pure LLL field, use the projected commutator
proved after~\eqref{trap}. The Gaussian in the frequency test
cancels its exponential factor exactly. Since $J\nabla e_k=2\pi i
Jk\,e_k$, the integrated trap term is
\begin{equation}
       \frac{i}{2\pi}
       \langle q\,J\nabla G_R\cdot\nabla V_c\rangle_R .
\end{equation}
The identity also holds for the polynomially growing reference family
after integration, by the Gaussian kernel and the compact support of
$G_R$.

Subtract its affine reference term, with density $a_0R_0(z)$ and constant
gradient $\nabla V_c(0)$.  In both terms the smooth mean contributes zero
because $a$ is a function of $V_c$ and $\Div(J\nabla G_R)=0$.
Replacing $q$ by $aR_0(y)$ costs $O(\delta RM)$.  Replacing the periodic
argument $y$ by $z$ costs the same order by~\eqref{periodchange}.  The
remaining periodic difference has smooth multiplier of size
$C\delta^2R^2$ with the scaled derivative bounds used after
\eqref{survive}; three integrations by parts give $O(\delta^2/R)$.

The full trap commutator contains the factor $V_c(z)-V_c(z+Jk)$,
which is of order $\delta|k|+\delta^2|k|^2$
on the patch.  Terms involving $w$ therefore cost $O(\delta^3R+\delta^4)$
by~\eqref{higher} and~\eqref{loc}.

In the quartic commutator the constant term vanishes and the linear term
integrates to zero for every field because $v\cdot k=0$.  The quadratic
part of $C_k(f)$ is
\begin{equation}\label{quadratic}
 -i
 \int
 e_k\,
 \partial_v|f|^2\,
 \Imm(\bar f\CD_vf)
 \dd z,
\end{equation}
by integration by parts in the $v$ direction, as in~\eqref{second}.

In the difference between $u$ and $p$, the remainder beginning at degree
three costs $O(\delta^2/R)$ by~\eqref{higher} and~\eqref{loc}.  In
\eqref{quadratic}, the leading higher-level term is $\delta^2$ times the
linear response to $-2S(|p|^2p)$.
Freeze $p$ locally using~\eqref{local}, retaining only its amplitude and
translation.  The cost is $O(\delta^2(M+\delta))$ by the kernel bound and
the centered derivative estimates.

The resulting periodic tensor has zero mean.  Its quadratic polynomial
in $v$ is invariant in cell average under sixfold rotations and changes
sign under reflection in a lattice axis combined with conjugation.  The
resolvent respects both symmetries.  One periodic integration by parts in
the $y$ variable therefore gives $O(\delta^2/R+\delta^2M)$.
The same argument applies when the second derivative of $G_R$ is
convolved with the fixed Gaussian, whose $L^1$ derivative bounds have
the same scaling.  All these errors are $O(\mathfrak e_R)$.

\medskip
\noindent
\emph{Step 5. The pure lowest-level commutator.}
For $p$ the current in~\eqref{quadratic} is $\tfrac12\partial_kq$, with
$\partial_k=k\cdot\nabla_z$, so the second-order term in $2C_k(p)$ is
$i/(4\pi^2)$ times the stress pairing, since the Fourier symbol of $\Et(J\nabla G_R)$
is $-4\pi^2 \sym(Jk\otimes k)\widehat G_R$.
Moving the factor $\e^{-\pi|k|^2/2}-1$
into the remainder produces only terms of order at least four in $k$.

The cubic term in $C_k(p)$ is
\begin{equation}\label{loccubic}
 \frac12
 \int
 e_k\,
 \partial_vq\,
 |\CD_vp|^2
 \byeq{cubic}{=}
 -\frac{\pi i}{4}|v|^2
 \int
 e_k\,\partial_vq\,\partial_kq.
\end{equation}
Indeed, $|\CD_vp|^2 = \tfrac{|v|^2}{4}(\Delta q+4\pi q)$,
and $v\cdot k=0$.  The same formulas apply through first order to the
reference family.

To sum over radii we must still control the fourth-order remainders.
Taylor's formula for the magnetic translations in~\eqref{quart} gives
fourth derivatives evaluated along the segment of shifts $tJk$ with $|t|\le1$.
The cubic reduction~\eqref{loccubic} also produces a fourth-order term.
For the Gaussian correction to the second-order term, use $(\e^{-\pi|k|^2/2}-1)/|k|^2$,
which is smooth with bounded derivatives.  This correction contains no
shifted fields and requires no Gaussian in~\eqref{loc}, since
$\widehat\varphi$ is Schwartz.  Equivalently, its kernel is an integral
of heat kernels over a bounded time interval.

Each amplitude is a gauge-invariant product of four centered factors.
By~\eqref{local}, up to $O(M+\delta^2)$ in the amplitude, it has the form
\begin{equation}\label{amplitude}
 a(c+z)^2F(y,k)
 +
 a(c+z)
 \sum_j\partial_ja(c+z)F_j(y,k).
\end{equation}
The functions are smooth and periodic in the first argument. They arise
by inserting the constant and linear factors of~\eqref{local}, and by
the centered comparison in~\eqref{local} the estimates hold for every
fixed number of $k$ derivatives, with polynomial losses in $1+|k|$,
uniformly under integration in the Taylor parameter.

For the reference field the expression is exactly its first jet, with
$y$ replaced by $z$, $a^2$ replaced by $a_0^2+2a_0a_1$,
and $a\nabla a$ replaced by $a_0\nabla a(c)$.
Changing the periodic argument costs $O(M/R)$ by $|h_0|\le CM|z|$
and~\eqref{loc} with $j=4$.  Changing $a\nabla a$ costs
$O(\delta^2/R)$.

In the first term of~\eqref{amplitude}, the remaining factor is a sum of
polynomials of degrees two through four, with coefficients $O(\delta^j)$
in degree $j$. By~\eqref{loc}, the cubic and quartic parts
cost $O(\delta^3R)$ and $O(\delta^4R^2)$, respectively. The latter
is also $O(\delta^3R)$ since $\delta R\le C$.

The quadratic part requires a cancellation.  Its size
$\delta^2R^2$, multiplied by the fourth-order factor $R^{-2}$ from
\eqref{loc}, would otherwise produce an $O(\delta^2)$ error at every
scale.  At the critical regime $M\asymp\delta^2$, even one such term
could alter the limiting strain.

Replace $F(z,k)$ by $F(z,0)$ at cost $O(\delta^2/R)$, because the
difference supplies one more factor of $k$.  The constant spatial mean of
$F(z,0)$ integrates to zero: a fourth derivative annihilates a quadratic
polynomial.  For the mean-zero periodic part, integrate once against a
periodic primitive and gain another factor $1/R$, again giving
$O(\delta^2/R)$.

For the Gaussian correction the same argument uses the multiplier at
zero.  More explicitly, for every quadratic polynomial $Q_2$, the mean
term has the form $\int Q_2(z)\, \partial^\nu(K*G_R)(z)\dd z$ for $|\nu|=4$,
where $K$ is a Gaussian or an integral of heat kernels with uniformly
bounded moments.  Moving all four derivatives onto $Q_2$ gives zero.
The calculation is on the full plane; extending the quadratic term beyond
the patch creates only the tail already controlled after~\eqref{loc}.

This proves~\eqref{wardR}. Together with~\eqref{transfer} it gives
$|K_\triangle a_0^2 \langle E_R:\Et h\rangle_R|\le C_\varphi\mathfrak e_R$,
and since $K_\triangle>0$ and $a_0$ is bounded below on the bulk compact
set,~\eqref{mesostress} follows.
\end{proof}

\subsection{Dyadic comparison and proof of \texorpdfstring{\eqref{main}}{the quantitative estimate}}

We first compare two averages on the same patch and describe the
possible limits of its normalized strain. Both conclusions will be
used at the critical scale in the next subsection as well.
Throughout, $c$ is the central projected vertex, and $M,L_0$ satisfy
the assumptions of Lemma~\ref{lem:meso} and the patch bound
$e_{c'}\le CM$ of the preceding subsections.

\emph{Comparison of averages.}
Choose a smooth radial function $\chi$, supported in the unit disk, with
$\int\chi=1$ and zero second moment; signed functions are allowed. For
example, take $\chi=(4\chi_0-(\chi_0)_2)/3$ for a unit-mass radial bump
$\chi_0$ in the half disk, where the subscript denotes mass-preserving
dilation by $2$.  Set $\chi^{(R)}(z)=R^{-2}\chi(z/R)$.

There exists a smooth compactly supported radial $\eta$ satisfying $\Delta^2\eta=\chi-\chi^{(2)}$.
Indeed, solve the radial Poisson equation twice by integration from
outside the support.  The zero mass of $\chi-\chi^{(2)}$ gives regularity
at the origin, while the zero second moment makes the first solution have
zero integral because $\Delta|z|^2=4$.

For the cell displacement,
\begin{equation}\label{elliptic}
 \Delta h
 =
 \nabla\Div h+J\nabla\curl h,
 \qquad
 2\curl\Div\Et h
 =
 \Delta\curl h
\end{equation}
in the sense of distributions.  Hence, for every $i,j$,
\begin{equation}\label{fourth}
 \Delta^2B_{ij}
 \byeq{elliptic}{=}
 \partial_i\partial_j\Delta\tr B
 +
 2\sum_{l=1}^2
 J_{il}\partial_j\partial_l
 (\curl\Div\Et h).
\end{equation}

Test~\eqref{fourth} against $R^4\eta^{(R)}$ and move the derivatives onto
the test.  The fourth derivatives have mean zero, while the second
derivatives in the second group are precisely the stream-function tests
of Lemma~\ref{lem:meso}.  Therefore
\begin{equation}\label{dyadic}
 \left|
   \int
   (\chi^{(R)}-\chi^{(2R)})B
 \right|
 \bylemma{lem:meso}{\le}
 C\mathfrak e_R .
\end{equation}

Write $\overline B_c(R)=\int\chi^{(R)}(z)B(c+z)\dd z$.
For $1\le R_1\le R_*=2^jR_1\le c_{\mathrm p}L_0$, with $c_{\mathrm p}$ small,
summing~\eqref{dyadic} gives
\begin{equation}\label{match}
 \frac{|\overline B_c(R_1)-\overline B_c(R_*)|}{M}
 \le C\big(R_1^{-1}+\delta R_*\big).
\end{equation}
Indeed, after division by $M$ the two sums from~\eqref{errR} are
geometric, with largest terms at the first and last scales respectively.

\emph{The strain on fixed faces.}
Fix the lattice orientation by rotation. Along a subsequence,
$B(c+\cdot)/M$ converges on every fixed face away from its limiting
edges to a single constant matrix $C_*$. Moreover,
\begin{equation}\label{vanishfit}
 \delta^2/M\longrightarrow0,\qquad C_*=0
 \quad\Longrightarrow\quad e_c=o(M).
\end{equation}
We prove both assertions together. In the notation of~\eqref{cfit}
let $\xi_c$ be a minimizing phase. Put $\beta=\partial_z a(c)/a_0$,
$L_\delta(z)=\delta^{-1}\beta z$ and
\begin{equation}\label{linearblow}
 v_\delta=
 \frac{\overline{\xi_c}\tau_cp/\sqrt{a_0}-(1+\delta L_\delta)U}{M},
 \qquad
 Z_\delta=\frac{\overline{\xi_c}\tau_cw}{\sqrt{a_0}\delta^2}.
\end{equation}
The overlap estimate following~\eqref{local} bounds $v_\delta$ by a
fixed polynomial on the half patch. Outside, increase its degree
using $M^{-1}\le\delta^{-2}$, $L_0\ge\delta^{-c_*}$ and the global
bound on $p$. By centered Cauchy estimates a subsequence converges
locally smoothly to a polynomially bounded LLL field $v$.
We can also assume $a_0\to a_*>0$, $L_\delta\to L_1$ and
$\delta^2/M\to\theta\in[0,1]$. By~\eqref{higher} and covariance,
$Z_\delta\to Z=-2a_*S\bN(U)$ locally smoothly.

Recall that in this appendix $2ba=\lambda-\Vt$. In the centered
projected equation use the exact expansions
\begin{equation}\label{factors}
 \frac{\overline{\xi_c}\tau_cu}{\sqrt{a_0}}
   =(1+\delta L_\delta)U+Mv_\delta+\delta^2Z_\delta,\qquad
 \frac{a(c+z)}{a_0}=1+2\delta\Ree L_\delta
          -\frac{(1+\Omega)\delta^2}{2ba_0}|z|^2 .
\end{equation}
The constant and linear envelope terms vanish after projection
by~\eqref{affine}, before passing to the limit. Divide by $M$.
The terms involving $v_\delta$ give $\mathcal J_Uv$ in the limit,
since their nonlinear remainders cost $O(M+\delta)$ on fixed windows.
The other surviving terms come from two linear factors, one quadratic
factor, or one $Z_\delta$. Thus
\begin{equation}\label{forced}
 \mathcal J_U v=\theta\sum_j P(p_j F_j),\qquad
 \deg p_j\le2,\qquad T_\ell F_j=F_j .
\end{equation}
Indeed, the coefficient fields are linear combinations of
$U,R_0U,(2R_0-b)Z$ and $U^2\overline Z$, all of the character of $U$.
The polynomial bounds and Gaussian kernel justify passage to the limit
on the half patch. Beyond it the global norm bounds give a vanishing
tail even after division by $M$, since $L_0\ge\delta^{-c_*}$.

The affine prefactor in~\eqref{linearblow} fixes every reference zero.
By simplicity, the normalized motions of the projected zeros relative
to $c$ converge at each fixed site to the infinitesimal motions of $v$.
Their neighboring differences are bounded by the normalized face errors.
Lemma~\ref{lem:linear} makes the motions affine. On each face the
three vertex values therefore give the same limiting gradient $C_*$.
Nondegeneracy of the limiting faces and the patch bound imply
$\overline B_c(R_1)/M\to C_*$ for every fixed $R_1$.

If $\theta=0$ and $C_*=0$, all the limiting motions vanish since the
central zero is fixed. Hence $h_0/M\to0$ on every fixed face.
There $|q/a-R_0(y)|\le CM$ with a constant independent of the face,
while $a_0|1+\delta L_\delta|^2/a(c+z)=1+O_z(\delta^2)=1+o_z(M)$.
Taking the limit in~\eqref{linearblow} gives a uniform bound on
$|\Ree(\bar Uv)|$ outside fixed small disks around the lattice.
Thus $\Ree(v/U)$ is bounded there. By the homogeneous part of
Lemma~\ref{lem:linear}, $v=ic_1U$. Changing the comparison phase
by $\exp(ic_1M)$ makes $d_c=o(M)$, and the incident face errors
are already $o(M)$. This proves~\eqref{vanishfit}.

\begin{proof}[Proof of~\eqref{main}]

By~\eqref{maps}, $B(z)=\delta^2\nabla_x\HH(\delta z)$. We prove
\eqref{main} by showing that $B$ and the field mismatch $d_c$
of~\eqref{cfit} satisfy
\begin{equation}
 \norm{B}_{L^\infty(K/\delta)}+\sup_{\delta c\in K}d_c
 \le C_{K,K',m}\delta^2\bigl(1+\norm{\HH}_{H^{-m}(K')}\bigr).
\end{equation}
Suppose this estimate fails. Choose a sequence for which

\begin{equation}\label{max}
 \frac{
   \max_{\delta c\in K'}
   \rho(\delta c)^k e_c
 }{
   \delta^2
   \bigl(
      1+\norm{\HH}_{H^{-m}(K')}
   \bigr)
 }
 \longrightarrow\infty,
 \qquad
 \rho(x)=\dist(x,\partial K'),
 \qquad
 k=m+5.
\end{equation}
The distance $\rho$ is bounded below on $K$, and any face meeting $K$
has its vertices a fixed positive distance inside $K'$.

Let $c$ be a maximizing vertex and set
\begin{equation}
        \rho_c=\rho(\delta c),
        \qquad
        M=e_c,
        \qquad
        L_0=\frac{\rho_c}{2\delta}.
\end{equation}
Then $M\to0$ and $M/\delta^2\to\infty$,
and all neighboring errors throughout $B_{L_0}(c)$ are at most
$2^kM$.  Moreover $\rho_c^k\gg\delta^2$,
so $L_0\ge\delta^{-c_*}$
for some fixed $c_*>0$. Apply~\eqref{match} at this vertex with
$R_1$ fixed and $R_*=2^j R_1\asymp\sigma L_0$ for a small fixed
$\sigma>0$.
At the last scale, $\overline B_c(R_*)$ pairs
$\delta^2\nabla_x\HH$ with a smooth test of integral one and
macroscopic width $\delta R_*\asymp\sigma\rho_c$.
Move the derivative onto this bump.  In two dimensions the $H^m$ norm of
its gradient is at most $C_\sigma\rho_c^{-m-2}$
by scaling.  Therefore the last average is bounded by
\begin{equation}\label{large}
 C_\sigma
 \delta^2
 \rho_c^{-m-2}
 \norm{\HH}_{H^{-m}(K')}
 \byeq{max}{=}
 o(M)
\end{equation}
for fixed $\sigma$.

For the subsequence giving $C_*$, divide~\eqref{large} by $M$
and pass to the limit in~\eqref{match}. As $\delta R_*\le C\sigma$,
we obtain $|C_*|\le C(R_1^{-1}+\sigma)$. Send $R_1\to\infty$ and
$\sigma\downarrow0$. Then $C_*=0$ and $\delta^2/M\to0$,
so~\eqref{vanishfit} contradicts $e_c=M$. This proves~\eqref{main}.
\end{proof}

\subsection{Identification of the bond-scale strain}

Assume $\HH\to V_0$ in $\mathcal D'(D)$ with $V_0$ smooth.
We will apply~\eqref{match} at the critical scale $M=\delta^2$.

\begin{proof}[Proof of~\eqref{upgrade}]
We argue along an arbitrary sequence $\delta\to0$.

By the uniform boundedness principle on tests supported in a slightly
larger closed disk, distributional convergence bounds $\HH$ there by one
fixed $C^j$ seminorm on the tests.  On a smaller disk, Sobolev embedding
therefore gives a uniform $H^{-m}$ bound for every integer $m>j+1$.

Applying the bound for $B$ and $d_c$ from the proof of~\eqref{main}
on a slightly larger disk controls all faces incident to vertices
in $K/\delta$. Thus, on every fixed bulk disk,
\begin{equation}\label{fixedM}
 \sup_{\delta c\in K}e_c\le C_K\delta^2.
\end{equation}

By~\eqref{maps}, the interpolants are locally equi-Lipschitz.
A single smooth average controls the additive constant, so compactness
and uniqueness of the distributional limit give $\HH\to V_0$ locally
uniformly.

For the gradients, take any sequence of vertices $c$ with
$\delta c\to x_0\in D$. Rotate the coordinates to fix the orientation
of the fitted lattice. Pass to a subsequence on which the rotations
converge and express $V_0$ in the limiting frame.

On a slightly larger bulk disk,~\eqref{fixedM} gives the patch bound
with $M=\delta^2$ and $L_0$ a fixed small multiple of $\delta^{-1}$.
Pass to the subsequence in the argument following~\eqref{match}.
For every fixed $R_1$, $\overline B_c(R_1)/\delta^2\to C_*$, and
the same limit holds on every face incident to $c$.

Fix $\sigma>0$ small and take $R_*=2^jR_1$ with
$\sigma/2\le\delta R_*\le\sigma$. By~\eqref{maps},
$\overline B_c(R_*)/\delta^2$ is the average of $\nabla\HH$ against
a mass-one test centered at $\delta c$ of radius $\delta R_*$.
Move the derivative onto the test and use local uniform convergence
of $\HH$. At fixed $\sigma$ the error in replacing $\HH$ by $V_0$
is $o(1)$ uniformly over these radii. The resulting average equals
$\nabla V_0(x_0)+O(\sigma)+o(1)$ by smoothness. Thus~\eqref{match}
gives $|C_*-\nabla V_0(x_0)|\le C(R_1^{-1}+\sigma)$.
Letting $R_1\to\infty$ and then $\sigma\downarrow0$ identifies
$C_*=\nabla V_0(x_0)$.

If the gradients failed to converge uniformly on the faces meeting
a compact bulk disk, we could select offending faces and one vertex
of each. The preceding argument gives a subsequence on which the
gradients on all incident faces converge to $\nabla V_0(x_0)$.
Since the macroscopic face diameters are $O(\delta)$, continuity of
$\nabla V_0$ gives a contradiction. This proves~\eqref{upgrade}.
\end{proof}

\Needspace{26\baselineskip}
\section*{AI use declaration}
The authors acknowledge the use of AI tools (Claude Opus 5.5 and GPT-6.3 Astra). The authors take full responsibility for the manuscript, including its mathematical correctness and the integrity and accuracy of its citations.


\begin{thebibliography}{99}
\bibitem{abo} J. R. Abo-Shaeer, C. Raman, J. M. Vogels and W. Ketterle,
\href{https://doi.org/10.1126/science.1060182}{\emph{Observation of vortex lattices in
Bose--Einstein condensates}}, Science \textbf{292} (2001), 476--479.
\bibitem{ab} A. Aftalion and X. Blanc,
\href{https://doi.org/10.1137/050632889}{\emph{Vortex lattices in rotating Bose--Einstein
condensates}}, SIAM J. Math. Anal. \textbf{38} (2006), 874--893.
\bibitem{abd} A. Aftalion, X. Blanc and J. Dalibard,
\href{https://doi.org/10.1103/PhysRevA.71.023611}{\emph{Vortex patterns in a fast rotating
Bose--Einstein condensate}}, Phys. Rev. A \textbf{71} (2005), 023611.
\href{https://arxiv.org/abs/cond-mat/0410665}{arXiv:cond-mat/0410665}.
\bibitem{abn} A. Aftalion, X. Blanc and F. Nier,
\href{https://doi.org/10.1016/j.jfa.2006.04.027}{\emph{Lowest Landau level functional and
Bargmann spaces for Bose--Einstein condensates}}, J. Funct. Anal. \textbf{241} (2006),
661--702.
\bibitem{abnpra} A. Aftalion, X. Blanc and F. Nier,
\href{https://doi.org/10.1103/PhysRevA.73.011601}{\emph{Vortex distribution in the lowest
Landau level}}, Phys. Rev. A \textbf{73} (2006), 011601(R).
\bibitem{am} G. Alberti and S. M\"uller,
\emph{A new approach to variational problems with multiple scales},
Comm. Pure Appl. Math. \textbf{54} (2001), 761--825.
\bibitem{ball} J. M. Ball, \emph{A version of the fundamental theorem for
Young measures}, in: \emph{PDEs and Continuum Models of Phase Transitions}
(M. Rascle, D. Serre and M. Slemrod, eds.), Lecture Notes in Phys.
\textbf{344}, Springer, Berlin, 1989, pp.~207--215.
\bibitem{baym03} G. Baym, \href{https://doi.org/10.1103/PhysRevLett.91.110402}{\emph{Tkachenko
modes of vortex lattices in rapidly rotating Bose--Einstein condensates}}, Phys. Rev.
Lett. \textbf{91} (2003), 110402.
\bibitem{baymchandler} G. Baym and E. Chandler, \href{https://doi.org/10.1007/BF00681839}{\emph{The
hydrodynamics of rotating superfluids. I. Zero-temperature, nondissipative theory}}, J.
Low Temp. Phys. \textbf{50} (1983), 57--87.
\bibitem{bpgw} G. Baym, C. J. Pethick, S. A. Gifford and G. Watanabe,
\href{https://doi.org/10.1103/PhysRevA.75.013602}{\emph{Nonuniform vortex lattices in
inhomogeneous rotating Bose--Einstein condensates}}, Phys. Rev. A \textbf{75} (2007),
013602. \href{https://arxiv.org/abs/cond-mat/0608216}{arXiv:cond-mat/0608216}.
\bibitem{bornwolf} M. Born and E. Wolf, \emph{Principles of Optics},
7th ed., Cambridge University Press, Cambridge, 1999.
\bibitem{bsv07} A. Braides, M. Solci and E. Vitali,
\href{https://doi.org/10.3934/nhm.2007.2.551}{\emph{A derivation of linear elastic
energies from pair-interaction atomistic systems}}, Netw. Heterog. Media \textbf{2}
(2007), 551--567.
\bibitem{brandt69} E. H. Brandt,
\href{https://doi.org/10.1002/pssb.19690360140}{\emph{Die Behandlung von Fehlern im
Flu\ss liniengitter der Supraleiter 2.~Art in der N\"ahe von $H_{c2}$}},
Phys. Status Solidi \textbf{36} (1969), 381--391.
\bibitem{brandt95} E. H. Brandt,
\href{https://doi.org/10.1088/0034-4885/58/11/003}{\emph{The flux-line lattice in
superconductors}}, Rep. Prog. Phys. \textbf{58} (1995), 1465--1594.
\href{https://arxiv.org/abs/supr-con/9506003}{arXiv:supr-con/9506003}.
\bibitem{codd03} I. Coddington, P. Engels, V. Schweikhard and E. A. Cornell,
\href{https://doi.org/10.1103/PhysRevLett.91.100402}{\emph{Observation of Tkachenko
oscillations in rapidly rotating Bose--Einstein condensates}}, Phys. Rev. Lett.
\textbf{91} (2003), 100402.
\bibitem{codd} I. Coddington, P. C. Haljan, P. Engels, V. Schweikhard, S. Tung and E. A.
Cornell, \href{https://doi.org/10.1103/PhysRevA.70.063607}{\emph{Experimental studies of
equilibrium vortex properties in a Bose-condensed gas}}, Phys. Rev. A \textbf{70} (2004),
063607. \href{https://arxiv.org/abs/cond-mat/0405240}{arXiv:cond-mat/0405240}.
\bibitem{ckmrv} H. Cohn, A. Kumar, S. D. Miller, D. Radchenko and M. Viazovska,
\href{https://doi.org/10.4007/annals.2022.196.3.3}{\emph{Universal optimality of the $E_8$
and Leech lattices and interpolation formulas}}, Ann. of Math. (2) \textbf{196} (2022),
983--1082.
\bibitem{cooper} N. R. Cooper, \href{https://doi.org/10.1080/00018730802564122}{\emph{Rapidly
rotating atomic gases}}, Adv. Phys. \textbf{57} (2008), 539--616.
\bibitem{ckr} N. R. Cooper, S. Komineas and N. Read,
\href{https://doi.org/10.1103/PhysRevA.70.033604}{\emph{Vortex lattices in the lowest
Landau level for confined Bose--Einstein condensates}}, Phys. Rev. A \textbf{70} (2004),
033604.
\bibitem{cps04} M. Cozzini, L. P. Pitaevskii and S. Stringari,
\href{https://doi.org/10.1103/PhysRevLett.92.220401}{\emph{Tkachenko oscillations and the
compressibility of a rotating Bose--Einstein condensate}}, Phys. Rev. Lett. \textbf{92}
(2004), 220401.
\bibitem{crystal} G. Di Fratta and V. V. Slastikov, \emph{Vortex crystallization in rapidly
rotating Bose--Einstein condensates. I. Single-crystal selection and bulk vortex
density}, companion manuscript, 2026.
\bibitem{dfs} G. Di Fratta and V. V. Slastikov, \emph{The triangular Abrikosov constant and
the Thomas--Fermi $\Gamma$-limit of rotating Bose--Einstein condensates}, 2026.
\href{https://arxiv.org/abs/2611.17543}{arXiv:2611.17543}.
\bibitem{em07} W. E and P. Ming,
\href{https://doi.org/10.1007/s00205-006-0031-7}{\emph{Cauchy--Born rule and the stability
of crystalline solids: static problems}}, Arch. Ration. Mech. Anal. \textbf{183} (2007),
241--297.
\bibitem{fetter} A. L. Fetter, \href{https://doi.org/10.1103/RevModPhys.81.647}{\emph{Rotating
trapped Bose--Einstein condensates}}, Rev. Mod. Phys. \textbf{81} (2009), 647--691.
\bibitem{fjm} G. Friesecke, R. D. James and S. M\"uller,
\href{https://doi.org/10.1002/cpa.10048}{\emph{A theorem on geometric rigidity and the
derivation of nonlinear plate theory from three-dimensional elasticity}}, Comm. Pure Appl.
Math. \textbf{55} (2002), 1461--1506.
\bibitem{ft02} G. Friesecke and F. Theil,
\href{https://doi.org/10.1007/s00332-002-0495-z}{\emph{Validity and failure of the
Cauchy--Born hypothesis in a two-dimensional mass-spring lattice}}, J. Nonlinear Sci.
\textbf{12} (2002), 445--478.
\bibitem{gst} P. Germain, V. Schwinte and L. Thomann,
\href{https://doi.org/10.5802/jep.298}{\emph{On the stability of the Abrikosov lattice in
the lowest Landau level}}, J. \'Ec. polytech. Math. \textbf{12} (2025), 585--640.
\bibitem{ho} T.-L. Ho,
\href{https://doi.org/10.1103/PhysRevLett.87.060403}{\emph{Bose--Einstein condensates with
large number of vortices}}, Phys. Rev. Lett. \textbf{87} (2001), 060403.
\bibitem{kwc} M. P. Kwasigroch and N. R. Cooper,
\href{https://doi.org/10.1103/PhysRevA.86.063618}{\emph{Quantum fluctuations of vortex
lattices in ultracold gases}}, Phys. Rev. A \textbf{86} (2012), 063618.
\href{https://arxiv.org/abs/1211.0245}{arXiv:1211.0245}.
\bibitem{labusch} R. Labusch,
\href{https://doi.org/10.1002/pssb.19690320145}{\emph{Elastic constants of the fluxoid
lattice near the upper critical field}}, Phys. Status Solidi \textbf{32} (1969), 439--442.
\bibitem{nr} D.-T. Nguyen and N. Rougerie,
\href{https://doi.org/10.2140/paa.2022.4.535}{\emph{Thomas--Fermi profile of a fast
rotating Bose--Einstein condensate}}, Pure Appl. Anal. \textbf{4} (2022), no.~3, 535--569.
\href{https://doi.org/10.2140/paa.2025.7.243}{Erratum-addendum}, Pure Appl. Anal.
\textbf{7} (2025), no.~1, 243--249.
\href{https://arxiv.org/abs/2201.04418}{\mbox{arXiv:2201.04418}}.
\bibitem{gauss} OpenAI, \emph{Universal optimality of the triangular lattice}, preprint,
September 23, 2026.
\href{https://github.com/openai/math/tree/adc7f1241b42e322a6451854ab7e4b4c146bf78a/preprints/Universal-optimality-of-the-triangular-lattice-September-23-2026}{Manuscript
and verification files at revision \texttt{adc7f1241b}}.
\bibitem{ss} E. Sandier and S. Serfaty, \emph{From the Ginzburg--Landau model to vortex
lattice problems}, Comm. Math. Phys. \textbf{313} (2012), 635--743.
\href{https://arxiv.org/abs/1011.4617}{arXiv:1011.4617}.
\bibitem{schweikhard} V. Schweikhard, I. Coddington, P. Engels, V. P. Mogendorff and E. A. Cornell,
\href{https://doi.org/10.1103/PhysRevLett.92.040404}{\emph{Rapidly rotating Bose--Einstein
condensates in and near the lowest Landau level}}, Phys. Rev. Lett. \textbf{92} (2004),
040404.
\bibitem{sr} D. E. Sheehy and L. Radzihovsky,
\href{https://doi.org/10.1103/PhysRevA.70.051602}{\emph{Vortex lattice inhomogeneity in
spatially inhomogeneous superfluids}}, Phys. Rev. A \textbf{70} (2004), 051602(R).
\bibitem{sr2} D. E. Sheehy and L. Radzihovsky,
\href{https://doi.org/10.1103/PhysRevA.70.063620}{\emph{Vortices in spatially
inhomogeneous superfluids}}, Phys. Rev. A \textbf{70} (2004), 063620.
\href{https://arxiv.org/abs/cond-mat/0406205}{arXiv:cond-mat/0406205}.
\bibitem{soninrmp} E. B. Sonin, \href{https://doi.org/10.1103/RevModPhys.59.87}{\emph{Vortex
oscillations and hydrodynamics of rotating superfluids}}, Rev. Mod. Phys. \textbf{59}
(1987), 87--155.
\bibitem{soninbc} E. B. Sonin,
\href{https://doi.org/10.1103/PhysRevA.71.011603}{\emph{Continuum theory of Tkachenko
modes in rotating Bose--Einstein condensate}}, Phys. Rev. A \textbf{71} (2005), 011603(R).
\href{https://arxiv.org/abs/cond-mat/0405474}{arXiv:cond-mat/0405474}.
\bibitem{sonin} E. B. Sonin,
\href{https://doi.org/10.1103/PhysRevA.72.021606}{\emph{Ground state and Tkachenko modes
of a rapidly rotating Bose--Einstein condensate in the lowest-Landau-level state}},
Phys. Rev. A \textbf{72} (2005), 021606(R).
\href{https://arxiv.org/abs/cond-mat/0411641}{arXiv:cond-mat/0411641}.
\bibitem{tk66} V. K. Tkachenko,
\href{https://jetp.ras.ru/cgi-bin/dn/e_022_06_1282.pdf}{\emph{On vortex lattices}}, Sov.
Phys. JETP \textbf{22} (1966), 1282--1286.
\bibitem{tk66b} V. K. Tkachenko,
\href{https://jetp.ras.ru/cgi-bin/dn/e_023_06_1049.pdf}{\emph{Stability of vortex
lattices}}, Sov. Phys. JETP \textbf{23} (1966), 1049--1056.
\bibitem{tk69} V. K. Tkachenko,
\href{https://jetp.ras.ru/cgi-bin/dn/e_029_05_0945.pdf}{\emph{Elasticity of vortex
lattices}}, Sov. Phys. JETP \textbf{29} (1969), 945--946.
\bibitem{wbp} G. Watanabe, G. Baym and C. J. Pethick,
\href{https://doi.org/10.1103/PhysRevLett.93.190401}{\emph{Landau levels and the
Thomas--Fermi structure of rapidly rotating Bose--Einstein condensates}}, Phys. Rev. Lett.
\textbf{93} (2004), 190401.
\href{https://arxiv.org/abs/cond-mat/0403470}{arXiv:cond-mat/0403470}.
\end{thebibliography}
\end{document}